\documentclass[11pt,a4paper,reqno]{amsart}

\usepackage{amsmath,amssymb,amsthm,mathtools,cite}
\usepackage{array}
\usepackage{enumitem}
\usepackage[margin=1in]{geometry}
\usepackage[hidelinks]{hyperref}
\usepackage{tikz}
\usetikzlibrary{arrows.meta,calc,decorations.pathreplacing}
\numberwithin{equation}{section}
\theoremstyle{plain}
\newtheorem{theorem}{Theorem}[section]
\newtheorem{proposition}[theorem]{Proposition}
\newtheorem{lemma}[theorem]{Lemma}
\newtheorem{corollary}[theorem]{Corollary}
\theoremstyle{definition}
\newtheorem{definition}[theorem]{Definition}
\newtheorem{remark}[theorem]{Remark}

\let\ge\geqslant
\let\le\leqslant
\newcommand{\R}{\mathbb{R}}
\newcommand{\Z}{\mathbb{Z}}
\newcommand{\D}{\mathbb{D}}
\newcommand{\dd}{\mathrm d}
\newcommand{\dt}{\partial_t}

\newcommand{\Div}{\operatorname{div}}

\newcommand{\norm}[1]{\left\lVert#1\right\rVert}
\newcommand{\abs}[1]{\left\lvert#1\right\rvert}
\allowdisplaybreaks
\title[Linear ill-posedness for 3D free-boundary ideal MHD]{%
Linear Hadamard ill-posedness of the 3D free-boundary incompressible
ideal MHD at a rotating equilibrium}

\author{Chengchun Hao}
\address{State Key Laboratory of Mathematical Sciences, Academy of Mathematics and Systems
Science, Chinese Academy of Sciences, Beijing 100190, China
\and
School of Mathematical Sciences, University of Chinese Academy of Sciences, Beijing 100049, China}
\email{hcc@amss.ac.cn}
\date{}


\begin{document}
\begin{abstract}
	We prove that the linearized free-boundary problem for the incompressible ideal
	magnetohydrodynamic (MHD) equations is Hadamard ill-posed in three dimensions at the
	rotating equilibrium $u_0=x^\perp$, $H_0=b x^\perp$ ($0<b<1$) on the flat periodic
	cylinder $\mathbb D\times S^1_L$; the Taylor sign condition fails nondegenerately.  For
	each fixed angular index $m\ge0$ and all large axial wavenumbers $k$ there is an
	eigenvalue $\lambda_k$ with $\operatorname{Re}\lambda_k=\sqrt{(1-\beta)k}\,(1+O(k^{-1}))$,
	$\beta=b^2$, admitting at fixed $m$ a sharp expansion in powers of $k^{-1/2}$ whose
	remainder is not uniform in $m$; on the cone $m\le\nu_0\sqrt k$ with
	$\nu_0<\mu_\ast:=\sqrt{(1-\beta)/\beta}$ the leading term
	$\sqrt{(1-\beta)k-\beta m^2}$ is uniform in $m$.  For every Sobolev exponent $\mu_0\ge0$
	and time $t_0>0$ there are data tending to zero in $H^{\mu_0}$, with elevation in
	$H^{\mu_0+1/2}$, whose velocity at $t_0$ is unbounded in $H^{\mu_0}$; Hadamard
	well-posedness fails.  The magnetic tension $b^2m^2$ does not grow with $k$ while the
	Rayleigh--Taylor drive does, and at $k=0$ the two-dimensional dispersion relation is
	recovered.  The growing branch is classified across the Kruskal--Schwarzschild
	transition, with degenerate roots on the imaginary axis.  For the axial field
	$H_0=Be_3$ with $m=0$ every root lies on the real or imaginary axis and
	$\operatorname{Re}\Lambda\le(2|B|)^{-1}$; for $m\ne0$ at $k=0$ the field drops out and
	the Euler rate $\sqrt{m-1}$ returns.
\end{abstract}

\maketitle

\section{Introduction}

We consider the free boundary problem for the incompressible ideal
magnetohydrodynamic equations (MHD).  It asks for a domain
$\Omega_t\subset\R^3$, divergence-free velocity and magnetic fields $u$ and $H$
(we absorb the factor $\mu_{\rm perm}^{-1/2}$ into $H$, where $\mu_{\rm perm}$ is
the magnetic permeability), and a scalar pressure $p$, such that with $P:=p+\tfrac12|H|^2$ the total
pressure,
\begin{align}
	\dt u+u\cdot\nabla u+\nabla P&=H\cdot\nabla H &&\text{in }\Omega_t, \label{eq:mhd-mom}\\
	\dt H+u\cdot\nabla H&=H\cdot\nabla u &&\text{in }\Omega_t, \label{eq:mhd-ind}\\
	\Div u=\Div H&=0 &&\text{in }\Omega_t, \\
	\dt\Gamma=u\cdot N,\quad H\cdot N&=0,\quad P=0
	&&\text{on }\Gamma_t:=\partial\Omega_t , \label{eq:mhd-bc}
\end{align}
where $N$ is the outward unit normal to $\Gamma_t$.
In this paper the reference domain is the flat periodic quotient
$\Omega=\mathbb D\times S^1_L$ of Section~\ref{s:stat}.

\subsection{The problem, and the theory of the stable regime}

When $\nabla_NP\le-c_0<0$ on $\Gamma_t$ for some constant $c_0>0$ (the Taylor sign
condition) this problem is
locally well-posed in Sobolev spaces in every dimension, by the work of
\cite{Wu97,Wu99,CL,Lind05} for the fluid case and of \cite{IPTmhd} for the
MHD case, the latter in arbitrary space dimension $d$ and at the sharp
Sobolev regularity threshold $s>d/2+1$.  On the Euler side this regime has since been reached by
other routes as well: \cite{CS07} prove local well-posedness in Sobolev spaces for the
three-dimensional free-surface problem, with or without surface tension, for arbitrary
data and without any irrotationality assumption, and \cite{SZ08} obtain the
corresponding a priori estimates from a geometric formulation of the problem.  For the
three-dimensional MHD problem specifically, Hao and
Yang \cite{HY26} recently proved local Hadamard well-posedness under the Taylor sign
condition for $5/2<s<4$, together with non-uniform dependence of the solution map; their
domains are diffeomorphic to the closed ball and their hypothesis fails at the equilibrium
\eqref{eq:steady0}, so their result does not apply here but provides the natural positive
counterpart to the present ill-posedness.

The Euler counterpart of this paper, treating $H_0=0$, is given in \cite{Hao26Euler}: the
mechanism and the notation are shared with it, and the magnetic additions are the
genuinely magnetic perturbations $H^1=(ibm/\Lambda)u^1$ of the magnetic field at $m\ne0$,
together with the
modified interior coefficients they produce, the dependence of the sharp expansion on
$\beta$, and the axial-field comparison of Section~\ref{s:axial}.  The proofs of
the linear estimates are given in full below; no result from \cite{Hao26Euler} is
used, and a reader needs it only for the Euler specialization.  Table~\ref{tab:euler}
records what is shared, what is magnetic, and what is new.

\begin{table}[htbp]
	\centering
	\renewcommand{\arraystretch}{1.2}
	\begin{tabular}{@{}l>{\raggedright\arraybackslash}p{9.6cm}@{}}
		\hline
		Layer & Content \\
		\hline
		Shared with \cite{Hao26Euler} &
		the exactness of the rotating equilibrium, the three boundary conditions, the
		co-rotating frequency $\Lambda=\lambda+im$, the reduction to \eqref{eq:red}, the
		rescaling and Rouch\'e scheme of Section~\ref{s:axisym}, and the boundary-layer
		norms of Lemma~\ref{lem:size}. \\
		Specific to MHD &
		the induction relation \eqref{eq:H} and the third boundary condition
		\eqref{eq:magbc}; the coefficients \eqref{eq:coef}, which carry $\beta$ and reduce
		to $a_1=\Lambda$, $B_a=\Lambda^2$, $\kappa=2$ at $m=0$; the $\beta$-dependence of
		the coefficients $\eta_j$ in
		\eqref{eq:sharp}; the Kruskal--Schwarzschild transition of
		Proposition~\ref{prop:KScross}; Section~\ref{s:axial}. \\
		Established here &
		that the toroidal field $H_0=bx^\perp$, whose tension $b^2m^2$ does not grow with
		$k$, does not restore Hadamard well-posedness at this equilibrium; and that the
		axial field $H_0=Be_3$ removes the growth in the axisymmetric class, while at
		$k=0$ the non-axisymmetric modes keep the Euler rate. \\
		\hline
	\end{tabular}
	\caption{The Euler framework, the magnetic content, and the conclusions that are new
		in this paper.}
	\label{tab:euler}
\end{table}

The sign condition is not a technical convenience. In \cite{Ebin87} Ebin showed that for a
rigidly rotating disc the linearized problem about a stationary solution with $\nabla_Np=1$
has solutions growing like $e^{\sqrt{n-1}\,t}$; this was revisited in \cite{Ebin88} for the
Rayleigh--Taylor and Kelvin--Helmholtz problems, and carried over to the two-dimensional
free boundary problem for ideal MHD by Hao and Luo \cite{HL}, who work with the same
rotating disc and the field $H_0=ibz_{\rm HL}=b\,x^\perp$, where
$z_{\rm HL}=x_1+ix_2$ is their complex coordinate and $b$ their field
strength divided by the square root of the magnetic permeability (denoted $\mu_0$ in
\cite{HL}, $\mu_{\rm perm}$ here), and whose ill-posedness theorem is proved for
$\mu_{\rm perm}\gg \tilde b^2$, where $\tilde b$ is their field strength, i.e.\ for the
normalized field much weaker than the fluid
rotation, equivalently $0<b^2\ll1$ in the notation of Section~\ref{s:stat}.  They
construct initial data, tending to the rotating state in $C^\infty$, whose solutions are
unbounded in $H^z$, $z\ge2$, at every prescribed positive time, uniformly in the vacuum
permeability.  Their linear analysis is compared with the Eulerian reduction of
Section~\ref{s:2d} in Remark~\ref{rem:hlcompare}.

The results just cited for the Euler and ideal MHD free-boundary problems are
two-dimensional; the three-dimensional Euler counterpart is treated in
\cite{Hao26Euler}.  On the Euler side the gap is
acknowledged in the recent
literature: \cite[Section 1]{IPT} write that ``a classical result of Ebin provides a
specific ill-posedness scenario with $a\le0$ and gives strong evidence that the free
boundary Euler equations are ill-posed unless $a\ge0$; this is widely believed to be
true, though we are not aware of any work proving it in full generality'' (their $a$ is our
$a=-\nabla_NP$).  The question asked here is the corresponding three-dimensional
statement for ideal MHD: whether a tangential background magnetic field can restore
well-posedness in three dimensions when the Taylor sign condition fails.  For the
rotating equilibrium \eqref{eq:steady0}, in which the toroidal field does not act on
the axial wavenumber, the answer is negative: the linearized problem is Hadamard
ill-posed in every Sobolev space (Theorem~\ref{thm:lin}).

\subsection{The equilibrium and the mechanism}

We work on the flat product $\Omega=\D\times S^1_L$, which is topologically a solid torus
and is the natural three-dimensional carrier for this construction: it is the periodic
quotient of the embedded solid cylinder $\{r<1,\ 0<x_3<L\}\subset\R^3$, and the induced
metric of that cylinder is exactly the product metric (Proposition~\ref{prop:stat},
Remark~\ref{rem:torus}).  All statements are intrinsic to this flat quotient.  The fields
\begin{equation}\label{eq:steady0}
	u_0(x)=x^\perp,\quad H_0(x)=b\,x^\perp,\quad
	P_0(x)=\tfrac12(1-b^2)\big(r^2-1\big),\quad 0<b^2<1,
\end{equation}
solve \eqref{eq:mhd-mom}--\eqref{eq:mhd-bc} exactly on $\D\times S^1_L$, and they
violate the Taylor sign condition non-degenerately,
$a=-\nabla_NP_0=-(1-b^2)<0$ on $\{r=1\}$ (Proposition~\ref{prop:stat}); a ball would not
do, see Remark~\ref{rem:sphere}, and the threshold $b^2=1$ is sharp, see
Remark~\ref{rem:sharpb}.

Three observations constitute the whole of the linear analysis, and all of them concern
the Eulerian linearization.

\textbf{(i) The kinematic condition.}  The free surface is advected by the full
velocity, so $\partial_th+(u_0\cdot\nabla)h=u^1\cdot N$, where $h$ is the elevation of
the free surface above $\Gamma_0$; for a mode $e^{\lambda t+im\theta+ikx_3}$ this reads
$\Lambda h=u_r(1)$ with the co-rotating frequency $\Lambda=\lambda+im$ and the radial
component $u_r$ of $u^1$, while the dynamic condition reads
$P^1(1)=-(1-b^2)h$.  Retaining the advection term is essential; dropping it destroys
the agreement with the two-dimensional results of \cite{HL,LiuLuo}.  There is in
addition a \emph{third} boundary condition, $H\cdot N=0$, which has no Euler
counterpart; its linearization is derived in Section~\ref{ss:bc} and is satisfied
identically for $\Lambda\ne0$ by the construction below.

\textbf{(ii) The induction equation is algebraic.}  It gives
$H^1=(ibm/\Lambda)u^1$; see \eqref{eq:H}.  In particular, for $b\ne0$ the magnetic
perturbation vanishes identically precisely for the axisymmetric modes $m=0$: those are hydrodynamic
perturbations of a magnetized equilibrium, the field acting only through the effective
gravity $1-b^2$.  For $m\ne0$ the perturbation is genuinely magnetic.  In either case
$u_3\ne0$, so the instability cannot be carried by horizontal perturbations.

\textbf{(iii) The axial modes grow at the Rayleigh--Taylor rate with reduced gravity.}
For every fixed $m\ge0$ the total pressure satisfies the modified Bessel equation
\eqref{eq:red}, and the growth rate is $\sqrt{(1-b^2)k}\,(1+O(k^{-1}))$, unbounded in
$k$ (Theorem~\ref{thm:axisym}).  Here $a_1$ and $B_a$ are the coefficients of
\eqref{eq:red}, $\kappa$ is the interior coefficient of \eqref{eq:comp}, and for $m=0$
they reduce to $a_1=\Lambda$, $B_a=\Lambda^2$, $\kappa=2$, so that \eqref{eq:comp} is
\emph{literally} the system of
the fluid case, the only effect of the field being the replacement $1\mapsto1-b^2$ in the
spectral condition.  For $m\ne0$ the field also enters the interior equation, through
$a_1=\Lambda+b^2m^2/\Lambda$ and $\kappa=2-2ib^2m/\Lambda$; the growth rate is
nevertheless the same to leading order.  In both cases this is the Rayleigh--Taylor law
$\gamma=\sqrt{|a|k}$ with effective gravity $|a|=1-b^2$: a toroidal field parallel to the
rotation reduces the growth rate but does not remove it, for any fixed $m$.

Beyond the leading rate we obtain the sharp expansion \eqref{eq:sharp}, valid to any
order in $k^{-1/2}$ with coefficients polynomial in $m$.  At $b=0$ the constant term is
$-im$ and the next corrections reduce to $-\tfrac54k^{-1/2}$, $imk^{-1}$,
$\frac{8m^2+21}{32}k^{-3/2}$ and $\frac{im}{2}k^{-2}$, the values for the
rotating Euler problem obtained from \eqref{eq:DR} with $a_1=\Lambda$, $\kappa=2$.

\subsection{Linear results}

Throughout, \emph{ill-posed} is meant in the Hadamard sense; for the linearized
problem this is the unboundedness of the solution operator at a fixed positive
time, and it does not depend on the regularity of the data.  For every Sobolev exponent
$\mu_0\ge0$ and every time $t_0>0$ there is a
sequence of real-valued data for the linearized problem \eqref{eq:lin}--\eqref{eq:dyn},
tending to $0$ in $H^{\mu_0}$ (with the elevation measured in $H^{\mu_0+1/2}$), whose
solutions are unbounded in $H^{\mu_0}$ at the fixed time $t_0$; the solution operator at
$t_0$ is therefore unbounded, and the linearized problem is not Hadamard well-posed
(Theorem~\ref{thm:lin}).  The modes driving it are the axial ones of
Theorem~\ref{thm:axisym}: for each fixed $m$, the root of the dispersion relation is
unique in a disc of fixed size after the rescaling $\zeta=\Lambda/\sqrt k$, with
$\Lambda=\lambda+im$ the co-rotating eigenvalue, and it has the
sharp expansion
\[
\Lambda_k=\sqrt{(1-\beta)k}
-\frac{5-\beta+2\beta m^2}{4\sqrt{1-\beta}}\,\frac1{\sqrt k}
+\frac{im(1+\beta)}{1-\beta}\,\frac1k+O(k^{-3/2})
\]
of Theorem~\ref{thm:root}, which is stated there to any order in $k^{-1/2}$.  The expansion is stated at fixed $m$ and its remainder is not uniform in $m$ (Remark~\ref{rem:uniformm}); only the leading term is
uniform on the cone $m\le\nu_0\sqrt k$, with $\nu_0$ any fixed constant satisfying
$\nu_0<\mu_\ast$ (Corollary~\ref{cor:uniformm}), so the instability is not tied to a
bounded angular index: for $m=\nu\sqrt k$ with scaled index $\nu=m/\sqrt k<\mu_\ast$ the
rate is $\sqrt{(1-\beta)-\beta\nu^2}\,\sqrt k\,(1+o(1))$.  At the Kruskal--Schwarzschild
value $\delta=(1-\beta)-\beta\nu^2=0$ itself, where $\delta$ is the signed distance to
the cutoff in the scaled variable, Proposition~\ref{prop:KScross} describes the
transition: in the continuous parameter $k$, along $m=\mu_\ast\sqrt k$, the rate tends to
the finite value $\Lambda_\ast=\sqrt{(1/\beta+2\beta+1)/2}$ as $k\to\infty$, and growth ceases below
$\delta=-g(\mu_\ast)/k+O(k^{-3/2})$, where $g$ is the function defined in
\eqref{eq:gmu}; this is a shift of order $1/k$ below $\delta=0$; across the
intervening window $\operatorname{Re}\Lambda_k$ rises from $0$ to $\Lambda_\ast$.  Since
consecutive integers change $\delta$ by $2\beta\mu_\ast k^{-1/2}+O(1/k)$, while the
transition is confined to a band of width $O(k^{-3/2})$ in $\delta$, equivalently
$O(k^{-1/2})$ in $k\delta$, at most one admissible
integer lies in it, so the branch stops growing within one mode of the cutoff.  The description is
local in the scaled variable: since $\Lambda^2+\beta m^2$
vanishes at the Alfv\'en points $\Lambda=\pm i\sqrt\beta\,m$, with $\Lambda=\lambda+im$
the co-rotating eigenvalue, the full spectrum in a fixed neighborhood of those
points is not classified: the neutral family on the imaginary axis is identified
in Section~\ref{s:axisym}, while Proposition~\ref{prop:specequiv} identifies any
growing mode there with a zero of $F$.

The two-dimensional case is the anchor for all of this and the explanation of what goes
wrong in three dimensions.  Taking the limit inside the reduction at $k=0$ reproduces
\emph{exactly} the dispersion relation of \cite{LiuLuo}: $e_\theta$ denoting the azimuthal
unit vector, the magnetic tension contributed by the equilibrium field $H_0=br e_\theta$
is proportional to $(H_0\cdot\varkappa)^2=b^2m^2$, independent of the axial direction.
The two-dimensional growth rates are therefore bounded, and only finitely many modes are
unstable (Section~\ref{s:2d}).  Boundedness is what makes the two-dimensional Eulerian
problem of \cite{LiuLuo} tractable; it is also what is lost here, because the axial
wavenumber $k$ is a free parameter and $(H_0\cdot\varkappa)^2$ does not grow with it,
whereas the Rayleigh--Taylor drive $|a|\,|\varkappa|\asymp|a|k$ does.  In particular, this
linear ill-posedness excludes linear Hadamard well-posedness in the Sobolev framework of
this paper.

The instability is a high-axial-frequency effect.  The modes driving
Theorem~\ref{thm:lin} have $k=k_n=2\pi n/L\to\infty$ and boundary layers of width
$1/k$; since $n$ is unbounded for every fixed $L$, the construction applies to any
periodic cylinder, but it uses the translation invariance of the axial direction.  It
therefore does not extend to compact domains without a periodic direction: on a ball,
for instance, the equilibrium \eqref{eq:steady0} does not exist with $P=0$ on the
boundary (Remark~\ref{rem:sphere}).

\subsection{Field orientation: what the field stabilizes and what it does not}

Within the axisymmetric class the orientation of $H_0$ relative to $\varkappa$ is
what matters (outside that class the axial field does not stabilize the
$x_3$-independent modes, Remark~\ref{rem:axmnonzero}).  Section~\ref{s:axial} treats the equally exact equilibrium
\begin{equation*}
	u_0=x^\perp,\qquad H_0=B e_3,\qquad P_0=\tfrac12(r^2-1),
\end{equation*}
for which $(H_0\cdot\varkappa)^2=B^2k^2$; as throughout that section, the modes
considered there are axisymmetric ($m=0$).  There the tension dominates the drive.  For
fixed $B\ne0$ and $k\to\infty$ there is no root with $|\Lambda|=O(\sqrt k)$: on the
Rayleigh--Taylor branch a root with $|\Lambda|=O(\sqrt k)$ obeys
$\Lambda^2=k-\tfrac12-B^2k^2+O(1)$, which can be positive only in the window
$k\lesssim B^{-2}$ (Theorem~\ref{thm:axial}).  The remaining large-$k$ roots are
Alfv\'enic, purely imaginary to leading order, and in fact every root of the dispersion
relation lies on the real or the imaginary axis, with
$\sup_{k>0}\operatorname{Re}\Lambda\le\frac1{2|B|}$
(Theorem~\ref{thm:axbranch} and Corollary~\ref{cor:axbound}).  This is the
classical Kruskal--Schwarzschild stabilization \cite{KS54,Chandra61}, here on a compact rotating
three-dimensional domain.

The stabilization is a joint effect of field alignment \emph{and} azimuthal symmetry.  For
$m\ne0$ and $k=0$ the axial field does not stabilize: the induction relation forces
$H^1\equiv0$, $\tfrac12|H|^2$ is a constant, and the perturbation equations are exactly
those of the rotating Euler problem at $a=-1$, whose rate is $\sqrt{m-1}$ and is unbounded
in $m$ (Remark~\ref{rem:axmnonzero}).  Thus, for the axisymmetric modes, orientation
rather than dimension controls the instability; for $k=0$ the axial field drops out
for every $m\ne0$.  The construction of this paper rests on a
background field orthogonal to the axial wave vector, for which
$(H_0\cdot\varkappa)^2=b^2m^2$ does not grow with $k$; the non-collinearity
condition $|h\times\hat h|>0$ of \cite{LiuXin}, with $\hat h$ the vacuum magnetic field,
is a different mechanism again, requiring a nonzero vacuum field.

\subsection{Relation to the well-posed theory and to the literature}

Our ill-posedness statements concern
the Eulerian $H^{\mu_0}$-norm of the solution operator
of the linearized problem at a fixed time $t_0>0$; they exclude Hadamard
well-posedness \emph{in this Sobolev framework}.  The three-dimensional
well-posedness theorem of \cite{LiuXin} requires $|h\times\hat h|>0$ with $\hat h$ the
vacuum field; our boundary condition $P=0$ corresponds to $\hat h\equiv0$, so
$|h\times\hat h|=0$ and that theorem does not apply.

In two dimensions Liu and Luo \cite{LiuLuo}
proved that the same circular equilibrium that is ill-posed in the \emph{Lagrangian}
framework (regularity of flow maps) is locally well-posed in the \emph{Eulerian} one,
provided the total magnetic field is non-degenerate on the free boundary and even though the
Rayleigh--Taylor sign condition fails; in three dimensions Liu and Xin \cite{LiuXin} obtained
local well-posedness for general interfaces under the non-collinearity condition.  Both
require the field to act as a second-order positive operator on the interface.  The
two-dimensional theorem, whose non-degeneracy hypothesis is a positive lower bound on the
total field strength there, applies to the $x_3$-independent ($k=0$) member of our
equilibrium: in the notation of \cite{LiuLuo}, $V=1$, $H=b$ and $\alpha=0$, which is
precisely the regime in which their dispersion relation (1.21) reduces to
\eqref{eq:2d-LiuLuo}, the vanishing vacuum field being the one of the boundary
condition $P=0$; on $\{r=1\}$ the hypothesis holds with $|H_0|=|b|>0$.  It is
nevertheless a two-dimensional statement and
carries no information on the three-dimensional axial modes that drive the instability.

The same regime has been reached for interfaces in ideal MHD.  A priori estimates for
the free-boundary problem of incompressible inviscid MHD are given in \cite{HL14}; the
linearized plasma-vacuum interface problem in ideal incompressible MHD is well-posed in
Sobolev spaces under a stability condition imposed at each point of the interface
\cite{MTT14}; the current-vortex sheet is nonlinearly stable under the Syrovatskij
condition \cite{SWZ18}; the plasma-vacuum interface problem for ideal incompressible MHD
is shown to be well-posed \cite{SWZ19}; and the free-boundary problem for ideal
compressible MHD, non-relativistic and relativistic, is treated in \cite{TW21}.  In each
of these results the field is tangent to the interface and does not degenerate there
(non-collinear across a plasma-vacuum interface, Syrovatskij-stable for a current-vortex
sheet).  In the present problem the second side is empty, since $P=0$ means a vanishing
vacuum field, and the equilibrium field, though tangent and non-vanishing, is orthogonal
to the axial wave vector, so that the tension $(H_0\cdot\varkappa)^2$ does not grow with
the wavenumber.

The Eulerian stabilization of \cite{LiuLuo} is therefore not in conflict with what follows,
and neither is the two-dimensional ill-posedness of \cite{HL}: the three frameworks differ
in the class of admissible data and in the topology, not in the equilibrium.  What is
proved below is an ill-posedness statement for one equilibrium, \eqref{eq:steady}, on one
domain, the flat periodic cylinder $\D\times S^1_L$.  

\subsection{Notation}

Throughout, $r=(x_1^2+x_2^2)^{1/2}$ and $\Omega=\D\times S^1_L$ with $\D=\{r<1\}$ and
$S^1_L=\R/L\Z$, and $\Gamma_0=\{r=1\}\times S^1_L$ denotes the fixed boundary; since the base solution is stationary, we use the same letter $\Omega$
for the reference and the current configuration.  We write
$J(x_1,x_2,x_3)=(-x_2,x_1,0)$, so that $J=\operatorname{rot}_\theta$ generates
rotations about the $x_3$-axis.  We write $\|f\|_s$ for the $H^s$-norm, omitting
the domain when it is clear from the context.  We set $\beta:=b^2$ throughout, and
$\mu_0\ge0$ denotes the Sobolev exponent of Theorem~\ref{thm:lin}, not the magnetic
permeability (written $\mu_{\rm perm}$ here).  Here and below $I_m$ is the modified
Bessel function of the first kind of order $m$, and $J_m$ is the Bessel function of the
first kind of order $m$.  The mode ansatz
\eqref{eq:mode0} allows $m\in\Z$, but all statements are made for $m\ge0$: the
linearized operator has real coefficients in Cartesian variables, so the modes with
$m<0$ are the complex conjugates of those with $m>0$ and carry the same growth rate;
since $z I_{m-1}(z)/I_m(z)$ is even in $z$, \eqref{eq:DR} depends on $k$ through $k^2$
only, so the fixed-$k$ conjugation is legitimate.  In Sections~\ref{s:axisym} and
\ref{s:axial}, where the dispersion relation is analyzed, the axial wavenumber $k$ is
treated as a real positive parameter; the statements there apply in particular to the
admissible wavenumbers $k\in(2\pi/L)\Z$ of the problem on $\Omega$.  The real-valued construction in
Theorem~\ref{thm:lin} instead takes real and imaginary parts of a single complex mode
and uses no $m\mapsto-m$ symmetry (see the end of its proof; the case $m=0$ is written
out in Remark~\ref{rem:realsol}).  A word on two
abuses of notation.
The same letter $J$ denotes the field $x^\perp\in\R^3$ and the matrix acting on frame
components by $Ju=(-u_\theta,u_r,0)$, equivalently on Cartesian components by
$Jv=(-v_2,v_1,0)$, which is its Jacobian; the two are distinguished
by their arguments.  
Two angular derivatives are used.  $\partial_\theta=x^\perp\cdot\nabla$ denotes the
full derivative of a vector field, including the change of frame, so that
$\partial_\theta w=Jw$ for a $\theta$-independent field;
$D_\theta$ denotes the derivative of the frame components alone, with the connection
term written separately as $J$ (see \eqref{eq:Emom}).  For scalar quantities the two
coincide; on a $\theta$-independent field $D_\theta=0$, whereas $\partial_\theta=J$
need not vanish.
The symbols used throughout are collected in the following list.

\begin{center}
	\small
	\renewcommand{\arraystretch}{1.1}
	\begin{tabular}{@{}l>{\raggedright\arraybackslash}p{11.6cm}@{}}
		\hline
		Symbol & Meaning \\
		\hline
		$\Omega,\ \Gamma_0,\ \D,\ S^1_L$ & $\D\times S^1_L$; $\{r=1\}\times S^1_L$; $\{r<1\}$; $\R/L\Z$ \\
		$\Lambda,\ \lambda$ & co-rotating eigenvalue $\lambda+im$; growth rate $\lambda$ \\
		$m,\ k$ & angular index; axial wavenumber $k\in(2\pi/L)\Z$ \\
		$\zeta,\ \mu,\ \mu_\ast$ & $\Lambda/\sqrt k$; $m/\sqrt k$; $\sqrt{(1-\beta)/\beta}$ \\
		$\delta,\ g$ & $(1-\beta)-\beta\mu^2$; the function \eqref{eq:gmu} \\
		$\beta,\ b,\ B$ & $b^2$; strength of $H_0=b x^\perp$; strength of $H_0=Be_3$ \\
		$a_1,\ B_a,\ \kappa,\ D_a$ & the coefficients \eqref{eq:coef} of the reduced system; $D_a$ of \eqref{eq:Da} \\
		$\varkappa$ & wave vector $(m/r)e_\theta+ke_3$, not the coefficient $\kappa$ \\
		$z,\ Q,\ R$ & $k\sqrt Q$ with $Q=1+t^2$; the ratio $zI_{m-1}(z)/I_m(z)$ \\
		$P,\ p$ & total pressure $P=p+\tfrac12|H|^2$; $p$ denotes $P^1$ in the reduction \\
		$\mu_0,\ \mu_{\rm perm}$ & Sobolev exponent; magnetic permeability (distinct) \\
		$F,\ \mathcal G$ & dispersion functions of the toroidal \eqref{eq:F} and of the axial equilibrium \\
		\hline
	\end{tabular}
\end{center}

Auxiliary facts on the modified Bessel functions are collected in
Appendix \ref{app:tools}.

\section{The stationary solution}\label{s:stat}

\begin{proposition}[Stationary solution]\label{prop:stat}
	Let $L>0$ and let $\Omega=\D\times S^1_L$ be the flat product of the unit disc with a
	circle of length $L$, that is, the periodic quotient of the embedded solid cylinder
	$\{r<1,\ 0<x_3<L\}\subset\R^3$, whose induced metric is the product metric; let $b\in\R$ with $b^2<1$.  Then
	\begin{equation}\label{eq:steady}
		u_0(x)=J(x)=x^\perp,\qquad H_0(x)=b\,x^\perp,\qquad
		P_0(x)=\tfrac12(1-b^2)\big(r^2-1\big)
	\end{equation}
	is an exact solution of \eqref{eq:mhd-mom}--\eqref{eq:mhd-bc} on the fixed domain
	$\Omega$, with both boundary conditions satisfied: $u_0\cdot N=H_0\cdot N=0$ and
	$P_0=0$ on $\{r=1\}$.
\end{proposition}

\begin{proof}
	$\Div J=0$.  Since $J\cdot\nabla=\operatorname{rot}_\theta$ and
	$J\cdot N=(-x_2,x_1,0)\cdot(x_1,x_2,0)/r=0$ on $\{r=1\}$, the boundary is stationary
	and the kinematic condition holds.  Direct computation gives
	$\partial_1u_0=(0,1,0)$, $\partial_2u_0=(-1,0,0)$, hence
	\[
	(u_0\cdot\nabla)u_0=-x_2(0,1,0)+x_1(-1,0,0)=(-x_1,-x_2,0)=-\nabla\Big(\tfrac12r^2\Big),
	\]
	and therefore $(H_0\cdot\nabla)H_0=b^2(u_0\cdot\nabla)u_0$.  Consequently
	\[
	\nabla P_0=(H_0\cdot\nabla)H_0-(u_0\cdot\nabla)u_0
	=(1-b^2)(x_1,x_2,0)=\nabla\Big[\tfrac12(1-b^2)(r^2-1)\Big],
	\]
	which is \eqref{eq:steady}.  The induction equation \eqref{eq:mhd-ind} holds as well:
	for the stationary fields it reads $u_0\cdot\nabla H_0=H_0\cdot\nabla u_0$, and both
	sides equal $b\,(u_0\cdot\nabla)u_0$ because $H_0=bu_0$.  Finally $P_0|_{r=1}=0$ and
	$H_0\cdot N=b\,u_0\cdot N=0$.
\end{proof}

\begin{remark}[The Taylor coefficient]
	Since $\nabla P_0=(1-b^2)(x_1,x_2,0)$ and $N=(x_1,x_2,0)/r$, one has
	$\nabla_NP_0=r(1-b^2)=1-b^2$ on $\{r=1\}$, so
	\begin{equation}\label{eq:a}
		a:=-\nabla_NP_0=b^2-1<0
	\end{equation}
	on the whole free boundary, for every $b^2<1$.  The Taylor sign condition is therefore
	violated, and violated non-degenerately.  This is the three-dimensional counterpart of
	\cite[$(1.3)$]{HL}, with the identical value of $a$.
\end{remark}

\begin{remark}[Why not a sphere]\label{rem:sphere}
	The choice of $\Omega$ is forced.  For a rigid rotation $u_0=\omega\times x$ with
	angular velocity vector $\omega\in\R^3$ and $H_0=bu_0$, the total pressure of the base
	state is, up to an additive constant,
	\[
	P=(b^2-1)\Big[\tfrac12(\omega\cdot x)^2-\tfrac12|\omega|^2|x|^2\Big],\qquad
	\nabla P=(b^2-1)\big[(\omega\cdot x)\omega-|\omega|^2x\big],
	\]
	since $\nabla P=(H_0\cdot\nabla)H_0-(u_0\cdot\nabla)u_0=(b^2-1)(u_0\cdot\nabla)u_0$.
	The level sets of $P$ are $\{|\omega\times x|=\mathrm{const}\}$, i.e.\ cylinders
	coaxial with $\omega$, not spheres.  Hence a rigidly rotating \emph{ball} is not a
	solution of the three-dimensional free boundary problem with $P=0$ on the boundary;
	the only spherical cases are the trivial one $\omega=0$ and the degenerate one $b^2=1$,
	in both of which $\nabla P\equiv0$ and $a=0$.
	
	There is a second, magnetohydrodynamic-specific reason.  If a static equilibrium
	satisfied $H|_{\partial\Omega}=0$, then $\nabla P=(H\cdot\nabla)H$ would vanish at every
	boundary point, so $a\equiv0$ on $\partial\Omega$ and the non-degenerate violation
	\eqref{eq:a} would be lost.  On the flat product $\D\times S^1_L$ this is not an issue, since
	$H_0=bu_0$ is tangential to $\{r=1\}$ and nonzero there.
\end{remark}

\begin{remark}[Why not an embedded solid torus]\label{rem:torus}
	An embedded solid torus is excluded by the same mechanism.  A surface of revolution
	about the rotation axis on which $P_0$ is constant must lie on a level set of
	$r=|x^\perp|$, hence on a cylinder coaxial with the axis; a closed torus crosses a
	whole interval of values of $r$, so $P_0$ is non-constant on its boundary and the
	condition $P=0$ cannot hold.  The flat product $\D\times S^1_L$ is the periodic
	quotient of the embedded solid cylinder $\{r<1,\ 0<x_3<L\}\subset\R^3$, whose induced
	metric is exactly the product metric; the identification is the standard idealization
	of a long column of plasma.  The unboundedness of the growth rate uses the unbounded
	axial wavenumber $k$, and is therefore tied to the translation invariance of the
	cylinder.
\end{remark}

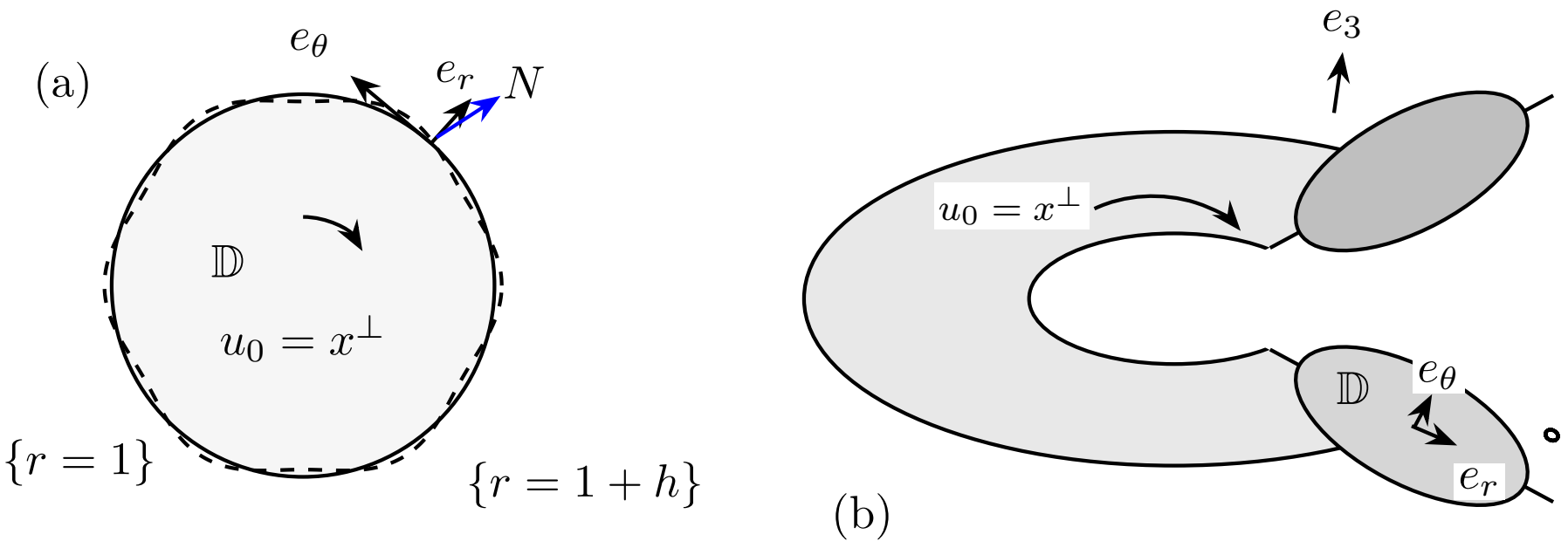
\begin{figure}[htbp]
	\centering
	\begin{tikzpicture}[>=Stealth,line join=round,font=\small]
		\begin{scope}
			\fill[gray!7] (0,0) circle (1.45);
			\draw[thick] (0,0) circle (1.45);
			\draw[dashed,thick] plot[domain=0:360,samples=200,smooth]
			({(1.45+0.055*cos(6*\x))*cos(\x)},{(1.45+0.055*cos(6*\x))*sin(\x)});
			\coordinate (P) at (48:1.45);
			\draw[->,thick] (P) -- ++(48:0.46);
			\node[below right] at ($(P)+(98:0.76)$) {$e_r$};
			\draw[->,thick] (P) -- ++(140:0.80) node[above left] {$e_\theta$};
			\draw[->,thick,blue] ($(P)+(48:0.06)$) -- ++(33:0.58);
			\node[right] at ($(P)+(48:0.58)+(0.02,0.03)$) {$N$};
			\draw[->,thick] (0,0.52) arc (90:30:0.52);
			\node at (0,-0.40) {$u_0=x^\perp$};
			\node at (162:0.60) {$\mathbb D$};
			\node[below left] at (-0.98,-1.03) {$\{r=1\}$};
			\node[below right] at (1.10,-1.20) {$\{r=1+h\}$};
			\node at (-1.82,1.52) {(a)};
		\end{scope}
		\begin{scope}[xshift=6.6cm,yshift=-0.10cm,scale=1.10]
			\fill[gray!18,even odd rule] (0,0) ellipse (2.55 and 1.15) (0,0) ellipse (1.00 and 0.45);
			\draw[thick] (0,0) ellipse (2.55 and 1.15);
			\draw[thick] (0,0) ellipse (1.00 and 0.45);
			\fill[white] (0,0) -- (3.30,1.77) -- (3.30,-1.77) -- cycle;
			\draw[thick] (0.66,0.35) -- (2.61,1.40);
			\draw[thick] (0.66,-0.35) -- (2.61,-1.40);
			\begin{scope}[shift={(1.635,0.877)},rotate=28.2]
				\fill[gray!50] (0,0) ellipse (0.88 and 0.40);
				\draw[thick] (0,0) ellipse (0.88 and 0.40);
			\end{scope}
			\begin{scope}[shift={(1.635,-0.877)},rotate=-28.2]
				\fill[gray!32] (0,0) ellipse (0.88 and 0.40);
				\draw[thick] (0,0) ellipse (0.88 and 0.40);
				\draw[dashed,thick] plot[domain=0:360,samples=170,smooth]
				({0.88+0.045*cos(6*\x)},{0.40+0.035*sin(6*\x)});
				\draw[->,thick] (0,0) -- (0.34,0.03);
				\node[below right,fill=white,inner sep=1pt] at (0.37,-0.09) {$e_r$};
				\draw[->,thick] (0.02,0) -- (0.02,0.26);
				\node[above,fill=white,inner sep=1pt] at (0.06,0.28) {$e_\theta$};
				\node at (-0.48,0.04) {$\mathbb D$};
			\end{scope}
			\draw[->,thick] (1.10,1.28) -- ++(0.06,0.42);
			\node[above,fill=white,inner sep=1pt] at (1.16,1.76) {$e_3$};
			\draw[->,thick] (-0.55,0.62) arc (125:30:0.70 and 0.48);
			\node[left,fill=white,inner sep=1pt] at (-0.58,0.64) {\scriptsize $u_0=x^\perp$};
			\node at (-2.15,-1.50) {(b)};
		\end{scope}
	\end{tikzpicture}
	\caption{Geometry of $\Omega=\mathbb D\times S^1_L$.  (a) A cross-section at fixed
		$x_3$: the disc $\mathbb D$, the unperturbed boundary $\{r=1\}$, the displaced
		surface $\{r=1+h\}$, the frame $(e_r,e_\theta)$ and the normal $N$ at a boundary
		point, and the rotating flow $u_0=x^\perp$, which the field $H_0=b x^\perp$
		parallels.  (b) Cut-away view of $\Omega$ as a solid torus: the disc $\mathbb D$
		is swept along a circle of length $L$, on which $x_3$ is the coordinate and $e_3$
		the tangent, and the modes are $e^{ikx_3}$ with $k\in(2\pi/L)\mathbb Z$.  The
		drawing exhibits only the identification of $x_3=0$ with $x_3=L$; the metric used
		throughout is the induced metric of the cylinder segment before the identification,
		which is exactly the product metric (Remark~\ref{rem:torus}).}
	\label{fig:domain}
\end{figure}

The geometry and the notation used from here on are collected in Figure~\ref{fig:domain}.

\section{Linearization at the rotating magnetohydrodynamic steady state}

\subsection{The linearized system and the three boundary conditions}\label{ss:bc}

Let $\Omega=\D\times S^1_L$ and let \eqref{eq:steady} be the steady state of
Proposition~\ref{prop:stat}.  Write $u=u_0+u^1$, $H=H_0+H^1$, $P=P_0+P^1$ and
$\Gamma_t=\{r=1+h(\theta,x_3,t)\}$.  Linearizing \eqref{eq:mhd-mom}--\eqref{eq:mhd-bc}
about \eqref{eq:steady} gives
\begin{equation}\label{eq:lin}
	\begin{aligned}
		\dt u^1+(u_0\cdot\nabla)u^1+(u^1\cdot\nabla)u_0&=-\nabla P^1+(H_0\cdot\nabla)H^1
		+(H^1\cdot\nabla)H_0,\\
		\dt H^1+(u_0\cdot\nabla)H^1+(u^1\cdot\nabla)H_0&=(H_0\cdot\nabla)u^1+(H^1\cdot\nabla)u_0,\\
		\Div u^1=\Div H^1&=0 ,
	\end{aligned}
\end{equation}
and we look for modes
\begin{equation}\label{eq:mode0}
	u^1=e^{\lambda t+im\theta+ikx_3}u(r),\quad H^1=e^{\lambda t+im\theta+ikx_3}H(r),\quad
	P^1=e^{\lambda t+im\theta+ikx_3}p(r),
\end{equation}
with $m\in\Z$, $k\in\frac{2\pi}{L}\Z$, in the frame $(e_r,e_\theta,e_3)$ and with the
co-rotating frequency
\begin{equation}
	\Lambda:=\lambda+im\qquad\big(e^{\lambda t+im\theta}=e^{im\theta'}e^{\Lambda t},\ \
	\theta'=\theta-t\big).
\end{equation}
Since $u_0$ and $H_0$ are both linear in $x$, we have
$(u^1\cdot\nabla)u_0=Ju^1$, $(H^1\cdot\nabla)u_0=JH^1$,
$(u^1\cdot\nabla)H_0=bJu^1$ and $(H^1\cdot\nabla)H_0=bJH^1$, where
$Ju=(-u_\theta,u_r,0)$ in the frame $(e_r,e_\theta,e_3)$; also
$(u_0\cdot\nabla)=\partial_\theta$ and $(H_0\cdot\nabla)=b\partial_\theta$.

Equivalently, in the co-rotating frame $\theta'=\theta-t$: on the frame
components of a vector field write $\partial_\theta=D_\theta+J$, where
$D_\theta$ differentiates the components alone, and put
$\partial_\tau:=\partial_t+D_\theta$.  The linearized system then takes the form
\begin{equation}\label{eq:Emom}
	\partial_\tau v+2Jv+\nabla P^1=b\,D_\theta G+2b\,JG,\qquad
	\partial_\tau G=b\,D_\theta v ,
\end{equation}
with $v=u^1$ the velocity perturbation and $G=H^1$ the magnetic perturbation: substitute
$\partial_t+\partial_\theta=\partial_\tau+J$
and $\partial_\theta=D_\theta+J$ in \eqref{eq:lin}; in the induction equation
the two $JG$ terms and the two $bJv$ terms cancel.  This is the form in which
the connection terms are explicit.

There are \emph{three} boundary conditions, and all three are needed.  The free surface
is material, so
\begin{equation}\label{eq:kin}
	\Lambda h=u_r(1).
\end{equation}
Since $P_0=0$ and $\partial_rP_0(1)=1-b^2$ on $\{r=1\}$,
\begin{equation}\label{eq:dyn}
	p(1)=-(1-b^2)h .
\end{equation}
The third condition comes from $H\cdot N=0$ on $\Gamma_t$, and has no Euler
counterpart.  With the level-set function $\mathcal F=r-1-h$,
$\nabla\mathcal F=e_r-\frac{h_\theta}{r}e_\theta-h_{x_3}e_3$ and $H_0=br e_\theta$,
evaluating $H\cdot\nabla\mathcal F=0$ at $r=1+h$ gives
\[
H_0\cdot\nabla\mathcal F=-b\,h_\theta,\qquad H^1\cdot\nabla\mathcal F=H^1_r(1)+O(h^2),
\]
so that, to first order,
\begin{equation}\label{eq:magbc}
	H^1_r(1)=b\,h_\theta=ibm\,h .
\end{equation}
For $\Lambda\ne0$ the condition \eqref{eq:magbc} is satisfied \emph{identically}
by the solution of the induction equation, so on the growing spectrum the magnetic
field imposes no extra spectral constraint.  Eliminating $h$ from \eqref{eq:kin}--\eqref{eq:dyn} gives the
single spectral condition
\begin{equation}\label{eq:spec}
	\Lambda\,p(1)=-(1-b^2)\,u_r(1) ,
\end{equation}
which is the Euler condition with the Taylor coefficient $a=-(1-b^2)$ in place of
$a=-1$.

\begin{remark}[The advection term]
	The kinematic condition \eqref{eq:kin} must keep the advection $(u_0\cdot\nabla)h$;
	dropping it destroys the agreement with the two-dimensional results of
	\cite{HL,LiuLuo}.
\end{remark}

\subsection{Elimination of the magnetic perturbation}\label{ss:elim}

The induction equation is algebraic in $H^1$.  Taking the $r$-component of the second
line of \eqref{eq:lin} in the frame $(e_r,e_\theta,e_3)$, and using
$(\partial_\theta H^1)_r=\partial_\theta H^1_r-H^1_\theta$,
$(u^1\cdot\nabla)H_0=bJu^1$ and $(H^1\cdot\nabla)u_0=JH^1$,
\[
\lambda H_r+\big(\partial_\theta H\big)_r-bu_\theta
=b\big(\partial_\theta u\big)_r+\big(JH\big)_r
\;\Longrightarrow\;\Lambda H_r=ibmu_r ,
\]
because $\big(\partial_\theta H\big)_r=\partial_\theta H_r-H_\theta$ and
$\big(JH\big)_r=-H_\theta$ carry the same $-H_\theta$, while
$\big(\partial_\theta u\big)_r=\partial_\theta u_r-u_\theta=imu_r-u_\theta$
cancels the $-bu_\theta$.  The $\theta$- and $x_3$-components are identical.  Hence
\begin{equation}\label{eq:H}
	H^1_r=\frac{ibm}{\Lambda}u_r,\qquad H^1_\theta=\frac{ibm}{\Lambda}u_\theta,\qquad
	H^1_3=\frac{ibm}{\Lambda}u_3 ,
\end{equation}
so that $H^1=(ibm/\Lambda)u^1$, and $\Div H^1=(ibm/\Lambda)\Div u^1=0$ is automatic.
Combining \eqref{eq:H} with \eqref{eq:kin} gives
$H^1_r(1)=\frac{ibm}{\Lambda}u_r(1)=ibm\,h$, which is exactly \eqref{eq:magbc}.
Thus for $\Lambda\ne0$ all three boundary conditions of \eqref{eq:mhd-bc} are compatible with
\eqref{eq:lin}.
At $\Lambda=0$ the relation \eqref{eq:H} is void and \eqref{eq:magbc} becomes an
independent condition determining $h$; it is analyzed in Proposition~\ref{prop:neutral}.

\begin{remark}[Which modes are genuinely magnetic]
	By \eqref{eq:H}, for $b\ne0$ the magnetic perturbation $H^1\equiv0$ precisely when
	$m=0$: the axisymmetric modes are
	\emph{hydrodynamic} perturbations, the magnetic field acting only through the
	equilibrium (through $\partial_rP_0(1)=1-b^2$).  For $m\ne0$ the perturbation is
	genuinely magnetic, $H^1=(ibm/\Lambda)u^1\ne0$, and the horizontal block $a_1I+\kappa J$
	of \eqref{eq:comp}, with $I$ the $2\times2$ identity matrix, diagonalizes in
	$u_r\pm iu_\theta$, with eigenvalues $a_1\pm i\kappa$.  At $b=0$ the
	induction relation forces $H^1\equiv0$ for every mode with $\Lambda\ne0$, and the
	perturbation is hydrodynamic for every $m$.  The two cases are
	qualitatively different, but the reduction below covers both: \eqref{eq:red} is the
	same equation for every $m$, and the only difference lies in the coefficients
	\eqref{eq:coef}, which for $b\ne0$ are real precisely when $m=0$.
\end{remark}

\subsection{Reduction to one equation for the total pressure}\label{ss:red}

Substituting \eqref{eq:H} into the momentum equation of \eqref{eq:lin} (with
$D_\theta\mapsto im$, $\partial_3\mapsto ik$, $\partial_t\mapsto\lambda$) gives, in the frame
$(e_r,e_\theta,e_3)$ and with $'=\dd/\dd r$,
\begin{equation}\label{eq:comp}
	\left\{
	\begin{aligned}
		a_1 u_r-\kappa u_\theta+p'&=0, &&\qquad a_1 u_\theta+\kappa u_r+\tfrac{im}{r}p=0,\\
		B_a u_3+ik\Lambda p&=0, &&\qquad u_r'+\tfrac1r u_r+\tfrac{im}{r}u_\theta+iku_3=0 ,
	\end{aligned}
	\right.
\end{equation}
where 
\begin{equation}\label{eq:coef}
	a_1:=\Lambda+\frac{\beta m^2}{\Lambda}=\frac{B_a}{\Lambda},\qquad
	B_a:=\Lambda^2+\beta m^2,\qquad
	\kappa:=2-\frac{2i\beta m}{\Lambda} .
\end{equation}
The magnetic terms are exactly antisymmetric: the two horizontal equations form the
single complex equation $(a_1+i\kappa)(u_r+iu_\theta)=-p'+mp/r$.  For $m=0$ one has
$a_1=\Lambda$, $B_a=\Lambda^2$, $\kappa=2$, and \eqref{eq:comp} is \emph{literally} the
system of the Euler case, only the numerical coefficient in \eqref{eq:spec} being
changed.

Solving the first two equations for $u_r,u_\theta$ and inserting into the fourth,
exactly as in the fluid case, gives for the total pressure
\begin{equation}\label{eq:red}
	p''+\frac1r p'-\frac{m^2}{r^2}p=\frac{k^2\Lambda^2(a_1^2+\kappa^2)}{B_a^2}\,p,
	\qquad a_1^2+\kappa^2=\frac{B_a^2}{\Lambda^2}+\Big(2-\frac{2i\beta m}{\Lambda}\Big)^2 .
\end{equation}
For $b=0$ this is the Euler equation,
$p''+p'/r-(m^2/r^2)p=(k^2(\Lambda^2+4)/\Lambda^2)p$; and for $k=0$ it is the
\emph{harmonic} equation $p''+p'/r-(m^2/r^2)p=0$ for every $b$, whose regular solution
is $p=r^{|m|}$.

For $k\ne0$ the regular solution is
\begin{equation}\label{eq:I}
	p=I_m(z r),\qquad
	z=\frac{k\Lambda\sqrt{a_1^2+\kappa^2}}{B_a}
	=k\sqrt{1+\frac{(2\Lambda-2i\beta m)^2}{(\Lambda^2+\beta m^2)^2}} ,
\end{equation}
the branch being fixed by $z\to k$ as $\Lambda\to+\infty$ along the positive real
axis.  Substituting into \eqref{eq:spec}, and using
$p'(1)=z I_m'(z)=z I_{m-1}(z)-mI_m(z)$ after normalization, gives the
dispersion relation
\begin{equation}\label{eq:DR}
	\Lambda(a_1^2+\kappa^2)+(1-\beta)m(a_1-i\kappa)
	=(1-\beta)\,a_1\,z\,\frac{I_{m-1}(z)}{I_m(z)} ,
\end{equation}
with the convention $I_{-1}=I_1$.  Only the \emph{ratio} $I_{m-1}/I_m$ occurs.
Multiplying \eqref{eq:DR} by $\Lambda\ne0$ and using
$a_1\Lambda=B_a$, $\kappa\Lambda=2\Lambda-2i\beta m$, gives the equivalent form
\begin{equation}\label{eq:F}
	F(\Lambda):=B_a^2+\kappa^2\Lambda^2+(1-\beta)\big(B_am-im\kappa\Lambda\big)
	-(1-\beta)\,B_a\,z\,\frac{I_{m-1}(z)}{I_m(z)}=0 ,
\end{equation}
and expanding $B_a=\Lambda^2+\beta m^2$,
\begin{equation}\label{eq:Fpoly}
	F(\Lambda)=\Lambda^4+c_2\Lambda^2-2i(1+3\beta)m\,\Lambda+c_0
	-(1-\beta)\big(\Lambda^2+\beta m^2\big)\,z\,\frac{I_{m-1}(z)}{I_m(z)} ,
\end{equation}
\begin{equation}
	c_2=4+(1-\beta)m+2\beta m^2,\qquad
	c_0=\beta^2m^4-4\beta^2m^2+\beta(1-\beta)m^3-2\beta(1-\beta)m^2 .
\end{equation}

\subsection{Degenerate values and local holomorphy of \texorpdfstring{$z$}{z}}\label{ss:degenerate}

The reduction divides by $\Lambda$, by $B_a$, by $a_1^2+\kappa^2$ and by $I_m(z)$.
The excluded values, and the unreduced linear system at each of them, are collected in
Remark~\ref{rem:degenerate} and Appendix~\ref{app:degenerate}.

Define
\begin{equation}
	t:=\frac{2\Lambda-2i\beta m}{\Lambda^2+\beta m^2}=\frac{2(\Lambda-i\beta m)}{B_a},
	\qquad Q:=1+t^2,
\end{equation}
so that $z=k\sqrt Q$ with the branch of \eqref{eq:I}.  With
\begin{equation}\label{eq:Da}
	D_a:=B_a^2+(2\Lambda-2i\beta m)^2=\Lambda^2(a_1^2+\kappa^2)
\end{equation}
put
\begin{equation}\label{eq:ETheta}
	\Theta:=\frac{\sqrt{D_a}}{\Lambda^2}=\Big(1+\frac{\beta m^2}{\Lambda^2}\Big)\sqrt Q,
	\qquad\text{so that}\qquad
	\Big(1+\frac{\beta m^2}{\Lambda^2}\Big)z=k\Theta .
\end{equation}
The reduction of Section~\ref{ss:red} requires
\begin{equation}\label{eq:nondeg}
	\Lambda\ne0,\qquad B_a\ne0,\qquad D_a\ne0,\qquad I_m(z)\ne0 .
\end{equation}
These are the non-degeneracy conditions referred to below.  The unit disc is
written $\D$ throughout, so $D_a$ is never the disc: it is the degenerate factor of
the reduction, and $\sqrt{D_a}$ in \eqref{eq:ETheta} is its principal branch on
$\{\Re\Lambda>0\}$.

\begin{lemma}[Branch and sector]\label{lem:Ebranch}
	Let $\Lambda=x+iy$ with $B_a\ne0$.  Then
	\begin{equation}\label{eq:Ret}
		2\Re t=t+\overline t
		=\frac{4x\big(x^2+(y-\beta m)^2+\beta m^2(1-\beta)\big)}{\abs{B_a}^2},
	\end{equation}
	and $t$ is purely imaginary if and only if $x=0$.  Consequently $Q\notin(-\infty,0]$ on
	$\{\Re\Lambda>0\}$, the principal square root is holomorphic on the half-plane with
	$\Re\sqrt Q>0$, and $z=k\sqrt Q$ is the branch fixed at $+\infty$, with $\Re z>0$.
	
	Moreover, for every lower bound $\gamma>0$ on $\Re\Lambda$, there are $c_1,C_1>0$,
	depending only on $\beta,m,\gamma$, such that on $\{\Re\Lambda\ge\gamma\}$
	\begin{equation}\label{eq:Esec}
		c_1\le\abs\Theta\le C_1,\qquad
		\operatorname{dist}\big(Q,(-\infty,0]\big)\ge c_1 ,
	\end{equation}
	and $z$ lies in the sector $\abs{\arg z}\le\frac\pi2-c_1$.
\end{lemma}

\begin{proof}
	Identity \eqref{eq:Ret} follows by expanding
	$(\Lambda-i\beta m)\overline{B_a}+(\overline\Lambda+i\beta m)B_a
	=2x\big(x^2+(y-\beta m)^2+\beta m^2(1-\beta)\big)$ in $x$ and $y$; since $\beta<1$ the
	bracket is nonnegative, and it vanishes at $x=0$ only when $m=0$ and $y=0$, where
	$B_a=0$ is excluded.  Hence $\Re t$ has the sign of $x$, which proves the first two
	assertions.
	
	To see that $Q$ avoids the negative axis, suppose $Q$ were real and $\le0$; then
	$t^2=Q-1$ would be real and $\le-1$, so $t$ would be either real, which gives
	$Q=1+t^2\ge1$, or purely imaginary, which gives $x=0$.  Hence the principal square root
	is holomorphic on $\{\Re\Lambda>0\}$ and $\Re\sqrt Q>0$.
	
	For the bounds, $Q$ is holomorphic and non-zero on the closed half-plane
	$\{\Re\Lambda\ge\gamma\}$, its zeros requiring $t=\pm i$ and hence $x=0$, and $Q\to1$ as
	$|\Lambda|\to\infty$ there; hence the range of $Q$ is relatively compact and avoids
	$(-\infty,0]$, so the distance in \eqref{eq:Esec} is positive.  Likewise,
	$B_a/\Lambda^2=1+\beta m^2/\Lambda^2$ is non-zero on the half-plane and tends to $1$ at
	infinity, and $\abs{\sqrt Q}\ge c$, whence $\abs\Theta\ge c_1$ by \eqref{eq:ETheta}.  Finally, $Q$ stays at a
	positive distance from $(-\infty,0]$ with $\abs Q$ bounded, so $\arg Q$ stays at a positive
	distance from $\pm\pi$, which is the sector statement.
\end{proof}

\begin{lemma}[Local holomorphy]\label{lem:hol}
	Fix $\beta\in(0,1)$, $m\ge0$ and $\rho\in(0,\sqrt{1-\beta}/8)$, and put
	$\zeta_0=\sqrt{1-\beta}$.  There is $k_0=k_0(\beta,m,\rho)$ such that for every
	$k\ge k_0$ the following holds on
	\begin{equation}\label{eq:Rk}
		\mathcal D_k:=\big\{\Lambda=\sqrt k\,\zeta:\ |\zeta-\zeta_0|<\rho\big\}:
	\end{equation}
	$z$ is holomorphic with $\operatorname{Re}z\ge k/2>0$; $I_m(z)\ne0$;
	$B_a\ne0$; $a_1^2+\kappa^2\ne0$; and $F$ is holomorphic.  Consequently, every zero of
	$F$ in $\mathcal D_k$ is a genuine eigenvalue of the linearized problem
	\eqref{eq:lin}--\eqref{eq:dyn}.
\end{lemma}

\begin{proof}
	For $\Lambda=\sqrt k\,\zeta\in\mathcal D_k$ we have
	$|\Lambda|\asymp\sqrt k$ and $|\zeta|\ge\frac78\zeta_0$.  Hence
	\begin{align*}
		(2\Lambda-2i\beta m)^2&=4\Lambda^2\big(1+O(k^{-1/2})\big),\\
		(\Lambda^2+\beta m^2)^2&=\Lambda^4\big(1+O(k^{-1})\big),
	\end{align*}
	so that
	$w:=\frac{(2\Lambda-2i\beta m)^2}{(\Lambda^2+\beta m^2)^2}
	=\frac{4}{k\zeta^2}\big(1+O(k^{-1/2})\big)=O(k^{-1})$ uniformly.  In particular
	$|w|\le\frac12$ for $k\ge k_0$, so $1+w$ lies in the disc of radius $\frac12$
	centered at $1$, on which the principal square root is holomorphic and satisfies
	$\operatorname{Re}\sqrt{1+w}\ge\frac12$.  Thus $z=k\sqrt{1+w}$ is holomorphic on
	$\mathcal D_k$ and $\operatorname{Re}z\ge k/2$.
	
	For integer $m$, $I_m(z)=i^{-m}J_m(i z)$ and all zeros of $J_m$ are real; hence
	$I_m(z)=0$ forces $z$ to be purely imaginary, which is excluded by
	$\operatorname{Re}z>0$.  Next,
	$B_a=\Lambda^2+\beta m^2=k\zeta^2(1+O(k^{-1}))\ne0$, and
	$\Lambda^2(a_1^2+\kappa^2)=B_a^2+\kappa^2\Lambda^2
	=\Lambda^4\big(1+O(k^{-1/2})\big)\ne0$, so $a_1^2+\kappa^2\ne0$.  Finally
	$\Lambda\ne0$ on $\mathcal D_k$.  Therefore $F$ in \eqref{eq:F} is holomorphic there.
	
	Let $\Lambda_k\in\mathcal D_k$ satisfy $F(\Lambda_k)=0$.  The non-degeneracy
	conditions \eqref{eq:nondeg} hold at $\Lambda_k$ by the preceding paragraphs, and
	$\operatorname{Re}\Lambda_k>0$.  Lemma~\ref{lem:reconstruct} below therefore produces
	a genuine eigenmode, so $\Lambda_k$ is an eigenvalue.
\end{proof}

\begin{lemma}[Reconstruction of eigenmodes]\label{lem:reconstruct}
	Let $\operatorname{Re}\Lambda>0$ satisfy the non-degeneracy conditions
	\eqref{eq:nondeg} and let $F(\Lambda)=0$ with $F$ as in \eqref{eq:F}.  Then
	\eqref{eq:lin}--\eqref{eq:dyn} has a nontrivial mode \eqref{eq:mode0} with this
	value of $\Lambda$.
\end{lemma}

\begin{proof}
	Lemma~\ref{lem:Ebranch} gives $\operatorname{Re}z>0$, hence $I_m(z)\ne0$ and
	$z$ lies on the branch fixed at $+\infty$.  Since $D_a(\Lambda)\ne0$, the first
	three equations of \eqref{eq:comp} determine $u_r,u_\theta,u_3$ from
	$p=I_m(zr)$.  This $p$ solves \eqref{eq:red}, so the fourth equation of
	\eqref{eq:comp} holds; $h:=u_r(1)/\Lambda$ makes \eqref{eq:kin} hold; and
	$F(\Lambda)=0$ is exactly \eqref{eq:spec}, which gives \eqref{eq:dyn}.  Finally
	$H^1=(ibm/\Lambda)u^1$ solves the induction equation and satisfies
	\eqref{eq:magbc} because $\Lambda\ne0$.
\end{proof}

\begin{proposition}[Spectral equivalence in the right half-plane]\label{prop:specequiv}
	Let $k\ne0$, $\beta\in(0,1)$ and $m\ge0$.  If $\operatorname{Re}\Lambda>0$, then the
	four conditions \eqref{eq:nondeg} hold.  Moreover, a number $\Lambda$ with
	$\operatorname{Re}\Lambda>0$ is an eigenvalue of \eqref{eq:lin}--\eqref{eq:magbc} if
	and only if $F(\Lambda)=0$.  Consequently the growing spectrum is exactly the zero
	set of $F$ in the open right half-plane.
\end{proposition}

\begin{proof}
	The first assertion is the four conditions one at a time.  $\Lambda\ne0$ is clear.
	$B_a=0$ means $\Lambda^2=-\beta m^2$ and $D_a=0$ means that $\Lambda$ is one of the
	four purely imaginary numbers \eqref{eq:Droots} (Lemma~\ref{lem:Droots}); both are
	excluded by $\operatorname{Re}\Lambda>0$.  Finally $I_m(z)=0$ forces $z$ to be purely
	imaginary, because $I_m(z)=i^{-m}J_m(iz)$ and the zeros of $J_m$ are real, whereas
	$\operatorname{Re}z>0$ on $\{\Re\Lambda>0\}$ by Lemma~\ref{lem:Ebranch}.
	
	Suppose then that $\operatorname{Re}\Lambda>0$ and that $(u,H,h)$ is a nontrivial
	mode \eqref{eq:mode0}.  By \eqref{eq:H}, $H=(ibm/\Lambda)u$, and the first three
	equations of \eqref{eq:comp} determine $u$ from $p$ and $p'$: the horizontal block
	has determinant $a_1^2+\kappa^2=D_a/\Lambda^2\ne0$, and the third equation has
	coefficient $B_a\ne0$.  The divergence
	condition then gives \eqref{eq:red} for $p$, whose regular solution is
	$p=cI_m(zr)$; here $z\ne0$ because $D_a\ne0$ and $B_a\ne0$.  If $c=0$, then $p=0$,
	hence $u=0$ by \eqref{eq:comp}, then $H=0$ and $h=0$ by \eqref{eq:kin}, contrary to
	the nontriviality.  Therefore $c\ne0$, and the three boundary conditions, after
	elimination of $h$ and $u$, reduce to \eqref{eq:spec}; substituting $p=cI_m(zr)$
	and $p'(1)=zI_{m-1}(z)-mI_m(z)$ turns \eqref{eq:spec} into \eqref{eq:DR}, which is
	$F(\Lambda)=0$ by \eqref{eq:F}.  Conversely, $F(\Lambda)=0$ with
	$\operatorname{Re}\Lambda>0$ gives an eigenmode by Lemma~\ref{lem:reconstruct},
	whose hypotheses are exactly the conditions just verified.  The ratio
	$zI_{m-1}(z)/I_m(z)$ is invariant under $z\mapsto-z$ for integer $m$, since
	$I_n(-z)=(-1)^nI_n(z)$, so $F$ does not depend on the choice of branch of $z$.
\end{proof}

\begin{remark}[The excluded values]\label{rem:degenerate}
	The singular set of the reduction consists of $\Lambda=0$, of
	$B_a=0$ (i.e.\ $\Lambda=\pm ibm$, on the imaginary axis), of
	$a_1^2+\kappa^2=(a_1+i\kappa)(a_1-i\kappa)=0$ (equivalently $z=0$), and of
	$I_m(z)=0$ ($z$ purely imaginary).  Table~\ref{tab:degenerate} lists them, their
	location, and their status.  All four lie on the imaginary axis: for the last,
	$I_m(z)=0$ gives $Q=(z/k)^2\le0$ real, hence $t$ purely imaginary and
	$\Re\Lambda=0$ by Lemma~\ref{lem:Ebranch}.  They stay at a distance
	$\asymp\sqrt k$ from $\mathcal D_k$, so Lemma~\ref{lem:hol} is all that
	Theorem~\ref{thm:root} needs.
	
	The Euler identity
	$z=k\sqrt{1+4/\Lambda^2}$ has no analogue here: for the function
	$Q(\Lambda)=1+\frac{(2\Lambda-2i\beta m)^2}{(\Lambda^2+\beta m^2)^2}$ the global
	half-plane statement of \cite{Hao26Euler} cannot be carried over, because $Q$ reaches the
	branch cut at the \emph{boundary} of the half-plane.  Along the positive real
	axis $Q(\Lambda)=1-\frac{4}{m^2}-\frac{8i}{\beta m^3}\,\Lambda+O(\Lambda^2)$ as
	$\Lambda\downarrow0$ when $m\ge1$,
	so for $m=1$ the boundary limit is $Q(0^+)=-3<0$.  On every closed half-plane
	$\{\Re\Lambda\ge\gamma>0\}$, however, $Q$ stays at a positive distance from $(-\infty,0]$
	(Lemma~\ref{lem:Ebranch}); thus only the \emph{local} statement of Lemma~\ref{lem:hol}
	is true and used.
	
	The branch at $\Lambda=0$ is not a continuous limit of the branch at $\Lambda\ne0$.
	Without the division by $\Lambda$ the induction relation reads
	$\Lambda H^1=ibm\,u^1$; at $\Lambda=0$ and $m\ne0$ it forces $u^1\equiv0$, whereas
	\eqref{eq:H} gives $|H^1|\to\infty$ as $\Lambda\to0$.  For $m=0$ the two branches are
	disjoint in the opposite way: \eqref{eq:H} gives $H^1\equiv0$ for every $\Lambda\ne0$,
	while at $\Lambda=0$ every frozen-in field $u^1=bH^1$ is neutral.  The zeros of $F$ at
	$D_a=0$ are of another kind: there $z=0$ and the regular solution of \eqref{eq:red} is
	$p=c\,r^{|m|}$ rather than $I_m(zr)$, so the reconstruction of
	Lemma~\ref{lem:reconstruct} does not apply; the values lie among the purely
	imaginary numbers \eqref{eq:Droots} and carry no growth.  Appendix~\ref{app:degenerate}
locates all four families on the imaginary axis, and gives the full neutral kernel at
$\Lambda=0$; it does not classify the full spectrum in a fixed neighborhood of the
Alfv\'en points.  By Proposition~\ref{prop:specequiv}, no growing mode is lost or
created by the reduction, and Theorem~\ref{thm:degen} locates the zeros that remain.
\end{remark}

\begin{table}[htbp]
	\centering
	\renewcommand{\arraystretch}{1.25}
	\begin{tabular}{@{}l>{\raggedright\arraybackslash}p{2.5cm}>{\raggedright\arraybackslash}p{2.9cm}>{\raggedright\arraybackslash}p{6.0cm}@{}}
		\hline
		Excluded value & Condition & Location & Status \\
		\hline
		$\Lambda=0$ & $\lambda=-im$ & origin &
		$m=0$: frozen-in kernel; $m\ge1$ with \mbox{$m\ne2$}: neutral iff
		\eqref{eq:neutralBC}; $m=2$: trivial \\
		$B_a=0$ & $\Lambda=\pm i\sqrt\beta\,m$ & imaginary axis &
		reduction singular, not resolved here \\
		$D_a=0$ & the four roots \eqref{eq:Droots} & imaginary axis &
		reduction degenerates at $z=0$; no growth \\
		$I_m(z)=0$ & $z$ purely imaginary & imaginary axis &
		no eigenvalue with $\Re\Lambda>0$ \\
		\hline
	\end{tabular}
	\caption{The values excluded by the reduction of Section~\ref{ss:red}.  All four lie
		on the imaginary axis, the first at the origin, so none of them supports a mode with
		$\operatorname{Re}\Lambda>0$: the first is resolved in
		Appendix~\ref{app:degenerate}, the second satisfies $\Lambda=\pm i\sqrt\beta\,m$,
		the third is \eqref{eq:Droots}, and the fourth is confined to the axis by
		Lemma~\ref{lem:Izero}.}
	\label{tab:degenerate}
\end{table}


\section{The three-dimensional axial modes}\label{s:axisym}

Throughout this section $k\ne0$.  We fix $\beta\in(0,1)$ and $m\ge0$, put
$\zeta_0=\sqrt{1-\beta}$, and work on the disc $\mathcal D_k$ of \eqref{eq:Rk}.

\subsection{The three asymptotic regimes}

Three asymptotic statements are made below, and their error terms, scalings and ranges
of validity are different.  By Proposition~\ref{prop:specequiv}, the zeros of $F$ in
the open right half-plane are exactly the eigenvalues with $\operatorname{Re}\Lambda>0$;
the three statements describe these zeros and the transition to the imaginary axis.
Table~\ref{tab:regimes} collects them.

\begin{table}[htbp]
	\centering
	\renewcommand{\arraystretch}{1.25}
	\begin{tabular}{@{}l>{\raggedright\arraybackslash}p{3.05cm}>{\raggedright\arraybackslash}p{3.05cm}>{\raggedright\arraybackslash}p{6.6cm}@{}}
		\hline
		Regime & Range of $m$ & Scaling & Assertion \\
		\hline
		fixed $m$ & $m$ fixed, $k\to\infty$ &
		$\Lambda=\sqrt k\,\zeta$, $\abs{\zeta-\zeta_0}<\rho$ &
		one zero, unique in the disc, with the expansion \eqref{eq:sharp} to any order $N$;
		$\rho$, $k_0$ and the remainder depend on $\beta$, $m$ and $N$ \\
		cone & $m\le\nu_0\sqrt k$, $\nu_0<\mu_\ast$ &
		$\Lambda=\sqrt k\,\zeta$, $\abs{\zeta-\sqrt A}<\rho$ &
		one zero, unique in the disc, with
		$\bigl|\Lambda-\sqrt{(1-\beta)k-\beta m^2}\bigr|\le C(\beta,\nu_0)$; no
		higher-order claim \\
		critical & $\tfrac12\mu_\ast\sqrt k\le m\le\mu_\ast\sqrt k+1$ &
		$\Lambda=\sqrt k\,\zeta$, $\abs{\zeta}\le2\varrho$ &
		two zeros, with $\zeta_k^2=\delta+g(\mu)/k+O(\cdot)$; outside the band
		$\abs{\delta k+g(\mu_\ast)}\le C_1k^{-1/2}$ the sign of $\delta k+g(\mu_\ast)$
		decides between growth and the imaginary axis \\
		\hline
	\end{tabular}
	\caption{The three regimes of the axial analysis.  In the first the constants depend on
		$m$; in the second only the leading term is uniform; the third is the transition
		of Proposition~\ref{prop:KScross}.}
	\label{tab:regimes}
\end{table}

The three are not interchangeable.  The expansion \eqref{eq:sharp} is stated at fixed $m$
and its remainder is not uniform in $m$; moreover $\eta_2$ is quadratic in $m$, so at
$m\asymp\sqrt k$ the correction $\eta_2k^{-1/2}$ is of order $k^{1/2}$, the same order as
the leading term.  The expansion therefore says nothing on the cone, where only the
leading term is controlled.  Conversely, the cone estimate is too coarse to decide the
sign of $\operatorname{Re}\Lambda_k$ near $\mu_\ast$, which is the content of
Proposition~\ref{prop:KScross}.  In all three regimes the uniqueness asserted is
uniqueness in the stated disc, not in the whole spectrum: Theorem~\ref{thm:degen} shows
that the only zero of $F$ in $\{\operatorname{Re}\Lambda\ge\gamma\}$ outside a neighborhood
of the Alfv\'en points is the one in the disc, and that the remaining zeros accumulate at
$\Lambda=\pm i\sqrt\beta\,m$, which the reduction does not resolve.

The parameter $k$ is treated as a continuous large parameter.  Each statement holds
for every $k\ge k_0$, with the range of $m$ and the parameter dependence listed in
Table~\ref{tab:regimes}; in particular each applies to the admissible wavenumbers
$k\in(2\pi/L)\Z$, since these have no accumulation point in $(0,\infty)$.

\begin{lemma}[The rescaling]\label{lem:resc}
	Put $\Lambda=\sqrt k\,\zeta$ and let $\zeta$ range over a compact set
	$K\subset\{\operatorname{Re}\zeta\ge c_1>0\}$.  Then, uniformly on $K$ as $k\to\infty$,
	\begin{equation}
		z=k+\frac{2}{\zeta^2}-\frac{4i\beta m}{\sqrt k\,\zeta^3}+O(k^{-1}),
		\qquad |\arg z|=O(k^{-1}) .
	\end{equation}
\end{lemma}

\begin{proof}
	By \eqref{eq:I}, $z=k\sqrt{1+w}$ with
	$w=(2\Lambda-2i\beta m)^2(\Lambda^2+\beta m^2)^{-2}$.  Since $|\Lambda|\asymp\sqrt k$
	on $K$,
	\[
	w=\frac{4}{k\zeta^2}-\frac{8i\beta m}{k^{3/2}\zeta^3}+O(k^{-2}).
	\]
	Using $\sqrt{1+w}=1+\frac w2+O(w^2)$,
	\[
	z=k+\frac{2}{\zeta^2}-\frac{4i\beta m}{\sqrt k\,\zeta^3}+O(k^{-1}).
	\]
	For complex $\zeta$ the term $2/\zeta^2$ has an imaginary part of order one, so
	$\operatorname{Im}z=O(1)$ and $\arg z=O(k^{-1})$.
\end{proof}

\begin{proposition}[Rescaled convergence]\label{prop:rescaled}
	Put $\Psi_k(\zeta):=k^{-2}F\big(\sqrt k\,\zeta\big)$ and
	$\Psi_\infty(\zeta):=\zeta^4-(1-\beta)\zeta^2$.  For every integer $N\ge2$ there are
	Laurent polynomials $B_j(\zeta)$, $2\le j\le N$, with coefficients polynomial in $m$
	and $\beta$, such that, uniformly on compact subsets of $\{\operatorname{Re}\zeta>0\}$,
	\begin{equation}\label{eq:Psiasy}
		\Psi_k(\zeta)=\Psi_\infty(\zeta)
		+\sum_{j=2}^{N}B_j(\zeta)\,k^{-j/2}+O_N\big(k^{-(N+1)/2}\big) .
	\end{equation}
	Each $B_{2r}$ is an even Laurent polynomial and each $B_{2r+1}$ is $i$ times an odd
	one; the first two are
	\begin{equation}\label{eq:B23}
		\begin{aligned}
			B_2(\zeta)&=c_2\zeta^2-(1-\beta)\Big(2+\big(m-\tfrac12\big)\zeta^2+\beta m^2\Big),\\
			B_3(\zeta)&=-\frac{2im\big[(1+3\beta)\zeta^2-2\beta(1-\beta)\big]}{\zeta} .
		\end{aligned}		
	\end{equation}
	In particular $\Psi_k\to\Psi_\infty$ locally uniformly.
\end{proposition}

\begin{proof}
	Divide \eqref{eq:Fpoly} by $k^2$ and substitute $\Lambda=\sqrt k\zeta$.  The first four
	terms give $\zeta^4$, $c_2\zeta^2k^{-1}$, $-2i(1+3\beta)m\zeta k^{-3/2}$ and $c_0k^{-2}$.
	By \eqref{eq:I}, with $\varepsilon=k^{-1/2}$,
	\[
	\frac zk=\sqrt Q,\qquad
	Q=1+\frac{4\varepsilon^2}{\zeta^2}\Big(1-\frac{i\beta m\varepsilon}{\zeta}\Big)^2
	\Big(1+\frac{\beta m^2\varepsilon^2}{\zeta^2}\Big)^{-2},
	\]
	so $z/k$ is a power series in $\varepsilon$ with coefficients that are Laurent
	polynomials in $\zeta$, and likewise for each power $(z/k)^{-j}$.  By
	Lemma~\ref{lem:resc}, $z$ lies in a fixed closed subsector of the right half-plane
	for large $k$; when $\zeta$ is real, the expansion in that lemma gives the sharper
	$\arg z=O(k^{-3/2})$.  Hence \eqref{eq:IratioN}, in which $d_{j+1}(m)$ are the
	coefficients of the large-$z$ expansion of $zI_{m-1}(z)/I_m(z)$, applies:
	\begin{equation}\label{eq:gpsk}
		\frac1k\,z\,\frac{I_{m-1}(z)}{I_m(z)}
		=\frac zk+\big(m-\tfrac12\big)\varepsilon^2
		+\sum_{j=1}^{N}d_{j+1}(m)\,\varepsilon^{2j+2}\Big(\frac zk\Big)^{-j}
		+O_m\big(k^{-N-2}\big) ,
	\end{equation}
	since $|z|\asymp k$ there.  The Bessel term of $\Psi_k$ is
	$(1-\beta)(\zeta^2+\beta m^2\varepsilon^2)$ times \eqref{eq:gpsk}; multiplying out and
	collecting powers of $\varepsilon$ gives \eqref{eq:Psiasy}, the truncation being far
	beyond the claimed remainder.  The parity statement holds because the odd powers of
	$\varepsilon$ in $z/k$ and in each $(z/k)^{-j}$ all carry the factor $i$, while the even
	powers are real, as are $c_2$ and $c_0$.  For $m$ fixed the expansion of $z$ reduces to that of Lemma~\ref{lem:resc}.
	Finally $B_2,B_3$ are read off the first terms:
	$z/k=1+2\varepsilon^2/\zeta^2-4i\beta m\varepsilon^3/\zeta^3+O(\varepsilon^4)$ and
	\eqref{eq:Iratio} give \eqref{eq:gpsk} to order $\varepsilon^4$, and multiplying by
	$-(1-\beta)(\zeta^2+\beta m^2\varepsilon^2)$ yields \eqref{eq:B23}.
\end{proof}

\begin{theorem}[Existence, uniqueness and sharp asymptotics of the root at fixed
	angular mode]\label{thm:root}
	Let $0<b^2<1$ and $m\ge0$ be fixed.  There are $k_0=k_0(b^2,m)$ and
	$\rho=\rho(b^2,m)\in(0,\zeta_0/8)$ such that for every $k\ge k_0$ the dispersion
	relation \eqref{eq:DR} has a root $\Lambda_k$, unique after rescaling in
	$|\zeta-\zeta_0|<\rho$, and for every integer $N\ge2$ this root admits the expansion
	\begin{equation}\label{eq:sharp}
		\Lambda_k=\sqrt{(1-\beta)k}
		+\sum_{j=2}^{N}\eta_j\,k^{-(j-1)/2}+O_N\big(k^{-N/2}\big),
	\end{equation}
	where the coefficients $\eta_j=\eta_j(m,\beta)$ are determined by the recursion
	\eqref{eq:etarec}: each is a polynomial in $m$ with coefficients rational in $\beta$ and
	$\sqrt{1-\beta}$, real for even $j$ and purely imaginary for odd $j$.  The constant in
	the remainder $O_N(k^{-N/2})$ depends on $\beta$, $m$ and $N$, and not on $k$; no
	uniformity in $m$ is asserted.  The first four
	are
	\begin{equation}\label{eq:eta2345}
		\begin{aligned}
			\eta_2&=-\frac{5-\beta+2\beta m^2}{4\sqrt{1-\beta}},\qquad
			\eta_3=\frac{im(1+\beta)}{1-\beta},\\
			\eta_4&=-\frac{4\beta^2m^4-12\beta^2m^2+3\beta^2-28\beta m^2+2\beta-8m^2-21}
			{32(1-\beta)^{3/2}},\quad
			\eta_5=\frac{im}{2}.
		\end{aligned}
	\end{equation}
	Consequently $\lambda_k:=\Lambda_k-im$ satisfies
	\begin{equation}\label{eq:main}
		\operatorname{Re}\lambda_k=\sqrt{(1-\beta)k}
		-\frac{5-\beta+2\beta m^2}{4\sqrt{1-\beta}}\,\frac1{\sqrt k}
		+\eta_4\,k^{-3/2}+O(k^{-5/2}),
	\end{equation}
	and
	\begin{equation}\label{eq:imlambda}
		\operatorname{Im}\lambda_k=-m+\frac{m(1+\beta)}{(1-\beta)k}+\frac m2\,k^{-2}+O(k^{-3}) .
	\end{equation}
	At $\beta=0$ the first four coefficients reduce to $-\frac54$, $im$,
	$\frac{8m^2+21}{32}$ and $\frac{im}{2}$, i.e.
	\[
	\lambda_k=\sqrt k-\tfrac54k^{-1/2}-im+imk^{-1}+\frac{8m^2+21}{32}k^{-3/2}
	+\frac{im}{2}k^{-2}+O(k^{-5/2}) .
	\]
\end{theorem}

\begin{remark}[Scope of Theorem~\ref{thm:root}]\label{rem:uniformm}
	The threshold $k_0$, the constant $\rho$ and the remainder in \eqref{eq:sharp} depend on
	$\beta$, $m$ and the order $N$, the dependence on $m$ being that of the outer expansion
	of Lemma~\ref{lem:bessel}; the expansion is therefore not uniform in $m$, and at
	$m\asymp\sqrt k$ its corrections are of the size of the leading term.  Two further
	restrictions are part of the statement.  The uniqueness is uniqueness in the disc
	$\abs{\zeta-\zeta_0}<\rho$, not in the spectrum: Theorem~\ref{thm:degen} shows that the
	zeros of $F$ in $\{\operatorname{Re}\Lambda>0\}$ outside a neighborhood of that disc
	accumulate at the Alfv\'en points.  And the expansion is asymptotic in $k$ at fixed
	$m$; when $m$ grows with $k$, only the leading term is available, uniformly on the cone
	$m\le\nu_0\sqrt k$ with $\nu_0<\mu_\ast$ (Corollary~\ref{cor:uniformm}), while the
	critical range $m\approx\mu_\ast\sqrt k$ is the subject of
	Proposition~\ref{prop:KScross}.
\end{remark}

\begin{proof}
	By Lemma~\ref{lem:hol}, $\Psi_k$ is holomorphic on $|\zeta-\zeta_0|<\rho$.  On the
	circle $|\zeta-\zeta_0|=\rho$ we have $|\zeta|\ge\frac78\zeta_0$ and
	$|\zeta+\zeta_0|\ge\frac{15}8\zeta_0$, hence
	\[
	|\Psi_\infty(\zeta)|=|\zeta|^2|\zeta-\zeta_0||\zeta+\zeta_0|
	\ \ge\ \big(\tfrac78\zeta_0\big)^2\rho\,\big(\tfrac{15}8\zeta_0\big)=:c_\rho>0 ,
	\]
	whereas $\sup|\Psi_k-\Psi_\infty|\le C_\rho/k\to0$ by \eqref{eq:Psiasy}.  For
	$k\ge k_0$ Rouch\'e's theorem gives that $\Psi_k$ and $\Psi_\infty$ have equally many
	zeros in the disc.  Since
	$\Psi_\infty(\zeta)=\zeta^2(\zeta-\zeta_0)(\zeta+\zeta_0)$ has there exactly one zero,
	the simple one at $\zeta_0$, so does $\Psi_k$; call it $\zeta_k$.  Moreover
	$\Psi_\infty'(\zeta_0)=2\zeta_0(1-\beta)\ne0$ and, taking $\rho$ smaller if necessary,
	$|\Psi_\infty(\zeta)|\ge\zeta_0(1-\beta)|\zeta-\zeta_0|$ on the disc, so
	$|\zeta_k-\zeta_0|\le C/k$.
	
	For the expansion, set $\varepsilon=k^{-1/2}$, $\eta=\zeta-\zeta_0$ and write
	$\eta=\sum_{j\ge1}\eta_j\varepsilon^j$.  Substituting $\zeta=\zeta_0+\eta$ into
	\eqref{eq:Psiasy} and collecting powers of $\varepsilon$, the coefficient
	$[\varepsilon^j]$ of $\varepsilon^j$ is a polynomial in $\eta_1,\dots,\eta_j$ in
	which $\eta_j$ enters only
	through the linear term $\Psi_\infty'(\zeta_0)\eta_j=2\zeta_0^3\eta_j$; hence the
	recursion
	\begin{equation}\label{eq:etarec}
		\eta_1=0,\qquad
		2\zeta_0^3\,\eta_j=-\big[\varepsilon^j\big]\Psi_k\Big(\zeta_0+\sum_{i<j}\eta_i\varepsilon^i\Big),
		\qquad j\ge2 ,
	\end{equation}
	determines every $\eta_j$ uniquely.  The first two steps use
	$\Psi_\infty(\zeta_0+\eta)=2\zeta_0^3\eta+5\zeta_0^2\eta^2+4\zeta_0\eta^3+\eta^4$ and
	the values
	\[
	A_2:=B_2(\zeta_0)=\tfrac12(1-\beta)\big(2\beta m^2-\beta+5\big),\quad
	A_3:=B_3(\zeta_0)=-2im(1+\beta)\sqrt{1-\beta}
	\]
	of \eqref{eq:B23}: the coefficients of $\varepsilon^2$ and $\varepsilon^3$ give
	$2\zeta_0^3\eta_2+A_2=0$ and $2\zeta_0^3\eta_3+A_3=0$, i.e.
	\[
	\eta_2=-\frac{2\beta m^2-\beta+5}{4\sqrt{1-\beta}},\qquad
	\eta_3=\frac{im(1+\beta)}{1-\beta} .
	\]
	The next two steps, carrying the cross terms $B_2'(\zeta_0)\eta_2$ and
	$B_2'(\zeta_0)\eta_3+B_3'(\zeta_0)\eta_2$, are
	\begin{equation}\label{eq:eta45eq}
		\begin{aligned}
			2\zeta_0^3\eta_4+B_4(\zeta_0)+5\zeta_0^2\eta_2^2+B_2'(\zeta_0)\eta_2&=0,\\
			2\zeta_0^3\eta_5+B_5(\zeta_0)+10\zeta_0^2\eta_2\eta_3+B_2'(\zeta_0)\eta_3+B_3'(\zeta_0)\eta_2&=0,
		\end{aligned}
	\end{equation}
	where
	\[
	B_2'(\zeta_0)=2\zeta_0\big(4+2\beta m^2+\tfrac12(1-\beta)\big),\qquad
	B_3'(\zeta_0)=-2im(1+5\beta),
	\]
	and
	\begin{align*}
		B_4(\zeta_0)&=c_0-(1-\beta)\Big[\frac{(1-\beta)(4m^2-1)}{8}
		+\beta m^2\big(m-\tfrac12\big)\\
		&\qquad\qquad\qquad\qquad-\frac{2(\beta^2m^2+\beta m^2+1)}{1-\beta}\Big],\\
		B_5(\zeta_0)&=-\frac{4i\beta m(\beta m^2+2)}{\zeta_0} .
	\end{align*}
	Substitution into \eqref{eq:eta45eq} gives the $\eta_4,\eta_5$ of \eqref{eq:eta2345}.  For the remainder, fix
	$N\ge2$ and put $\eta^{(N)}=\sum_{j=2}^{N}\eta_j\varepsilon^j$: by construction
	$\Psi_k(\zeta_0+\eta^{(N)})=O_N(\varepsilon^{N+1})$, and the factorization
	$\Psi_k=(\zeta-\zeta_k)G_k$ with $G_k$ holomorphic near $\zeta_0$ and $|G_k|\ge c>0$,
	which follows from the locally uniform convergence $\Psi_k'\to\Psi_\infty'$ and
	$\Psi_\infty'(\zeta_0)=2\zeta_0(1-\beta)\ne0$,
	transfers it to
	$|\zeta_k-\zeta_0-\eta^{(N)}|=O_N(\varepsilon^{N+1})$.  Since $\Lambda_k=\varepsilon^{-1}\zeta_k$,
	this is \eqref{eq:sharp}.  It remains to justify the general-order structure of the
	$\eta_j$.  Write $R=\mathbb Q(\beta,\zeta_0)$ for the field generated by
	$\beta$ and $\zeta_0=\sqrt{1-\beta}$, and let $R[m]$ be the polynomial ring in $m$
	with coefficients in $R$.  Recall from Proposition~\ref{prop:rescaled} that
	$B_{2r}(\zeta)$ is an even Laurent polynomial in $\zeta$ with coefficients in
	$\mathbb Q[m,\beta]\subset R[m]$,
	while $B_{2r+1}(\zeta)/i$ is odd with coefficients in the same ring.  Since
	$\zeta_0$ is real and $\zeta_0^{-1}=\zeta_0/(1-\beta)\in R$, every Taylor
	coefficient $B_p^{(q)}(\zeta_0)/q!$ lies in $R[m]$ for even $p$ and in
	$i\,R[m]$ for odd $p$; the Taylor coefficients
	$\Psi_\infty^{(q)}(\zeta_0)/q!$ lie in $R$.  Induction on $j$ in
	\eqref{eq:etarec} then gives $\eta_j\in R[m]$ for even $j$ and
	$\eta_j\in i\,R[m]$ for odd $j$.  Indeed a term contributing to
	$[\varepsilon^j]$ has the form $c\,B_p^{(q)}(\zeta_0)\eta_{i_1}\cdots\eta_{i_q}$
	with $p+i_1+\cdots+i_q=j$ (or the same with $B_p$ replaced by $\Psi_\infty$,
	so $p=0$), and $c\in R$.  By the inductive hypothesis the product
	$\eta_{i_1}\cdots\eta_{i_q}$ carries $i^{\#\{l:\,i_l\text{ odd}\}}$, while
	$\sum_l i_l$ has the parity of the number of odd indices; since
	$B_p^{(q)}(\zeta_0)$ carries $i^{p\bmod2}$, the whole term carries
	$i^{(p+\sum_l i_l)\bmod2}=i^{j\bmod2}$.  Division by $2\zeta_0^3\in R$ is
	closed in $R[m]$.  This proves polynomiality and parity for all $j$; the
	$\eta_j$ of \eqref{eq:eta2345} are the first four instances.  Finally
	\eqref{eq:main}--\eqref{eq:imlambda} are
	immediate from $\lambda_k=\Lambda_k-im$; at $\beta=0$ the coefficients reduce to the
	values stated in the theorem, which follow from \eqref{eq:DR} at $b=0$
	(that is, from $z=k\sqrt{1+4/\Lambda^2}$ and the single ratio $I_{m-1}(z)/I_m(z)$;
	for $m=0$ this is \eqref{eq:phi}).
\end{proof}

\begin{theorem}\label{thm:axisym}
	Let $0<b^2<1$ and let $m\ge0$ be fixed.  For every $k\ge k_0(b^2,m)$, with
	$\lambda_k$ the root of Theorem~\ref{thm:root}, the linearized problem
	\eqref{eq:lin}--\eqref{eq:dyn} has a solution of the form \eqref{eq:mode0}, and
	\eqref{eq:main} holds.  For $m=0$ the mode is hydrodynamic, $H^1\equiv0$, and
	$\lambda_k$ is real; for $m\ne0$ it is genuinely magnetic,
	$H^1=(ibm/\Lambda)u^1\ne0$.  In both cases $u_3=-ik\Lambda p/B_a\ne0$.
\end{theorem}

\begin{proof}
	This is the construction in the last paragraph of the proof of Lemma~\ref{lem:hol},
	with $\Lambda_k$ from Theorem~\ref{thm:root}; the statements about $m=0$ and $m\ne0$
	are \eqref{eq:H}, and $u_3\ne0$ because $k\ne0$ and $p\not\equiv0$.
\end{proof}

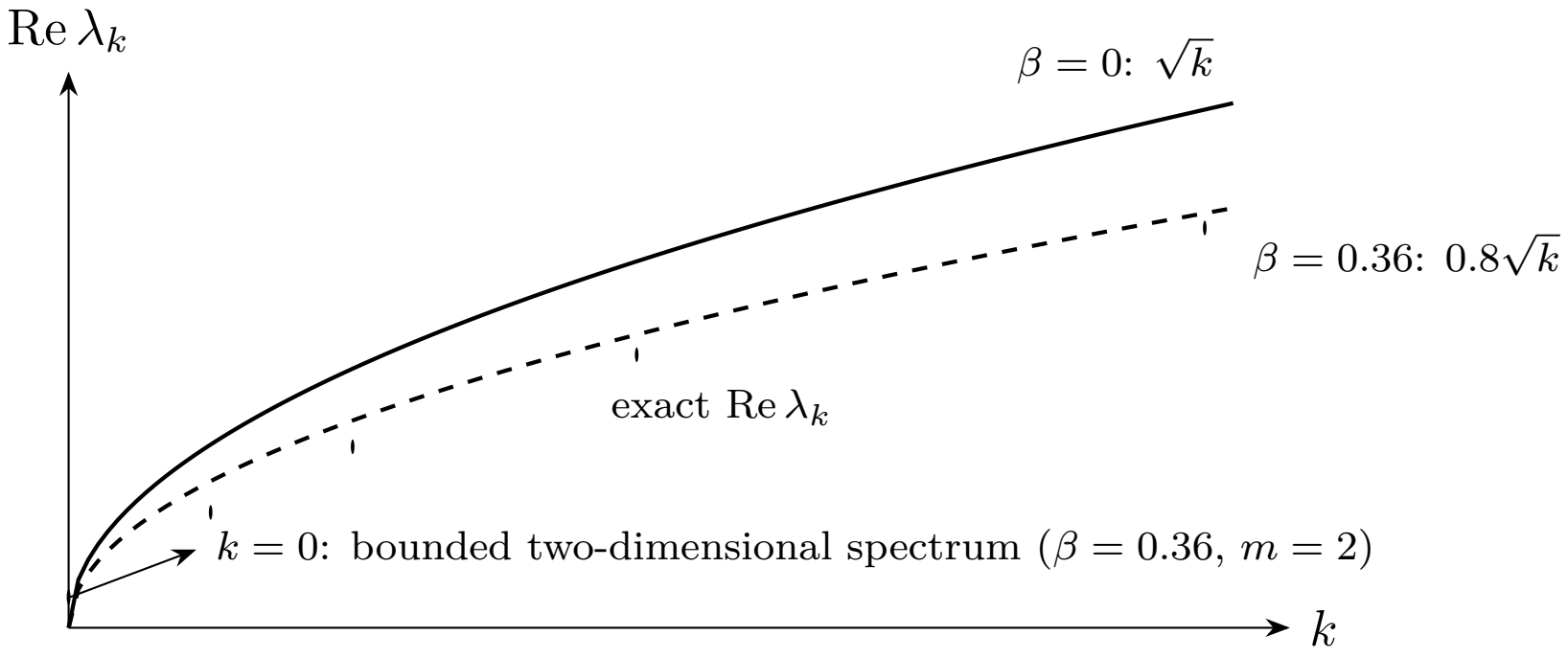
\begin{figure}[htbp]
	\centering
	\begin{tikzpicture}[>=Stealth,font=\small,xscale=0.098,yscale=0.40]
		\draw[->] (0,0) -- (86,0) node[right] {$k$};
		\draw[->] (0,0) -- (0,9.6) node[above] {$\operatorname{Re}\lambda_k$};
		\draw[thick] plot[domain=0:82,samples=120] (\x,{sqrt(\x)});
		\draw[thick,dashed] plot[domain=0:82,samples=120] (\x,{0.8*sqrt(\x)});
		\node[above left] at (82,9.06) {\scriptsize $\beta=0$: $\sqrt k$};
		\node[below right] at (82,7.16) {\scriptsize $\beta=0.36$: $0.8\sqrt k$};
		\fill (10,1.992) circle (3.6pt);
		\fill (20,3.124) circle (3.6pt);
		\fill (40,4.712) circle (3.6pt);
		\fill (80,6.901) circle (3.6pt);
		\node[below] at (46,4.45) {\scriptsize exact $\operatorname{Re}\lambda_k$};
		\fill (0,0.53) circle (3.8pt);
		\draw[->] (0.10,0.53) -- (9,1.35);
		\node[right] at (9,1.35) {\scriptsize $k=0$: bounded two-dimensional spectrum ($\beta=0.36$, $m=2$)};
	\end{tikzpicture}
	\caption{The leading term $\operatorname{Re}\lambda_k=\sqrt{(1-\beta)k}$ of the
		growth rate against the axial wavenumber, for $\beta=0$ and for $\beta=0.36$; the sharp
		expansion is \eqref{eq:sharp}.  The small dots are the exact roots of \eqref{eq:DR}
		at $k=10,20,40,80$ for $\beta=0.36$, $m=2$: they approach the dashed leading term
		from below, the ratio increasing from $0.79$ to $0.96$ over this range.  The larger
		dot marks the two-dimensional growth rate of Section~\ref{s:2d} at $k=0$, which is
		\emph{not} the limit of either curve: the leading term vanishes as $k\downarrow0$,
		whereas the reduction at $k=0$ degenerates and yields the bounded two-dimensional
		spectrum.  The four values were computed by Newton iteration on \eqref{eq:DR} with the
		large-$z$ expansion of $zI_{m-1}/I_m$ (twenty terms); at $k=80$ the root agrees with
		\eqref{eq:sharp} to four digits.}
	\label{fig:rate}
\end{figure}

Figure~\ref{fig:rate} shows the leading term: the two curves differ by the factor
$\sqrt{1-\beta}$.  The dot at $k=0$ is the two-dimensional growth rate of
Section~\ref{s:2d}; it is not the endpoint of the curves, because \eqref{eq:sharp}
is a large-$k$ expansion and the reduction degenerates at $k=0$.

\subsection{The scaled zero set on the cone}

Write
\begin{equation}\label{eq:coneA}
	\Lambda=\sqrt k\,\zeta,\; \mu=\frac m{\sqrt k},\;
	\varsigma_{m,k}=\sqrt{(1-\beta)k-\beta m^2}=\sqrt k\,\sqrt A,\;
	A=(1-\beta)-\beta\mu^2 .
\end{equation}
On a subcone $\mu\le\nu_0<\mu_\ast$, with $\mu_\ast=\sqrt{(1-\beta)/\beta}$ the
Kruskal--Schwarzschild value, every constant below depends on $\mu$ only through
$\nu_0$.  The cutoff $\nu_0$ is unrelated to the Sobolev exponent $\mu_0$ of
Theorem~\ref{thm:lin}.

\emph{Scaled branch and sector.}  With $\Lambda=\sqrt k\,\zeta$ and $m=\mu\sqrt k$ one has
$B_a=k(\zeta^2+\beta\mu^2)$, whence \eqref{eq:I} gives
\begin{equation}\label{eq:Escaledt}
	t=\frac{2(\zeta-i\beta\mu)}{\sqrt k\,(\zeta^2+\beta\mu^2)}=O_{\nu_0}(k^{-1/2}),
	\qquad Q=1+O_{\nu_0}(k^{-1}),\qquad z=k+O_{\nu_0}(1),
\end{equation}
uniformly for $\zeta$ in compact subsets of $\{\Re\zeta\ge c>0\}$ and $\mu\in[0,\nu_0]$.  Since
$\zeta^2+\beta\mu^2\ne0$ there, \eqref{eq:Ret} yields $\Re t>0$ and the principal square root
is holomorphic; moreover
\begin{equation}
	\Theta=1+\frac{\beta\mu^2}{\zeta^2}+O_{\nu_0}(k^{-1/2}),
	\qquad 0<c_1(\beta,\nu_0,c)\le\abs\Theta\le C_1(\beta,\nu_0,c),
\end{equation}
and $z$ lies in a fixed closed subsector of $\{\Re z>0\}$.  This is the scaled form of
Lemma~\ref{lem:Ebranch} with constants independent of $m$ and $k$ separately.

\emph{Scaled normal form.}  In the cone variables the odd powers of
$\varepsilon=k^{-1/2}$ cancel exactly.  Indeed $z/k=\sqrt Q$ with
$Q=1+4\varepsilon^2(\zeta-i\beta\mu)^2(\zeta^2+\beta\mu^2)^{-2}$ is an even power series
in $\varepsilon$; from \eqref{eq:Fpoly} the polynomial part contributes the odd terms
$(1-\beta)\mu\zeta^2\varepsilon$ and $\beta(1-\beta)\mu^3\varepsilon$, while
Lemma~\ref{lem:uniformbessel}, through the constant
$m-\tfrac12=\mu\varepsilon^{-1}-\tfrac12$ of \eqref{eq:IratioN}, contributes
$-(1-\beta)\mu(\zeta^2+\beta\mu^2)\varepsilon$; the three cancel identically.  Collecting
the even terms (the $m^2/2z=\mu^2/2+O_{\nu_0}(k^{-1})$ term of
Lemma~\ref{lem:uniformbessel} enters \eqref{eq:Fpoly} only multiplied by $B_a=O(k)$, hence
contributes $O(k^{-1})$ to $k^{-2}F$) one obtains, uniformly for $\mu\in[0,\nu_0]$ and
$\zeta$ in compact subsets of $\{\operatorname{Re}\zeta\ge0\}\setminus\{S=0\}$, where
$S:=\zeta^2+\beta\mu^2$ (there
$\abs t\le C\varepsilon\le1/2$ for $k\ge k_0$, so that $z$ stays in a fixed closed
subsector of the right half-plane), for
$\Psi_k(\zeta):=k^{-2}F(\sqrt k\,\zeta)$,
\begin{equation}\label{eq:EscaledPsi}
	\Psi_k(\zeta)=\Psi_\infty^\mu(\zeta)+\varepsilon^2C_2(\zeta)+O_{\nu_0}(\varepsilon^4),\qquad
	\Psi_\infty^\mu(\zeta)=(\zeta^2-A)(\zeta^2+\beta\mu^2),
\end{equation}
where $C_2$ is holomorphic near $0$, with
\begin{equation}\label{eq:C20}
	C_2(0)=\frac\beta2\Big[(\beta-1)\mu^4-(5\beta+3)\mu^2+4(1-\beta)\Big].
\end{equation}
The term $\beta^2\mu^4$ in $\Psi_\infty^\mu$ comes from $c_0/k^2$ and cannot be dropped when
$m=\mu\sqrt k$; with it, the factorization is exact and the two roots are
$\zeta=\pm\sqrt A$ (Rayleigh--Taylor) and $\zeta=\pm i\sqrt\beta\,\mu$ (Alfv\'en).

\emph{Scaled zero set.}  Let $\nu_0<\mu_\ast$ and put $a_0=(1-\beta)-\beta\nu_0^2>0$.  On the
circle $\abs{\zeta-\sqrt A}=\rho$, with $\rho$ small depending on $a_0$, one has
$\abs{\Psi_\infty^\mu}\ge c_\rho>0$ uniformly in $\mu\le\nu_0$, because
$(\Psi_\infty^\mu)'(\sqrt A)=2\sqrt A\,(1-\beta)\ge2\sqrt{a_0}(1-\beta)$.  By
\eqref{eq:EscaledPsi} and Rouch\'e's theorem, for $k\ge k_0(\beta,\nu_0)$ the function
$\Psi_k$ has exactly one zero in that disc; at that zero the expansion of
$\Psi_\infty^\mu$ about $\sqrt A$ gives
$\abs{\zeta-\sqrt A}=O(\varepsilon^2/\sqrt{a_0})$, hence
\begin{equation}\label{eq:scaledzero}
	\abs{\Lambda-\varsigma_{m,k}}=O(k^{-1/2})\le C(\beta,\gamma,\nu_0)/\gamma
	\quad\text{for } k\ge k_0(\beta,\gamma,\nu_0),
	\quad \Lambda=\sqrt k\,\zeta ,
\end{equation}
and this zero satisfies $\Re\Lambda\ge\Re\varsigma_{m,k}-Ck^{-1/2}\ge\gamma$ for
$k\ge k_0(\beta,\gamma,\nu_0)$.

\emph{Zeros outside the Alfv\'en neighborhood.}  Write $c=\zeta-i\beta\mu$, so that $t=2\varepsilon c/S$ and $\Psi_\infty^\mu=(\zeta^2-A)S$.  The only
singularity of $C_2$ is the simple pole of the term $-2(1-\beta)c^2/S$ at $S=0$;
since $\abs c\le\abs\zeta+\beta\nu_0$,
\begin{equation}\label{eq:C2bound}
	\abs{C_2(\zeta)}\le C(1+\abs\zeta^2)\Big(1+\frac{\mu^2}{\abs S}\Big).
\end{equation}
Fix $\Delta_0\in(0,\tfrac1{16}(1-\beta))$, put $R=2\sqrt{1-\beta}$ and
$k_0=k_0(\beta,\nu_0,\gamma,\Delta_0)$.  On the set $\mathcal E$ of $\zeta$ with
$\operatorname{Re}\zeta>0$, $\abs\zeta\le R$, $\abs S\ge\Delta_0$ and
$\abs{\zeta-\sqrt A}\ge\rho$, one has $\abs{\zeta^2-A}\ge c_A>0$; there the
$\varepsilon^2C_2$ term in \eqref{eq:EscaledPsi} is at most
$C\varepsilon^2(1+\nu_0^2/\Delta_0)$ by \eqref{eq:C2bound} and the
$O_{\nu_0}(\varepsilon^4)$ remainder is at most $C\varepsilon^2$ for $k\ge k_0$,
while $\abs{\Psi_\infty^\mu}=\abs{\zeta^2-A}\abs S\ge
c_A\Delta_0$; for $k\ge k_0$ the correction is therefore strictly smaller.  For
$\abs\zeta\ge R$ one
has $\abs{\zeta^2-A}\ge c\abs\zeta^2$ and
$\abs S\ge\abs{\zeta^2-\beta\mu^2}\ge\tfrac34\abs\zeta^2$, since
$\beta\nu_0^2<\beta\mu_\ast^2=1-\beta=\tfrac14R^2\le\tfrac14\abs\zeta^2$, hence
$\abs{\Psi_\infty^\mu}\ge c\abs\zeta^4$.  On this tail $\abs c\le\abs\zeta+\beta\nu_0
\le\tfrac32\abs\zeta$ and
$\abs t=2\varepsilon\abs c/\abs S\le4\varepsilon/\abs\zeta\le1/4$ for $k\ge k_0$,
so that $z=k\sqrt Q=k(1+O(t^2))$ lies in a fixed closed subsector of the right
half-plane with $\abs z\ge k/2$, and Lemma~\ref{lem:uniformbessel} applies:
writing $R_m(z):=zI_{m-1}(z)/I_m(z)$,
\[
\frac{R_m(z)}k=\frac zk+\mu\varepsilon-\tfrac12\varepsilon^2
+\frac{\mu^2\varepsilon^2}{2\,(z/k)}+O_{\nu_0}(k^{-2}) .
\]
Substituting $\Lambda=\sqrt k\,\zeta$, $m=\mu\sqrt k$ and this expansion into
$k^{-2}F$, with $z/k=\sqrt Q=1+t^2/2+O(t^4)$, the odd powers of $\varepsilon$ cancel
as in the normal form, and the even error on this tail is
$O(\varepsilon^4(1+\abs\zeta^2))$; together with \eqref{eq:C2bound} (where
$\mu^2/\abs S\le\tfrac43\nu_0^2/\abs\zeta^2\le C$) this gives
\[
\abs{\Psi_k-\Psi_\infty^\mu}\le C\varepsilon^2\abs\zeta^2(1+\nu_0^2)
+C\varepsilon^4\abs\zeta^4 ,
\]
which is smaller than $c\abs\zeta^4$ for $k\ge k_0$.  For $\abs\zeta\ge1/\varepsilon$,
that is $\abs\Lambda\ge k$, the polynomial part of \eqref{eq:Fpoly} dominates:
$B_a=\Lambda^2(1+O(k^{-1}))$, $z=k(1+O(k^{-2}))$ and
$zI_{m-1}/I_m=z(1+O(\mu\varepsilon))$, so that $F=\Lambda^4(1+O(k^{-1}))\ne0$.
Hence $\Psi_k$ has no zero in
$\{\abs S\ge\Delta_0,\ \operatorname{Re}\zeta>0\}\setminus
\{\abs{\zeta-\sqrt A}<\rho\}$.

The set $\abs S<\Delta_0$ is a neighborhood of the two Alfv\'en points
$\zeta=\pm i\mu\sqrt\beta$: each of its points is within $\sqrt{\Delta_0}$ of one of
them, since the smaller of the two factors in
$\abs S=\abs{\zeta-i\mu\sqrt\beta}\abs{\zeta+i\mu\sqrt\beta}$ is at most
$\sqrt{\abs S}<\sqrt{\Delta_0}$, and the expansion \eqref{eq:EscaledPsi} is not
uniform there.  Since
$\abs{\sqrt A-i\mu\sqrt\beta}^2=A+\beta\mu^2=1-\beta$, the distance from $\sqrt A$
to either point is $\sqrt{1-\beta}$; with $\Delta_0<(1-\beta)/16$ the
neighborhood therefore stays at distance $>\rho$ from $\sqrt A$, uniformly in $\mu$.  On the imaginary axis
the reduction is real: for $\Lambda=i\xi$ with $\xi\in\R$ the quantity $z^2=k^2Q$ is
real, so $z$ is real or purely imaginary, and in both cases
$zI_{m-1}(z)/I_m(z)\in\R$, because $I_n(iy)=i^nJ_n(y)$; hence $F(i\xi)\in\R$.
As $\xi\to\pm\sqrt\beta m$ the argument
$z=k\sqrt{1-4(\xi-\beta m)^2/(\beta m^2-\xi^2)^2}$ tends to infinity along the
imaginary axis, where $zI_{m-1}(z)/I_m(z)=yJ_{m-1}(y)/J_m(y)$ oscillates; the real
function $F(i\xi)$ therefore has infinitely many zeros accumulating at
$\zeta=\pm i\mu\sqrt\beta$, all with $\Re\Lambda=0$.  Two of the degenerate values
$D_a=0$ (Lemma~\ref{lem:Droots}), namely the roots of the factor
$\Lambda^2+2i\Lambda+\beta(m^2+2m)$, are also zeros of $F$ for $m\ge1$: at $z=0$
one has $zI_{m-1}/I_m\to2m$, and $B_a^2+\kappa^2\Lambda^2=D_a=0$ there, so that
$F=(1-\beta)m(B_a-i\kappa\Lambda)-2(1-\beta)mB_a
=-(1-\beta)m(B_a+i\kappa\Lambda)=0$, since
$B_a+i\kappa\Lambda=\Lambda^2+2i\Lambda+\beta(m^2+2m)$ vanishes at these roots.
The reduction is singular at both ($z=0$, Remark~\ref{rem:degenerate}), so the
reconstruction below does not apply to them; they lie on the imaginary axis and
play no role in what follows.  For $m\ge1$ the two roots of the other quadratic factor
$P_1=\Lambda^2-2i\Lambda+\beta(m^2-2m)$ are not zeros of $F$: there $z=0$ and
$zI_{m-1}/I_m\to2m$, so $F=-(1-\beta)m(B_a+i\kappa\Lambda)=-(1-\beta)mP_2$ with
$P_2=\Lambda^2+2i\Lambda+\beta(m^2+2m)$, and $P_2-P_1=4i(\Lambda-i\beta m)\ne0$
at these points, since $P_1(i\beta m)=\beta m^2(1-\beta)\ne0$.  For $m=0$ the
two quadratic factors reduce to
$\Lambda(\Lambda\mp2i)$: the values $\Lambda=\pm2i$ lie at $z=0$ and are zeros of
$F$, while $\Lambda=0$ has $B_a=0$ and is the frozen-in kernel of
Proposition~\ref{prop:neutral}(a).

Every zero of $F$ on the imaginary axis other than these values has $B_a\ne0$,
$D_a\ne0$ and $I_m(z)\ne0$.  At a zero with $\Lambda\ne0$ the profile
$p=I_m(zr)/I_m(z)$ together with \eqref{eq:comp} reconstructs an eigenmode, the
argument of Lemma~\ref{lem:hol} using only the non-degeneracy conditions
\eqref{eq:nondeg} and not the sign of $\Re\Lambda$; these are the neutral
Alfv\'enic modes.  The value $\Lambda=0$, at which the reduction is singular, is
excluded from this reconstruction and is classified by
Proposition~\ref{prop:neutral}: it carries the frozen-in kernel for $m=0$, a
neutral mode for $m\ge1$, $m\ne2$, precisely when \eqref{eq:neutralBC} holds, and
none for $m=2$.

Consequently, for every $\Delta_0>0$ and every $k\ge k_0(\beta,\nu_0,\gamma,\Delta_0)$, each zero
of $F$ in $\{\Re\Lambda\ge\gamma\}$ either lies in the disc
$\abs{\zeta-\sqrt A}<\rho$ or in the neighborhood $\{\abs S<\Delta_0\}$ of the
Alfv\'en points; the disc zero is the only one outside that neighborhood, and
\eqref{eq:scaledzero} holds for it.  Since $\Delta_0$ is arbitrary, every other zero
approaches $\zeta=\pm i\mu\sqrt\beta$ in the scaled variable.

\emph{The critical window.}  Put
\begin{equation}\label{eq:gmu}
	\mu:=\frac m{\sqrt k},\qquad \mu_\ast:=\sqrt{\frac{1-\beta}\beta},\qquad
	\delta:=(1-\beta)-\beta\mu^2,\qquad
	g(\mu):=\frac{1+6\beta+\beta^2}{2(1-\beta)}\,\mu^2-\frac{5-\beta}{2},
\end{equation}
so that $\delta$ is the signed distance, in the scaled variable, from the
Kruskal--Schwarzschild value $\mu_\ast$, and $\delta=A$ with $A$ the quantity of
\eqref{eq:coneA}; in particular $\delta=0$ exactly at $\mu=\mu_\ast$.  At the critical
index the two constants are related by $\beta\mu_\ast^2=1-\beta$, hence
\begin{equation}\label{eq:gmustar}
	g(\mu_\ast)=\frac{1+6\beta+\beta^2}{2\beta}-\frac{5-\beta}{2}
	=\frac{1+\beta+2\beta^2}{2\beta}>0,
\end{equation}
so the limit rate $\Lambda_\ast=\sqrt{g(\mu_\ast)}$ used below is real and positive.
The analysis is carried out for
\begin{equation}\label{eq:criticalrange}
	\tfrac12\mu_\ast\sqrt k\le m\le\mu_\ast\sqrt k+1,
\end{equation}
that is, for $\tfrac12\mu_\ast\le\mu\le\mu_\ast+k^{-1/2}$.

\begin{lemma}[Uniform normal form]\label{lem:normalform}
	Let $S=\zeta^2+\beta\mu^2$, $\varepsilon=k^{-1/2}$, and
	$A_\ast:=\{\pm i\mu\sqrt\beta:\ \tfrac12\mu_\ast\le\mu\le\mu_\ast+1\}$.  On the range
	\eqref{eq:criticalrange}, uniformly for $\zeta$ in compact subsets of $\mathbb C$ at a
	positive distance from $A_\ast$,
	\begin{equation}\label{eq:Psimu}
		\Psi_k(\zeta)=\Psi_\infty^\mu(\zeta)+\varepsilon^2C_2(\zeta)+O(\varepsilon^4),
		\qquad \Psi_\infty^\mu(\zeta)=(\zeta^2-\delta)S,
	\end{equation}
	with $C_2$ holomorphic near $0$ and $C_2(0)$ as in \eqref{eq:C20}.  Moreover
	$F(-\overline\Lambda)=\overline{F(\Lambda)}$ and
	$\Psi_k(-\overline\zeta)=\overline{\Psi_k(\zeta)}$.
\end{lemma}

\begin{proof}
	The cancellation of the odd powers of $\varepsilon$ that produced
	\eqref{eq:EscaledPsi} is an algebraic identity in $\mu$ and does not use
	$\mu<\mu_\ast$.  On the range \eqref{eq:criticalrange}, $\mu$ is bounded above and
	below by positive constants, and on a compact set at a positive distance from
	$A_\ast$ one has $\abs S\ge c>0$ and
	$\abs t=2\varepsilon\abs{\zeta-i\beta\mu}/\abs S=O(\varepsilon)$, so $\Re z\ge k/2$
	and the derivation of \eqref{eq:EscaledPsi} applies verbatim; it gives
	\eqref{eq:Psimu} uniformly there.  For the symmetry, on the principal branch
	$Q(-\overline\Lambda)=\overline{Q(\Lambda)}$ and
	$z(-\overline\Lambda)=\overline{z(\Lambda)}$, and
	$I_m(\overline z)=\overline{I_m(z)}$; hence
	$F(-\overline\Lambda)=\overline{F(\Lambda)}$, which in the scaled variable reads
	$\Psi_k(-\overline\zeta)=\overline{\Psi_k(\zeta)}$.
\end{proof}

\begin{lemma}[The pair]\label{lem:pair}
	Let $\varrho\in(0,\tfrac18\sqrt{1-\beta})$ and let $k_0$ be so large that
	$g(\mu_\ast)/k_0\le\varrho^2/2$.  For $k\ge k_0$ the zeros of $\Psi_k$ in the discs
	below are as follows: if $\delta\ge\varrho^2$, exactly two, counted with multiplicity,
	in the union of the discs $\abs{\zeta\mp\sqrt\delta}<\varrho$; if
	$\abs\delta\le\varrho^2$, exactly two in the disc $\abs\zeta<2\varrho$; if
	$\delta<-\varrho^2$, exactly one in each of the discs
	$\abs{\zeta\mp i\sqrt{\abs\delta}}<\varrho$, and that zero lies on the imaginary axis.
	In every case these zeros are paired by $\zeta\mapsto-\overline\zeta$.
\end{lemma}

\begin{proof}
	For $\delta\ge\varrho^2$ the discs $\abs{\zeta\mp\sqrt\delta}\le\varrho$ satisfy
	$\abs S=\abs{\delta+\beta\mu^2+O(\varrho)}\ge c>0$ on their boundaries, where
	\eqref{eq:Psimu} holds and
	$\abs{\Psi_k-\Psi_\infty^\mu}\le C\varepsilon^2$; on the same circles
	$\abs{\Psi_\infty^\mu}\ge\varrho\sqrt\delta\,\abs S\ge c>0$, since $\Psi_\infty^\mu$
	has a simple zero at each of $\pm\sqrt\delta$.  Rouch\'e's theorem gives exactly two
	zeros of $\Psi_k$ in these discs, counting multiplicity.  For
	$\abs\delta\le\varrho^2$ the single disc $\abs\zeta\le2\varrho$ contains both zeros of
	$\Psi_\infty^\mu$ near the origin, namely $\pm\sqrt\delta$ when $\delta\ge0$ and
	$\pm i\sqrt{\abs\delta}$ when $\delta<0$; on its boundary
	$\abs{\zeta^2-\delta}\ge3\varrho^2$ and
	$\abs S\ge\beta\mu^2-4\varrho^2\ge c>0$, so $\abs{\Psi_\infty^\mu}\ge c>0$; Rouch\'e
	again gives two zeros.  For $\delta<-\varrho^2$ the zeros of $\Psi_\infty^\mu$ near
	the origin are $\pm i\sqrt{\abs\delta}$, at distance $\sqrt{1-\beta}+O(\varrho)$ from
	the Alfv\'en points; on $\abs{\zeta\mp i\sqrt{\abs\delta}}=\varrho$ one has
	$\abs S\ge c>0$, $\abs{\zeta^2-\delta}\ge\varrho\sqrt{\abs\delta}/2$, and
	$\abs{\Psi_k-\Psi_\infty^\mu}\le C\varepsilon^2(1+\abs\delta)$, so Rouch\'e gives
	exactly one zero in each of these discs when $k\ge k_0$.  By
	$\Psi_k(-\overline\zeta)=\overline{\Psi_k(\zeta)}$ the map
	$\zeta\mapsto-\overline\zeta$ sends each of the two discs
	$\abs{\zeta\mp i\sqrt{\abs\delta}}<\varrho$ onto itself; the unique zero in a disc is
	therefore fixed by it, hence lies on the imaginary axis.  The same symmetry pairs the
	zeros in the other two cases.
\end{proof}

\begin{lemma}[Location of the pair]\label{lem:location}
	On the range \eqref{eq:criticalrange}, the zeros $\zeta_k$ of Lemma~\ref{lem:pair}
	satisfy
	\begin{equation}\label{eq:KScross}
		\zeta_k^2=\delta+\frac{g(\mu)}{k}+O\big(k^{-1}\sqrt{\abs\delta}+k^{-3/2}\big),
	\end{equation}
	the remainder being $O(k^{-5/4})$ when $\delta=O(k^{-1/2})$, $O(k^{-3/2})$ at
	$\delta=0$, and $O(k^{-1})$ when $c\le\delta\le C$.
\end{lemma}

\begin{proof}
	At a zero $\zeta_k$, by \eqref{eq:Psimu},
	\[
	(\zeta_k^2-\delta)(\zeta_k^2+\beta\mu^2)=-\varepsilon^2C_2(\zeta_k)+O(\varepsilon^4),
	\]
	and $\zeta_k^2+\beta\mu^2=1-\beta+O(\varepsilon^2)$.  Hence
	\[
	\zeta_k^2=\delta-\frac{\varepsilon^2C_2(\zeta_k)}{1-\beta}+O(k^{-2}),
	\]
	and since a first iteration of the same substitution gives
	$\abs{\zeta_k^2-\delta}=O(\varepsilon^2)$, hence
	$\abs{\zeta_k-\sqrt\delta}=O(\varepsilon^2/\max(\sqrt\delta,\varepsilon))$, the
	substitution of $\zeta_k$ by $\sqrt\delta$ in $C_2$, which is holomorphic at
	$\sqrt\delta$ (there $S=1-\beta$), costs
	$O(\varepsilon^4/\max(\sqrt\delta,\varepsilon))$, that is $O(k^{-2})$ when
	$\delta\ge c>0$ and $O(k^{-3/2})$ at $\delta=0$; evaluating
	\[
	C_2(\sqrt\delta)=2\delta-2\beta\mu^2-\frac{(1-\beta)^2(\mu^2-1)}2
	-2i(1+\beta)\mu\sqrt\delta
	\]
	gives, since $\delta=(1-\beta)-\beta\mu^2$,
	\[
	-\frac{C_2(\sqrt\delta)}{1-\beta}=g(\mu)+\frac{2i(1+\beta)\mu\sqrt\delta}{1-\beta},
	\]
	so that
	\[
	\zeta_k^2=\delta+\frac{g(\mu)}k+O\big(k^{-1}\sqrt{|\delta|}+k^{-3/2}\big),
	\]
	the imaginary part $2i(1+\beta)\mu\sqrt\delta/((1-\beta)k)$ in the preceding identity
	being absorbed by the remainder; at $\delta=0$ the leading remainder is the substitution error
	$O(k^{-3/2})$, whose leading part is purely imaginary and whose real part is
	$O(k^{-2})$, because
	$C_2'(0)=-2i(1+\beta)\mu_\ast$ and $\zeta_k=\pm\sqrt{g(\mu_\ast)/k}\,(1+O(k^{-1/2}))$.
	This is \eqref{eq:KScross}; the regimes of the remainder are immediate
	from $k^{-1}\sqrt{\abs\delta}=O(k^{-5/4})$ for $\delta=O(k^{-1/2})$, from the
	substitution cost $O(k^{-3/2})$ at $\delta=0$, and from $O(k^{-1}\sqrt{\abs\delta})$
	for $c\le\delta\le C$.
\end{proof}

\begin{lemma}[Signs at the endpoints]\label{lem:signs}
	Let $\delta k+g(\mu)\le-c_0$, $\abs\delta\le\varrho^2$,
	$\abs\delta\le c_0/C_0$, and $c_0k\ge1$, where
	$\varrho\in(0,\tfrac18\sqrt{1-\beta})$ and $C_0=C_0(\beta)$ is a fixed constant.
	Then for $k\ge k_0(\beta)$,
	\[
	F(0)\ \ge\ \tfrac{c_0}{2}\beta\mu^2k\ >\ 0,
	\qquad
	F\big(\pm i\sqrt{k\abs\delta}\big)\ <\ 0 .
	\]
\end{lemma}

\begin{proof}
	From
	$k^{-2}F(0)=\Psi_k(0)=-\delta\beta\mu^2+\varepsilon^2C_2(0)+O(\varepsilon^4)$ and
	$C_2(0)=-(1-\beta)g(\mu)+O(\delta)$ one gets
	\[
	\begin{aligned}
		F(0)&=-\delta\beta\mu^2k^2-(1-\beta)g(\mu)k+O(k\abs\delta)+O(1)\\
		&=\beta\mu^2k\Bigl(-\delta k-g(\mu)\frac{\mu_\ast^2}{\mu^2}\Bigr)+O(k\abs\delta)+O(1)
		\ \ge\ \tfrac{c_0}{2}\beta\mu^2k>0 ,
	\end{aligned}
	\]
	for $k\ge k_0$: on $\abs\delta\le c_0/C_0$ one has
	$\abs{\mu-\mu_\ast}\le C\abs\delta\le c_0/4$ for $C_0$ large, so
	$g(\mu)\mu_\ast^2/\mu^2\le g(\mu)+c_0/4$, and the error $O(k\abs\delta)+O(1)$ is at
	most $\tfrac14c_0\beta\mu^2k$, because $\abs\delta\le c_0/C_0$ and $c_0k\ge1$.
	At $\xi=\pm\xi_0$ with $\xi_0:=\sqrt{k\abs\delta}$, that is, $\zeta=\pm i\sqrt{\abs\delta}$,
	the leading term $\Psi_\infty^\mu$ vanishes and the expansion gives
	$F(\pm i\xi_0)=k\,C_2(\pm i\sqrt{\abs\delta})(1+o(1))$, where
	\[
	C_2(\pm i\sqrt{\abs\delta})
	=-2\beta\mu^2-\frac{(1-\beta)^2(\mu^2-1)}2\pm2(1+\beta)\mu\sqrt{\abs\delta}
	+O(\abs\delta),
	\]
	in which the third term is at most $2(1+\beta)\mu_\ast\varrho$, while the first two
	are bounded away from zero by $c(\beta)>0$: at $\mu=\mu_\ast$ their sum equals
	\begin{align*}
		-2\beta\mu_\ast^2-\frac{(1-\beta)^2(\mu_\ast^2-1)}2
		&=-2(1-\beta)-\frac{(1-\beta)^2(1-2\beta)}{2\beta}\\
		&=(1-\beta)\Big[-2+\frac{(1-\beta)(2\beta-1)}{2\beta}\Big]
		<0 ,
	\end{align*}
	and it changes by $O(\varrho^2)$ over $\abs\delta\le\varrho^2$, while the ratio of its
	modulus to $2(1+\beta)\mu_\ast\varrho$ exceeds $3$ for $0<\beta<1$ and
	$\varrho\le\sqrt{1-\beta}/8$.  Hence $C_2(\pm i\sqrt{\abs\delta})<0$, and therefore
	$F(0)>0$ and $F(\pm i\xi_0)<0$.
\end{proof}

\begin{proposition}[The Rayleigh--Taylor branch across the Kruskal--Schwarzschild value]
	\label{prop:KScross}
	Let $\mu_\ast$, $\delta$ and $g$ be as in \eqref{eq:gmu}.  For every separation
	constant $c_0>0$ there are $\varrho\in(0,\tfrac18\sqrt{1-\beta})$, with
	$\varrho^2\le c_0/C_0$ for the constant $C_0$ of Lemma~\ref{lem:signs}, and
	$k_0=k_0(\beta,c_0)$ such that for $k\ge k_0$ and every integer $m$ satisfying
	\eqref{eq:criticalrange}, uniformly in $m$, the zeros of $\Psi_k$ in those discs are
	those of Lemma~\ref{lem:pair}, they satisfy \eqref{eq:KScross}, and:
	\begin{enumerate}[label={\rm (\roman*)}]
		\item if $\delta k+g(\mu)\ge c_0$, the two zeros lie off the imaginary axis, and the
		one with $\operatorname{Re}\zeta_k>0$ satisfies
		\begin{equation}\label{eq:KSrate}
			\operatorname{Re}\Lambda_k=\sqrt{(1-\beta)k-\beta m^2+g(\mu)}\,\bigl(1+o(1)\bigr)>0 ;
		\end{equation}
		for $\delta\ge c>0$ this sharpens to
		$\operatorname{Re}\Lambda_k=\sqrt{(1-\beta)k-\beta m^2+g(\mu)}+O(k^{-3/2})$,
		refining \eqref{eq:uniformrate};
		\item if $\delta k+g(\mu)\le-c_0$, both zeros lie exactly on the imaginary axis
		and $\operatorname{Re}\Lambda_k=0$, so the Rayleigh--Taylor growth is absent;
		\item the transition is confined to the band $\abs{\delta k+g(\mu_\ast)}\le C_1k^{-1/2}$,
		with a constant $C_1=C_1(\beta)$: if $\delta k+g(\mu_\ast)\ge C_1k^{-1/2}$ the pair grows,
		and if $\delta k+g(\mu_\ast)\le-C_1k^{-1/2}$ both of its zeros lie on the imaginary axis.
		Consequently growth ceases below $\delta_\ast=-g(\mu_\ast)/k+O(k^{-3/2})$.
	\end{enumerate}
	At $\delta=0$ one has $\operatorname{Re}\Lambda_k=\sqrt{g(\mu_\ast)}(1+O(k^{-1}))$,
	so that along the sequence $k\to\infty$ with $m=\mu_\ast\sqrt k\in\Z$
	\[
	\operatorname{Re}\Lambda_k\ \longrightarrow\ \Lambda_\ast:=\sqrt{g(\mu_\ast)}
	=\sqrt{\frac{1/\beta+2\beta+1}{2}} .
	\]
\end{proposition}

\begin{proof}
	The normal form is Lemma~\ref{lem:normalform}, the count and the symmetry are
	Lemma~\ref{lem:pair}, and the location of the pair is Lemma~\ref{lem:location}.
	
	{(i)}  Write $\zeta_k^2=\delta+g(\mu)/k+\alpha_k$ and $s=\zeta_k^2-\delta$.  From
	the proof of Lemma~\ref{lem:location},
	\begin{equation}\label{eq:KSc2der}
		C_2(\sqrt\delta)=-(1-\beta)g(\mu)-2i(1+\beta)\mu\sqrt\delta\qquad(\delta\ge0),
	\end{equation}
	and $\abs{s}=O(\varepsilon^2)$.  The symmetry of Lemma~\ref{lem:normalform} gives
	$C_2(-\overline\zeta)=\overline{C_2(\zeta)}$, so that $\operatorname{Re}C_2$ is even
	and $\operatorname{Im}C_2$ is odd in $\zeta$.
	
	For $0\le\delta\le k^{-1}$ one has $\abs{\zeta_k}=O(k^{-1/2})$; $C_2$ is
	holomorphic near the origin, so $C_2(\zeta_k)=C_2(0)+O(\abs{\zeta_k})$, where
	$C_2(0)=-(1-\beta)g(\mu_\ast)+O(\delta)=-(1-\beta)g(\mu)+O(\delta)$ by
	\eqref{eq:KSc2der} at $\delta=0$ and $\abs{\mu-\mu_\ast}=O(\delta)$.  The
	relation \eqref{eq:Psimu} therefore gives first
	$\operatorname{Im}s=O(\varepsilon^2\abs{\zeta_k}+\varepsilon^4)=O(k^{-3/2})$ and
	$\operatorname{Re}s=g(\mu)/k+O(k^{-3/2})$; then
	$\operatorname{Re}\zeta_k\asymp k^{-1/2}$ and
	$\operatorname{Im}\zeta_k=\operatorname{Im}s/(2\operatorname{Re}\zeta_k)=O(k^{-1})$,
	and the real part of the $O(\abs{\zeta_k})$ term in $C_2(\zeta_k)$ is
	$O(\abs{\operatorname{Im}\zeta_k}+\abs{\zeta_k}^2)=O(k^{-1})$, so it contributes
	$O(\varepsilon^2k^{-1})=O(k^{-2})$ and
	$\operatorname{Re}s=g(\mu)/k+O(k^{-2})$.
	
	For $\delta\ge k^{-1}$ expand at $\sqrt\delta$: for $\zeta=\sqrt{\delta+s}$,
	\begin{equation}\label{eq:KSc2exp}
		C_2(\zeta)=C_2(\sqrt\delta)+C_2'(\sqrt\delta)\,\frac{s}{2\sqrt\delta}
		+O(s^2/\delta),
	\end{equation}
	where $C_2'(0)$ is purely imaginary ($\operatorname{Im}C_2$ being odd on the
	real axis) and $C_2$ is holomorphic on $\{\abs\zeta\le c\}$; hence
	$\operatorname{Re}C_2'(\sqrt\delta)=O(\sqrt\delta)$ for $\delta\le c$, while
	$\abs{C_2'}\le C$ in any case.  The imaginary part of \eqref{eq:Psimu} gives
	$\operatorname{Im}s=2(1+\beta)\mu\sqrt\delta\,\varepsilon^2/(1-\beta)
	+O(k^{-2}/\sqrt\delta)$, and the real part gives
	$(1-\beta)\operatorname{Re}s=(1-\beta)g(\mu)/k+O(k^{-2})$, the contributions of
	$C_2'$ being $O(\varepsilon^2\operatorname{Re}s)=O(k^{-2})$ for $\delta\le c$,
	$O(\varepsilon^2\operatorname{Re}s/\sqrt\delta)=O(k^{-2})$ for $\delta\ge c$, and
	$O(\varepsilon^2\operatorname{Im}s/\sqrt\delta)=O(\varepsilon^4)$.  Hence
	\begin{equation}\label{eq:alphareal}
		\operatorname{Re}\alpha_k=O(k^{-2}),\qquad
		\operatorname{Im}\alpha_k=O(k^{-1}\sqrt\delta+k^{-3/2})
	\end{equation}
	uniformly in the window.  Finally, $\zeta_k^2=\delta_k+iB$ with
	$\delta_k=\delta+g(\mu)/k+\Re\alpha_k$ and $B=\operatorname{Im}\zeta_k^2$ satisfies
	$\delta_k\ge c(\delta+k^{-1})$ for a constant $c=c(\beta)>0$.  For $\delta\ge0$
	one has $\mu\le\mu_\ast$, and $\mu\mapsto k(1-\beta-\beta\mu^2)+g(\mu)$ is decreasing
	on the window for $k\ge k_0$, so $\delta k+g(\mu)\ge g(\mu_\ast)>1$.  For $\delta<0$
	the bound is immediate when $\delta+k^{-1}\le0$, while for $-k^{-1}<\delta<0$ it
	follows from $\delta_k\ge(g(\mu_\ast)-1)/k$.  Also
	$B=O(k^{-1}\sqrt\delta+k^{-3/2})$; hence
	\[
	\operatorname{Re}\Lambda_k=\sqrt k\,\operatorname{Re}\zeta_k
	=\sqrt{k\delta_k}\Big(1+O\big(B^2/\delta_k^2\big)\Big)
	=\sqrt{\delta k+g(\mu)}\Big(1+O\big(k^{-2}/\delta+k^{-1}\big)\Big)
	\]
	uniformly in the window $m\le\mu_\ast\sqrt k$, and at $\delta=0$ the same
	computation gives $\operatorname{Re}\Lambda_k=\sqrt{g(\mu_\ast)}(1+O(k^{-1}))$.
	This is \eqref{eq:KSrate}.  When $\delta\ge c$ the sharper estimate
	$\Re\alpha_k=O(k^{-2})$ of \eqref{eq:alphareal} gives
	$\Re(\zeta_k^2)=\delta+g(\mu)/k+O(k^{-2})$ and hence
	$\sqrt{k\delta_k}=\sqrt{\delta k+g(\mu)}+O(k^{-3/2})$; combined with
	$B^2/\delta_k^2=O(k^{-2})$ this yields the additive form stated in (i).
	
	For $-g(\mu)/k<\delta<0$ one has $\abs\delta<g(\mu)/k\le\varrho^2/2$ by the choice of
	$k_0$, so \eqref{eq:KScross} applies and gives
	$\operatorname{Re}\zeta_k^2=\delta+g(\mu)/k+O(k^{-3/2})\ge c_0/(2k)$ together with
	$\abs{\operatorname{Im}\zeta_k^2}\le Ck^{-3/2}$.  Hence
	\[
	\operatorname{Re}\Lambda_k=\sqrt{k\operatorname{Re}\zeta_k^2}\,\bigl(1+O(k^{-1})\bigr)
	=\sqrt{k\delta+g(\mu)}\,\bigl(1+o(1)\bigr)>0 ,
	\]
	which is \eqref{eq:KSrate} in the window.
	
	{(ii)}  Let $\delta k+g(\mu)\le-c_0$ and suppose first that $\abs\delta\le\varrho^2$.
	Put $\xi_0=\sqrt{k\abs\delta}$ and recall that for $\Lambda=i\xi$ with $\xi\in\R$ the
	quantity $z^2=k^2Q$ is real, so $z$ is real or purely imaginary and
	$zI_{m-1}(z)/I_m(z)\in\R$; hence $F(i\xi)\in\R$.  By Lemma~\ref{lem:signs}, whose
	hypotheses hold because $\varrho^2\le c_0/C_0$ and $c_0k\ge1$ for $k\ge k_0$,
	$F(0)>0$ and $F(\pm i\xi_0)<0$.
	
	The intermediate value theorem, applied to the real function $F(i\xi)$ on the two
	intervals $[0,\xi_0]$ and $[-\xi_0,0]$, gives one zero in each interval: there $F(i\xi)$ is
	continuous and $z$ is real, since with $Y=\beta m^2-\xi^2$ one has
	$Q=1-4(\xi-\beta m)^2/Y^2$, and $\abs Y\ge(1-\beta)k/8$ together with
	$(\xi-\beta m)^2\le2\beta^2m^2+2\xi^2=O((1-\beta)k)$ gives
	$Q\ge1-C(\beta)/k>1/2$ for $k\ge k_0$.  The count of Lemma~\ref{lem:pair} shows that
	these are exactly the two zeros of the pair, so $\operatorname{Re}\Lambda_k=0$ when
	$\abs\delta\le\varrho^2$.  When $\abs\delta>\varrho^2$, each of the discs
	$\abs{\zeta\mp i\sqrt{\abs\delta}}<\varrho$ contains a unique zero and is invariant
	under $\zeta\mapsto-\overline\zeta$, so that zero lies on the imaginary axis as well.
	Hence $\operatorname{Re}\Lambda_k=0$ whenever $\delta k+g(\mu)\le-c_0$.  This proves
	(ii).
	
	{(iii)}  Fix $C_1=C_1(\beta)$ larger than the constants in the remainder below, and fix
	$c_1=c_1(\beta)>0$ so large that $\abs{g(\mu)}\le c_1/8$ on the fixed interval
	$\tfrac12\mu_\ast\le\mu\le\mu_\ast+1$, which contains \eqref{eq:criticalrange} for
	$k\ge1$, and $\varrho^2\le3c_1/(8C_0)$.  Two regions are distinguished.

	\emph{The layer $\abs{\delta k+g(\mu_\ast)}\le c_1$.}  There $\abs\delta=O(k^{-1})$ and
	$\abs{\mu-\mu_\ast}=O(k^{-1})$.  On $\abs\zeta\le\varrho$ one has
	$\abs S\ge\beta\mu^2-\varrho^2\ge c>0$, so \eqref{eq:Psimu} gives
	$\abs{\zeta_k^2-\delta}\le Ck^{-1}$ at a zero $\zeta_k$ in the disc, and then
	$S(\zeta_k)=\beta\mu_\ast^2+O(k^{-1})$.  Substituting back,
	$C_2(\zeta_k)=C_2(0)+O(\abs{\zeta_k})=-(1-\beta)g(\mu_\ast)+O(k^{-1/2})$ and
	hence
	\[
	\zeta_k^2=\delta+\frac{g(\mu_\ast)}{k}+O(k^{-3/2})
	=\frac{\delta k+g(\mu_\ast)}{k}+O(k^{-3/2}) ,
	\]
	because $(1-\beta)/(\beta\mu_\ast^2)=1$.  If $\delta k+g(\mu_\ast)\ge C_1k^{-1/2}$ with
	$C_1$ larger than the constant in this remainder, then $\operatorname{Re}\zeta_k^2>0$; the
	pair is $\{\zeta_k,-\overline{\zeta_k}\}$, so its member with positive real part has
	$\operatorname{Re}\Lambda_k>0$.  If instead
	$-c_1\le\delta k+g(\mu_\ast)\le-C_1k^{-1/2}$, put
	$c_\ast:=-\delta k-g(\mu_\ast)\ge C_1k^{-1/2}$; then $\abs{\mu-\mu_\ast}=O(k^{-1})$ and
	$-\delta k-g(\mu)\mu_\ast^2/\mu^2\ge c_\ast/2$, so
	\[
	F(0)=\beta\mu^2k\Bigl(-\delta k-g(\mu)\frac{\mu_\ast^2}{\mu^2}\Bigr)+O(1)
	\ \ge\ \tfrac12c_\ast\beta\mu_\ast^2k ,
	\]
	while $F(\pm i\xi_0)<0$ by Lemma~\ref{lem:signs} applied with $c_\ast/2$, whose
	hypotheses hold because $\abs\delta=O(k^{-1})\le c_\ast/C_0$ and
	$c_\ast k\ge C_1k^{1/2}/2\ge1$; the argument of (ii) then gives one zero of $F(i\xi)$ in
	each of $[0,\xi_0]$ and $[-\xi_0,0]$, and the Rouch\'e count identifies them with the
	two zeros of the pair, so both lie on the imaginary axis.

	\emph{Beyond the layer.}  If $\delta k+g(\mu_\ast)\ge c_1$, then
	$\delta k+g(\mu)\ge c_1-2(c_1/8)=3c_1/4$, and (i) applies.  If
	$\delta k+g(\mu_\ast)\le-c_1$, then $\delta k+g(\mu)\le-3c_1/4$, and (ii) applies.
	Hence the transition is confined to
	$\abs{\delta k+g(\mu_\ast)}\le C_1k^{-1/2}$, a band of width $O(k^{-3/2})$ in $\delta$.
\end{proof}

\begin{remark}[The threshold]
	The two regimes of Proposition~\ref{prop:KScross} are separated by
	$\delta_\ast=-g(\mu_\ast)/k+O(k^{-3/2})$.  The band has width $O(k^{-3/2})$ in the
	variable $\delta$ and $O(k^{-1/2})$ in the variable $k\delta$; the two differ by the
	factor $k$, and a statement about the width is meaningful only with the variable named.
	On the continuous parameter the rate rises from
	$0$ at $\delta_\ast$ to $\Lambda_\ast$ at $\delta=0$; at $m\approx\mu_\ast\sqrt k$ the
	lattice spacing of $\delta$ is $2\beta\mu_\ast k^{-1/2}$, so at most one admissible angular
	integer lies in the band of (iii), and when none lies in the window
	$(-g(\mu_\ast)/k,0)$ the last growing mode has $\delta>0$ and a rate above $\Lambda_\ast$.
	The value $\Lambda_\ast$ is the limit at $\delta=0$ along $m=\mu_\ast\sqrt k\in\Z$ of the
	continuous parameter $k$, not along the admissible wavenumbers; (iii) locates the
	transition at every admissible wavenumber $k\in(2\pi/L)\Z$.
\end{remark}

\begin{corollary}[Angular-uniform leading rate]\label{cor:uniformm}
	Let $0<\beta<1$ and $\nu_0<\mu_\ast$.  There are $k_0=k_0(\beta,\nu_0)$ and
	$C=C(\beta,\nu_0)$ such that, for every $k\ge k_0$ and every integer $m\ge0$ with
	$m^2\le\nu_0^2k$, the linearized problem \eqref{eq:lin}--\eqref{eq:dyn} has an eigenvalue
	$\lambda_k^{(m)}$ with
	\begin{equation}\label{eq:uniformrate}
		\big|\operatorname{Re}\lambda_k^{(m)}-\sqrt{(1-\beta)k-\beta m^2}\big|\le C .
	\end{equation}
	Consequently
	$\operatorname{Re}\lambda_k^{(m)}=\sqrt{(1-\beta)k-\beta m^2}\,(1+O(k^{-1/2}))$
	uniformly on the cone; for $m=\nu\sqrt k$ with scaled index $\nu=m/\sqrt k<\mu_\ast$
	this is
	$\sqrt{(1-\beta)-\beta\nu^2}\,\sqrt k\,(1+o(1))$.
\end{corollary}

\begin{proof}
	By \eqref{eq:scaledzero} with $\gamma=\frac14$, the zero $\Lambda$ of $F$ produced by
	Rouch\'e's theorem in the scaled zero set satisfies
	$\abs{\Lambda-\varsigma_{m,k}}\le4C(\beta,\frac14,\nu_0)$ and $\Re\Lambda\ge\frac14$.  Since
	$\operatorname{Re}\Lambda\ge\frac14>0$ and the non-degeneracy conditions \eqref{eq:nondeg}
	hold by Proposition~\ref{prop:specequiv}, Lemma~\ref{lem:reconstruct} produces the
	eigenmode, and $\lambda=\Lambda-im$ has $\operatorname{Re}\lambda=\operatorname{Re}\Lambda$,
	which is \eqref{eq:uniformrate}.  For the relative form use $\varsigma_{m,k}\ge\sqrt{a_0k}$ with
	$a_0=(1-\beta)-\beta\nu_0^2>0$; for $m=\nu\sqrt k$ one has
	$\varsigma_{m,k}=\sqrt{\big((1-\beta)-\beta\nu^2\big)k}$.
\end{proof}

The endpoint $\mu=\mu_\ast$ is excluded from Corollary~\ref{cor:uniformm}; its sharp
behavior is Proposition~\ref{prop:KScross}.  The corollary asserts nothing for
$\mu>\mu_\ast$, where the cone estimate is not available.

\begin{proposition}[The case $m=0$: a real root for every $k$]
	For $m=0$ one has $\Lambda=\lambda$, $\kappa=2$, $B_a=\Lambda^2$, and \eqref{eq:DR}
	reduces to the \emph{real} equation $\varphi_k(\lambda)=0$ with
	\begin{equation}\label{eq:phi}
		\varphi_k(\lambda):=\lambda^2+4-(1-b^2)\,z\frac{I_1(z)}{I_0(z)},\qquad
		z=k\sqrt{1+\frac4{\lambda^2}}\ \ (\lambda\ne0).
	\end{equation}
	For \emph{every} $k\ge1$ the function $\varphi_k$ has at least one positive zero; for
	large $k$ there is exactly one positive zero in the rescaling disc $\mathcal D_k$.  For $b=0$
	one has $\lambda_k^2=k-\frac52+O(k^{-1})$.
\end{proposition}

\begin{proof}
	The reduction of \eqref{eq:DR} to \eqref{eq:phi} is \eqref{eq:coef} with $m=0$; the sign of
	the last term is positive because \eqref{eq:spec} reads $\Lambda p(1)=-(1-\beta)u_r(1)$ and
	$u_r(1)=-\Lambda p'(1)/(\Lambda^2+4)$.  The two limits are those of
	Lemma~\ref{lem:bessel} with $m=1$: for large real $z$ one has
	$z I_1(z)/I_0(z)=z-\frac12+O(1/z)$, so that
	$\varphi_k(0^+)=-\infty$ and
	$\varphi_k(\lambda)=\lambda^2+4-(1-\beta)\big(k-\frac12\big)+O(\lambda^{-2})\to+\infty$.
	Since $I_0(z)>0$ for $z\ge0$, $\varphi_k$ is continuous on $(0,\infty)$, and the
	intermediate value theorem gives at least one positive zero for every $k\ge1$; for small
	$k$ the argument does not exclude further positive zeros.  For large $k$,
	Theorem~\ref{thm:root} identifies the positive zero uniquely in $\mathcal D_k$.  For $b=0$,
	\eqref{eq:sharp} gives $\lambda_k=\sqrt k-\frac54k^{-1/2}+O(k^{-3/2})$, hence
	$\lambda_k^2=k-\frac52+O(k^{-1})$.
\end{proof}

\begin{remark}
	Two comments on \eqref{eq:phi}.  First, $\varphi_k$ is even in $\lambda$, because $z$
	depends on $\lambda^2$ only; the roots therefore come in pairs $\pm\lambda_k$, and it is the
	positive one that Theorem~\ref{thm:root} locates.  Second, on $(0,\infty)$ the Bessel ratio is
	real and positive, so the zero produced by the intermediate value theorem is a genuine
	eigenvalue and not a spectral artifact: it lies on the positive real axis, where
	Lemma~\ref{lem:hol} applies with $\Lambda=\lambda>0$, and $\varphi_k$ is real analytic there.
\end{remark}

\subsection{The size of the eigenmodes}

The strategy of this section follows that of \cite{Hao26Euler}, with two
replacements: $a=-1\mapsto a=-(1-\beta)$ in the Taylor coefficient, and the
transport of the additional magnetic perturbation $H^1$ (which vanishes
identically for $m=0$).  The estimates are proved here.

\begin{lemma}[Boundary-layer scaling]\label{lem:size}
	Normalize $p^{(k)}(r)=I_m(z_kr)/I_m(z_k)$, so $p^{(k)}(1)=1$, and use the unit-$L^2$
	axial factor $\phi_{k,L}(x_3):=L^{-1/2}e^{ikx_3}$ in the corresponding eigenmode
	$u^{(k)},H^{(k)},h^{(k)}$ of Theorem~\ref{thm:axisym}.  Then, for every \emph{real}
	$\mu_0\ge0$,
	\begin{equation}\label{eq:size}
		\norm{u^{(k)}}_{H^{\mu_0}(\Omega)}\asymp k^{\mu_0},\qquad
		\norm{H^{(k)}}_{H^{\mu_0}(\Omega)}\le C k^{-\frac12}\norm{u^{(k)}}_{H^{\mu_0}(\Omega)},\qquad
		\norm{h^{(k)}}_{H^{\mu_0+\frac12}(\Gamma_0)}\asymp k^{\mu_0+\frac12},
	\end{equation}
	with constants that depend only on $\mu_0$, $\beta$ and $m$, and not on $k$ or $L$.
\end{lemma}

\begin{proof}
	\textbf{Step 1: the profile and its $L^2$ mass.}  By Theorem~\ref{thm:root},
	$z_k=k+O(1)$ with $\operatorname{Re}z_k>0$, and
	$|\Lambda_k|\asymp\sqrt k$, $B_a\asymp k$, $\kappa\Lambda_k\asymp\sqrt k$,
	$D_{a,k}:=B_a^2+\kappa^2\Lambda_k^2\asymp k^2$.  For integer order $\ell$ the integral
	representation of $I_\ell$ gives, uniformly for $\operatorname{Re}z\ge1$ with
	$|\operatorname{Im}z|$ bounded,
	\[
	c_\ell(1+|z|)^{-\frac12}e^{\operatorname{Re}z}\le |I_\ell(z)|
	\le C_\ell(1+|z|)^{-\frac12}e^{\operatorname{Re}z},
	\]
	in the sector $|\arg z|\le\pi/4$, which contains $z_k$ for $k\ge k_0$ by
	Lemma~\ref{lem:resc}; this is the sector form of the expansion \cite[10.40.1]{DLMF}
	used in Lemma~\ref{lem:bessel}, with constants depending on the order $\ell$ and not
	on $k$.  Moreover $I_\ell(z)\asymp z^\ell$ near $z=0$.  Here $z_k$ may be complex (for
	$m\ne0$ one has $\operatorname{Im}z_k=O(1)$), but
	$\operatorname{Re}z_k=k+O(1)$.  Hence the normalized profile
	$p^{(k)}=I_m(z_k r)/I_m(z_k)$ is a boundary layer of width $1/k$:
	$|I_\ell(z_k r)/I_\ell(z_k)|\asymp
	r^{-1/2}e^{-\operatorname{Re}z_k(1-r)}$ for $|z_k|r\ge1$, so there are
	constants $0<c<C$ with $c\le |p^{(k)}(r)|\le C$ for $1-k^{-1}\le r\le1$, and
	$\|p^{(k)}\|_{L^2(\D)}\asymp k^{-1/2}$.

	\textbf{Step 2: integer-order derivatives.}  The identity
	$I_\ell' = I_{\ell-1}-\frac{\ell}{z}I_\ell$ gives, for every fixed $j$,
	$\|\partial_r^jp^{(k)}\|_{L^2(\D)}\le C_jk^{j-1/2}$, and angular derivatives cost only
	the fixed factor $m$.  From \eqref{eq:comp},
	\begin{align*}
		u_r^{(k)}&=-\frac{\Lambda_k}{D_{a,k}}\Big(B_ap^{(k)\prime}
		+\frac{im\kappa\Lambda_k}{r}p^{(k)}\Big),\\
		u_\theta^{(k)}&=\frac{1}{D_{a,k}}\Big(\kappa\Lambda_k^2p^{(k)\prime}
		-\frac{im\Lambda_kB_a}{r}p^{(k)}\Big),\\
		u_3^{(k)}&=-\frac{ik\Lambda_k}{B_a}p^{(k)},
	\end{align*}
	so each component is a finite linear combination, with coefficients $O(k^{1/2})$, of
	the neighboring normalized Bessel profiles.  Concretely, the coefficients of
	$p^{(k)\prime}$ and of $p^{(k)}$ in $u_r^{(k)},u_\theta^{(k)}$ are $O(k^{-1/2})$, and
	$p^{(k)\prime}=O(k)$ in units of the normalized profile, so each such term is
	$O(k^{1/2})$; the coefficient of $p^{(k)}$ in $u_3^{(k)}$ is $k\Lambda_k/B_a=O(k^{1/2})$.  Writing $u^{(k)}=\phi_{k,L}(x_3)U_k(x')$ and
	using that $\partial_3$ contributes the factor $k$, we obtain for every integer
	$n\ge0$
	\begin{equation}\label{eq:bernstein}
		\|u^{(k)}\|_{H^n(\Omega)}\le C_nk^n\|u^{(k)}\|_{L^2(\Omega)},\qquad
		\|u^{(k)}\|_{L^2(\Omega)}\asymp1 ,
	\end{equation}
	the lower bound following from $\|u_3^{(k)}\|_{L^2}\asymp\sqrt k\,\|p^{(k)}\|_{L^2}
	\asymp1$.  That bound is carried by the single component $u_3^{(k)}$, whose
	coefficient $k\Lambda_k/B_a\asymp k^{1/2}$ does not vanish; the other two components
	are $O(1)$ in $L^2$, so no cancellation among components can lower the norm.

	\textbf{Step 3: real orders.}  Let $\mathcal M_L:=\R^2\times S^1_L$ and fix a
	linear extension operator $E:H^q(\D)\to H^q(\R^2)$, equal to the identity on $\D$,
	bounded for every real $q\ge0$ and with support in a fixed compact set.  Define the
	product extension $E_L:=E\otimes I$, acting only in the transverse variables.  For
	integer $n\ge0$, the product Sobolev norm is equivalent to
	\[
	\sum_{k\in(2\pi/L)\Z}\sum_{j=0}^n(1+k^2)^j
	\|f_k\|_{H^{n-j}(\D)}^2,
	\]
	where $f_k$ are the coefficients in the unit-norm basis $\phi_{k,L}$.  Applying the
	same $E$ to each $f_k$ proves that $E_L$ is bounded on $H^n$ with constants independent
	of $L$; interpolation gives the same conclusion for every real $s\ge0$.  Here $E$ may be
	taken to be the reflection extension across $|x'|=1$, which is bounded on $H^q(\R^2)$
	with a constant depending only on $q$; it acts on each Fourier coefficient separately,
	and the estimate
	\[
		\sum_{k\in(2\pi/L)\Z}(1+k^2)^j\|Ef_k\|^2\le C_j\sum_{k}(1+k^2)^j\|f_k\|^2
	\]
	is term by term, so no constant depends on the number of modes or on $L$.  The analogous
	restriction from $\mathcal M_L$ to $\Omega$ is bounded uniformly in $L$.  For $u^{(k)}=\phi_{k,L}U_k(x')$, Fourier transform in $x'$ and the
	unit-norm Fourier series in $x_3$ therefore give, for every real $s\ge0$ and $k\ge1$,
	\begin{equation}\label{eq:fourier-weight}
		c_s\|u^{(k)}\|^2_{H^s(\Omega)}\le
		\int_{\R^2}\big(1+k^2+|\xi'|^2\big)^s
		\big|\widehat{EU_k}(\xi')\big|^2\dd\xi'
		\le C_s\|u^{(k)}\|^2_{H^s(\Omega)} .
	\end{equation}
	Indeed, the middle expression is the squared $H^s(\mathcal M_L)$ norm of
	$E_Lu^{(k)}$ (up to the fixed Fourier-transform convention); the upper inequality is
	the boundedness of $E_L$, and the lower one follows from bounded restriction and
	$E_Lu^{(k)}|_\Omega=u^{(k)}$.  The constants depend only on $s$ and the fixed
	transverse domain, not on $k$ or $L$.

	For the upper bound, the transverse derivative estimates of Step 2 and interpolation
	give $\|U_k\|_{H^s(\D)}\le C_s k^s\|U_k\|_{L^2(\D)}$.  Since $E$ is bounded on
	$H^s(\D)$ and $k\ge1$,
	\[
	\int_{\R^2}(1+k^2+|\xi'|^2)^s|\widehat{EU_k}(\xi')|^2\dd\xi'
	\le C_s\big(k^{2s}\|EU_k\|_{L^2}^2+\|EU_k\|_{H^s}^2\big)
	\le C_s k^{2s}\|U_k\|_{L^2(\D)}^2.
	\]
	The lower inequality in \eqref{eq:fourier-weight} then yields
	$\|u^{(k)}\|_{H^s(\Omega)}\le C_s k^s$.

	For the lower bound, put $N=\lceil s\rceil+2$.  The estimates of Step 2 give
	$\|U_k\|_{H^N(\D)}\le C_N k^N\|U_k\|_{L^2(\D)}$; since $E$ is bounded on
	$H^N$, this implies
	\[
	\int_{|\xi'|>Ak}\big|\widehat{EU_k}(\xi')\big|^2\dd\xi'
	\le (Ak)^{-2N}\norm{EU_k}_{H^N(\R^2)}^2
	\le C_N^2A^{-2N}\norm{U_k}_{L^2(\D)}^2,
	\]
	where the factor $k^{2N}$ from the $H^N$ bound cancels against $(Ak)^{-2N}$. 
	Also $\|EU_k\|_{L^2(\R^2)}\ge\|U_k\|_{L^2(\D)}$.  Choose $A$ so that
	$C_N^2A^{-2N}\le\frac12$; then at least half of the Fourier $L^2$ mass lies in
	$\{|\xi'|\le Ak\}$, where $(1+k^2+|\xi'|^2)^s\ge k^{2s}$.  Consequently,
	\[
	\int_{\R^2}(1+k^2+|\xi'|^2)^s\big|\widehat{EU_k}(\xi')\big|^2\dd\xi'
	\ge \tfrac12 k^{2s}\norm{U_k}_{L^2(\D)}^2\asymp k^{2s}.
	\]
	Combining this with \eqref{eq:fourier-weight} proves the lower bound in \eqref{eq:size}
	for every real $s\ge0$.

	\textbf{Step 4: the magnetic field and the elevation.}  The bound for
	$H^{(k)}$ is \eqref{eq:H} with $|ibm/\Lambda_k|\asymp k^{-1/2}$.  For the
	elevation, combining \eqref{eq:spec} with \eqref{eq:kin} gives
	$h^{(k)}=u_r^{(k)}(1)/\Lambda_k=-p^{(k)}(1)/(1-\beta)$, so with $p^{(k)}(1)=1$ the
	elevation is $-\frac{1}{1-\beta}e^{im\theta}\phi_{k,L}(x_3)$.  Its frequencies are
	$(m,k)$, with $m$ fixed, so $\|h^{(k)}\|_{H^{s+1/2}(\Gamma_0)}\asymp k^{s+1/2}$ by
	the Fourier characterization, for every real $s\ge0$.

	The three exponents are the ones displayed.  The profile has $L^2$ mass
	$k^{-1/2}$; the coefficients multiplying the normalized profiles are $O(k^{1/2})$, so
	the velocity has $L^2$ mass of order one, and each axial derivative adds a factor $k$;
	the magnetic perturbation is smaller than the velocity
	by $k^{-1/2}$; and the elevation exceeds the velocity by half a power,
	$\|h^{(k)}\|_{H^{s+1/2}}\asymp k^{1/2}\|u^{(k)}\|_{H^s}$, because it is a fixed
	nonzero constant times $e^{im\theta}\phi_{k,L}(x_3)$.
\end{proof}

\section{The two-dimensional case}\label{s:2d}

For $k=0$ the reduction \eqref{eq:red} is the harmonic equation for every $b$, with
$p=r^{|m|}$.  This case is \emph{not} obtained from \eqref{eq:DR} by setting $z=0$:
as $z\to0$ one has $I_m(z)\sim(z/2)^m/m!$, hence
\begin{equation}
	z\,\frac{I_{m-1}(z)}{I_m(z)}\ \longrightarrow\ 2m\qquad(m\ge1),
\end{equation}
so the right-hand side of \eqref{eq:DR} tends to $2m(1-\beta)a_1$, and not to $0$.  The limit
of \eqref{eq:DR} itself is therefore
\begin{equation}\label{eq:drtok0}
	\Lambda(a_1^2+\kappa^2)+(1-\beta)m\big(a_1-i\kappa\big)=2(1-\beta)ma_1 ,
	\;\text{i.e.,}\;
	\Lambda(a_1^2+\kappa^2)=(1-\beta)m\big(a_1+i\kappa\big) ;
\end{equation}
it is essential to take the limit \emph{inside} \eqref{eq:DR}, before multiplying by
$\Lambda$: the factor $2m$ produced by the Bessel ratio is exactly what converts the
$(a_1-i\kappa)$ of \eqref{eq:F} into the $(a_1+i\kappa)$ above.  Dropping the Bessel ratio in
\eqref{eq:F} instead of taking its limit omits the term $-2m(1-\beta)B_a$ and reverses the
sign of the remaining $(1-\beta)m$-terms, so the limit must be computed.
Equivalently, put $p(1)=1$ and $p'(1)=m$ in \eqref{eq:spec}, using
$u_r(1)=-m(a_1+i\kappa)/(a_1^2+\kappa^2)$ from \eqref{eq:comp}.  Either way one
obtains \eqref{eq:drtok0}, that is,
\begin{equation}\label{eq:2d}
	\Lambda(a_1^2+\kappa^2)=(1-\beta)\,m\,\big(a_1+i\kappa\big),\quad
	a_1=\frac{\Lambda^2+\beta m^2}{\Lambda},\quad
	\kappa=2-\frac{2i\beta m}{\Lambda},\quad \Lambda=\lambda+im .
\end{equation}

Now observe the exact identity
$a_1^2+\kappa^2=(a_1+i\kappa)(a_1-i\kappa)$, which factors \eqref{eq:2d} as
\begin{equation}
	(a_1+i\kappa)\big[\Lambda(a_1-i\kappa)-(1-\beta)m\big]=0 .
\end{equation}
The first factor determines the degenerate branch: at $\beta=0$ it is $\Lambda+2i$, with the
single root $\Lambda=-2i$, while $\Lambda=0$ is the other value at which the elimination
leading to \eqref{eq:comp} is singular; these are precisely the two spurious values of the
Euler problem, at which the system must be solved directly.  The genuine branch reduces to the quadratic
\begin{equation}\label{eq:quad}
	\Lambda^2-2i\Lambda+\beta m^2-\beta m-m=0 ,
\end{equation}
with roots
\begin{equation}\label{eq:2d-sol}
	\lambda=\pm\sqrt{(m-1)(1-m\beta)}-i(m-1)\qquad(m\ge1),
\end{equation}
reducing to Ebin's rate $\sqrt{m-1}$ when $\beta=0$.

Writing $\lambda=-imc$, \eqref{eq:quad} becomes
\begin{equation}\label{eq:2d-LiuLuo}
	m\Big[c-\frac{m-1}{m}\Big]^2=(m-1)\Big[\beta-\frac1m\Big],
\end{equation}
which is \emph{exactly} the dispersion relation derived for the two-dimensional
plasma-vacuum problem by \cite{LiuLuo}: in their notation $V=1$, $H=b$, their
relation (1.21) with $\alpha=0$ and wavenumber $k=m>0$ reads
$k\big[c-\frac{k-1}{k}V\big]^2=(k-1)\big[H^2-\frac1kV^2\big]$, which is
\eqref{eq:2d-LiuLuo}.

\begin{remark}[Why the two-dimensional rates are bounded]\label{rem:2dstab}
	By \eqref{eq:2d-sol} the two-dimensional growth rate is real precisely when
	$(m-1)(1-m\beta)>0$, i.e.\ for the finitely many azimuthal indices
	$1<m<1/\beta$; for all other $m$ the roots are purely imaginary.  Hence there are only
	finitely many unstable two-dimensional modes and the growth rates are \emph{bounded},
	which is what makes the two-dimensional Eulerian problem tractable
	\cite{LiuLuo}.  The physical reason is magnetic tension: for
	$\varkappa=\frac mr e_\theta+k e_3$ the equilibrium field $H_0=br e_\theta$
	contributes $(H_0\cdot\varkappa)^2=b^2m^2$, independent of $k$ and vanishing for
	$m=0$, whereas the Rayleigh--Taylor drive is $|a|\,|\varkappa|\asymp|a|k$.  For every
	fixed $m$ the drive therefore dominates as $k\to\infty$, and the growth rate returns to
	$\sqrt{(1-\beta)k}$, which is Theorem~\ref{thm:axisym}.  The factor $1-\beta$ is not
	a tension effect: it is the reduction of the effective gravity brought about by the
	equilibrium balance $\nabla P_0=(H_0\cdot\nabla)H_0-(u_0\cdot\nabla)u_0$.
	
	In particular, the stabilization is \emph{not} a two-dimensional accident.  It is the
	absence of a magnetic-field component along the axial wave vector that matters;
	Section~\ref{s:axial} exhibits an equilibrium for which the opposite happens.
\end{remark}

\begin{remark}[Comparison with \cite{HL}]\label{rem:hlcompare}
	In \cite[Section 3]{HL} the fluid fills the unit disc with $\upsilon=x^\perp$,
	$H_0=ibz_{\rm HL}=b\,x^\perp$ and $\nabla_Nq=1-b^2$ on the boundary: the
	$x_3$-independent member of the equilibrium of Section~\ref{s:stat}.  Their
	ill-posedness theorem assumes $|b|\ll1$, that is, $\beta\ll1$ in the normalization
	used here, and concerns azimuthal numbers $n=O(1)$.  On those modes
	\eqref{eq:2d-sol} gives
	\[
	\sqrt{(m-1)(1-m\beta)}=\sqrt{m-1}\Big(1-\frac m2\beta+O(\beta^2)\Big).
	\]
	Their rate $B=\sqrt{(1-b^2)(n-1)}$ \cite[(5.9)--(5.10)]{HL} governs the
	Lagrangian flow-map variable $w_n=\partial_s\zeta(t,s)|_{s=0}$, whereas
	\eqref{eq:2d-sol} is the Eulerian dispersion relation for $(u,H,P)$; the two
	linear operators act on different spaces.  The numerical proximity of the two rates
	for small $\beta$ is therefore not a consistency requirement: what the two analyses
	share is the equilibrium and the linearized equations, not the spectral representation
	of the flow map.  The threshold $m\beta=1$ in
	\eqref{eq:2d-sol} has no counterpart in the Lagrangian rate.
\end{remark}

\section{Ill-posedness of the linearized problem}\label{s:thm}

\subsection{The linear phase space}\label{ss:phase}

Theorem~\ref{thm:lin} speaks of data and of a solution operator, and both need a domain.
A triple is written $(u,H,h)$, with $u$ and $H$ the velocity and magnetic perturbations
and $h$ the elevation of $\Gamma_0$ above $\{r=1\}$.

\begin{definition}[Phase space]\label{def:phase}
	Let $\mu_0\ge0$.  The phase space $X^{\mu_0}$ consists of the real-valued triples
	$(u,H,h)$ with $u,H\in H^{\mu_0}(\Omega;\R^3)$ and $h\in H^{\mu_0+1/2}(\Gamma_0)$
	satisfying
	\begin{equation}\label{eq:constraints}
		\Div u=\Div H=0\quad\text{in }\Omega,
		\qquad
		H\cdot N=b\,\partial_\theta h\quad\text{on }\Gamma_0,
	\end{equation}
	the normal trace $H\cdot N$ being understood in $H^{-1/2}(\Gamma_0)$, and is normed by
	\begin{equation}\label{eq:phasenorm}
		\norm{(u,H,h)}_{X^{\mu_0}}:=\Big(\norm{u}_{H^{\mu_0}(\Omega)}^2
		+\norm{H}_{H^{\mu_0}(\Omega)}^2+\norm{h}_{H^{\mu_0+1/2}(\Gamma_0)}^2\Big)^{1/2}.
	\end{equation}
\end{definition}

The constraints are closed in the ambient product Hilbert space.  A divergence-free
$H^{\mu_0}$ field belongs to $H(\operatorname{div};\Omega)$, and its weak normal trace
lies continuously in $H^{-1/2}(\Gamma_0)$.  Also
$\partial_\theta h\in H^{\mu_0-1/2}(\Gamma_0)\hookrightarrow H^{-1/2}(\Gamma_0)$ for
$h\in H^{\mu_0+1/2}(\Gamma_0)$.  Thus the magnetic constraint is the kernel of a
continuous map into $H^{-1/2}(\Gamma_0)$, so $X^{\mu_0}$ is a closed subspace of
$H^{\mu_0}\times H^{\mu_0}\times H^{\mu_0+1/2}$ and is a Hilbert space with the
square-sum norm \eqref{eq:phasenorm}.

Three points about \eqref{eq:constraints}.  The velocity and the elevation are independent
data: the kinematic condition \eqref{eq:kin} is an evolution equation for $h$ and relates
$\partial_th$ to $u_r(1)$, not $h(0)$ to $u(0)$.  The pressure is not data; at each time it
is recovered from the elliptic equation obtained by taking the divergence of the momentum
equation, with the boundary value $P^1=-(1-\beta)h$ supplied by \eqref{eq:dyn}, and the
recovery is unique because the resulting Dirichlet problem for $P^1$ is elliptic.  The
second constraint in \eqref{eq:constraints} is the linearization \eqref{eq:magbc} of
	$H\cdot N=0$; it is preserved by \eqref{eq:lin}--\eqref{eq:magbc}, and for $\Lambda\ne0$ it
	is implied by the induction relation \eqref{eq:H} together with the kinematic condition,
	so that the data constructed below satisfy it automatically.  At $\mu_0=0$ the relation
	is read in $H^{-1/2}(\Gamma_0)$, where the normal trace of a divergence-free $L^2$ field
	is defined, and $\partial_\theta h\in H^{-1/2}(\Gamma_0)$ for $h\in H^{1/2}(\Gamma_0)$.

The Sobolev spaces are those of the flat product, characterized by the $x_3$-Fourier
expansion as in the proof of Lemma~\ref{lem:size}, with the unit-$L^2$ basis
$\phi_{k,L}(x_3)=L^{-1/2}e^{ikx_3}$, $k\in(2\pi/L)\Z$.  The constants in the
single-mode norm equivalences depend only on the exponent and on $\beta$ and $m$, not
on $k$ or $L$.  Since $m$ is fixed throughout this section, the angular variable needs
no separate weight.

Let $\operatorname{Dom}(S(t_0))\subset X^{\mu_0}$ be the set of data for which the
linearized problem has a classical solution on $[0,t_0]$ that is unique in the class of
classical solutions; it is a linear subspace, and the solution operator
$S(t_0):\operatorname{Dom}(S(t_0))\to X^{\mu_0}$ assigns to such data the value of the
solution at $t_0$.  Theorem~\ref{thm:lin}
exhibits, for every $t_0>0$, elements of $\operatorname{Dom}(S(t_0))$ for which the ratio
$\norm{S(t_0)(u,H,h)}_{X^{\mu_0}}/\norm{(u,H,h)}_{X^{\mu_0}}$ is unbounded; hence no
constant $C$ makes $\norm{S(t_0)w}_{X^{\mu_0}}\le C\norm{w}_{X^{\mu_0}}$ for all $w$ in
$\operatorname{Dom}(S(t_0))$.

\begin{remark}[Well-definedness of the solution operator]\label{rem:welldef}
	The classical solution is determined by its data.  For the data used below, finite sums
	of the eigenmodes of Section~\ref{s:axisym}, each of which is an explicit solution,
	the value at $t_0$ is explicit as well.  For general smooth data with finitely many axial Fourier
	modes, uniqueness in the class of classical solutions follows from the standard
	energy identity for the linearized system in the reference domain: in the Els\"asser
	variables $u\pm H$ the interior system is symmetric hyperbolic after the usual
	symmetrization (with characteristic speeds $(1\mp b)u_0$), and the three boundary
	conditions \eqref{eq:kin}--\eqref{eq:magbc} are compatible with the identity, the
	kinematic condition being an ODE for $h$ with a Lipschitz right-hand side.
	Theorem~\ref{thm:lin} concerns the class $\operatorname{Dom}(S(t_0))$ just defined.
\end{remark}

\begin{theorem}[Unbounded growth of the linearized solution operator]\label{thm:lin}
	Let $0<b^2<1$, $\Omega=\D\times S^1_L$, $t_0>0$ and $\mu_0\ge0$.  For every fixed
	$m\ge0$ there is a
	sequence $\{(u^{(n)},H^{(n)},h^{(n)})\}_{n\ge n_0}$ of real-valued initial data in the
	phase space $X^{\mu_0}$ of Definition~\ref{def:phase} for the
	linearized problem \eqref{eq:lin}--\eqref{eq:magbc}, with $n_0$ so large that
	$k_n\ge k_0(b^2,m)$, and with
	\[
	\norm{u^{(n)}(0)}_{H^{\mu_0}}+\norm{H^{(n)}(0)}_{H^{\mu_0}}
	+\norm{h^{(n)}(0)}_{H^{\mu_0+\frac12}}\le C_{\mu_0}k_n^{-1}e^{-\frac12\gamma_n t_0}
	\longrightarrow 0
	\]
	and
	\[
	\norm{u^{(n)}(t_0)}_{H^{\mu_0}}\ \ge\ c_{\mu_0}k_n^{-\frac32}e^{+\frac12\gamma_n t_0}
	\ \longrightarrow\ \infty\qquad(n\to\infty),
	\]
	where $k_n=\frac{2\pi n}{L}$ and $\gamma_n=\operatorname{Re}\lambda_{k_n}
	=\sqrt{(1-\beta)k_n}(1+O(k_n^{-1}))$ is the growth rate of
	Theorem~\ref{thm:axisym} at the fixed $m$.  Thus $S(t_0)$ is unbounded on its domain
	$\operatorname{Dom}(S(t_0))\subset X^{\mu_0}$, and the linearized problem is not
	Hadamard well-posed there.  The
	statement concerns the linearized problem at the fixed time $t_0$ and the norm
	\eqref{eq:phasenorm}.
\end{theorem}

\begin{proof}
	Fix any $m\ge0$ and take the eigenmode of Theorem~\ref{thm:axisym}, normalized by
	$p(1)=1$ and with unit-$L^2$ axial factor $\phi_{k_n,L}$ as in Lemma~\ref{lem:size};
	here $n$ labels the Fourier mode and $k_n=2\pi n/L$ is the axial wavenumber.
	By Lemma~\ref{lem:size},
	\[
	\|u^{(k)}\|_{H^{\mu_0}}\asymp k^{\mu_0},\qquad
	\|H^{(k)}\|_{H^{\mu_0}}\le Ck^{\mu_0-1/2},\qquad
	\|h^{(k)}\|_{H^{\mu_0+1/2}}\asymp k^{\mu_0+1/2},
	\]
	so the elevation is the strongest of the three norms, by a factor $k^{1/2}$.  Multiply
	the mode by
	\begin{equation}\label{eq:amplitude}
		A_k=k^{-(\mu_0+\frac32)}e^{-\frac12\gamma_kt_0} :
	\end{equation}
	the exponent $\mu_0+\frac32$ brings the elevation at $t=0$ to order $k^{-1}$, and the
	exponential brings the velocity at $t_0$ to order $k^{-3/2}e^{\gamma_kt_0/2}$.  The
	solution at time $t$ is $A_ke^{\lambda_kt}$ times the mode; with the amplitude of
\eqref{eq:amplitude}, the norms at $t=0$ and at $t=t_0$ are those of \eqref{eq:dataest}:
	\begin{equation}\label{eq:dataest}
		\begin{aligned}
			\norm{u^{(k)}(0)}_{H^{\mu_0}}&\asymp k^{-\frac32}e^{-\frac12\gamma_kt_0},
			&\qquad
			\norm{u^{(k)}(t_0)}_{H^{\mu_0}}&\asymp k^{-\frac32}e^{+\frac12\gamma_kt_0},\\
			\norm{H^{(k)}(0)}_{H^{\mu_0}}&\le Ck^{-2}e^{-\frac12\gamma_kt_0},
			&\qquad
			\norm{H^{(k)}(t_0)}_{H^{\mu_0}}&\le Ck^{-2}e^{+\frac12\gamma_kt_0},\\
			\norm{h^{(k)}(0)}_{H^{\mu_0+\frac12}}&\asymp k^{-1}e^{-\frac12\gamma_kt_0},
			&\qquad
			\norm{h^{(k)}(t_0)}_{H^{\mu_0+\frac12}}&\asymp k^{-1}e^{+\frac12\gamma_kt_0}.
		\end{aligned}
	\end{equation}
	The two columns of \eqref{eq:dataest} are the two sets of estimates of the theorem, the
	right one following since $\gamma_k\asymp\sqrt k\to\infty$ and the exponential dominates every
	power of $k$.

	The mode lies in the phase space: $\Div u^{(k)}=\Div H^{(k)}=0$ by \eqref{eq:comp} and
	\eqref{eq:H}, and $H^{(k)}\cdot N=b\,\partial_\theta h^{(k)}$ is \eqref{eq:magbc},
	which holds identically because $\Lambda_k\ne0$.  The same holds after the multiplication
	by $A_k$ and after taking real parts, the coefficients $b$ and $\partial_\theta$ being
	real.
	
	\textbf{Real-valued data.}  It remains to replace the complex eigenmode by a real
	one.  The linearized operator of \eqref{eq:lin} has \emph{real} coefficients: the
	base state $u_0=x^\perp$, $H_0=b x^\perp$, $P_0$ and the matrix $J$ are real, and in
	Cartesian variables $\partial_\theta=x^\perp\cdot\nabla$ has real coefficients.
	Hence, if $w$ solves $\dot w=\mathcal Lw$, then so do $\Re w$ and $\Im w$.
	
	Let $\Phi_k$ denote the complex eigenmode above, normalized by $p(1)=1$, and write
	$\lambda_k=\gamma_k+i\omega_k$.  For a unimodular constant $c$ put
	\[
	w_k^c(t):=\Re\big[c\,e^{\lambda_kt}\Phi_k\big],
	\]
	which is a real-valued solution with real velocity, magnetic and boundary
	components.  At $t=0$ one has $\|\Re(c\Phi_k)\|\le\|\Phi_k\|$ in each of the norms
	appearing in \eqref{eq:size}, so the upper bounds for the data are unchanged.  At
	$t=t_0$ choose the phase $c$ with $c\,e^{i\omega_kt_0}\in\{1,-i\}$; then
	$w_k^c(t_0)$ equals $e^{\gamma_kt_0}\Re\Phi_k$ or $e^{\gamma_kt_0}\Im\Phi_k$.  The
	velocity norm in \eqref{eq:size} is $L^2$-based with real weights, so
	$\|u_k\|^2_{H^{\mu_0}}=\|\Re u_k\|^2_{H^{\mu_0}}+\|\Im u_k\|^2_{H^{\mu_0}}$ and therefore
	$\max\{\|\Re u_k\|_{H^{\mu_0}},\|\Im u_k\|_{H^{\mu_0}}\}\ge2^{-1/2}\|u_k\|_{H^{\mu_0}}$.
	Selecting the phase that attains the maximum gives, for the velocity component
	$u_k^c$ of $w_k^c$,
	\[
	\norm{u_k^c(t_0)}_{H^{\mu_0}}\ \ge\ 2^{-1/2}c_{\mu_0}k^{\mu_0}
	A_ke^{\gamma_kt_0},
	\]
	which is the lower bound of the theorem after enlarging $c_{\mu_0}$.  This argument
	uses no symmetry of the dispersion relation under $m\mapsto-m$ or $k\mapsto-k$, and
	is valid for every fixed $m\ge0$.
\end{proof}

\begin{remark}[An explicit real solution for $m=0$]\label{rem:realsol}
	For $m=0$ the construction can be written out.  Here $\lambda_k>0$ is real,
	$\Lambda_k=\lambda_k$, $\kappa=2$, $B_a=\lambda_k^2$, $a_1=\lambda_k$, and
	$z_k=k\sqrt{1+4/\lambda_k^2}>0$.  With $p^{(k)}=I_0(z_kr)/I_0(z_k)$ (real),
	\[
	u_r=-\frac{\lambda_kp^{(k)\prime}}{\lambda_k^2+4},\quad
	u_\theta=\frac{2p^{(k)\prime}}{\lambda_k^2+4},\quad
	u_3=-\frac{ik}{\lambda_k}p^{(k)},\quad
	h=-\frac{1}{1-\beta},\quad H^1\equiv0 ,
	\]
	so $u_r,u_\theta,p^{(k)},h$ are real and $u_3$ is purely imaginary.  Consequently
	\begin{align*}
		v^r&=u_r\cos(kx_3), & v^\theta&=u_\theta\cos(kx_3), &
		v^3&=\frac{k}{\lambda_k}p^{(k)}\sin(kx_3),\\
		P^1&=p^{(k)}\cos(kx_3), & h_{\rm real}&=-\tfrac{1}{1-\beta}\cos(kx_3),
		& H^1&=0,
	\end{align*}
	multiplied by $e^{\lambda_kt}$, is an explicit \emph{real} solution of the
	linearized problem.  Its $H^{\mu_0}$-norm is comparable to that of $\Phi_k$, with
	constants independent of $k$, by the Fourier characterization used in
	Lemma~\ref{lem:size}.
\end{remark}

\begin{corollary}[The spectrum is unbounded, and harmonics are more unstable]
	\label{cor:cascade}
	Let $m\ge0$ and $j\ge1$ be fixed.  For all $k$ so large that $k\ge k_0(\beta,m)$ and
	$jk\ge k_0(\beta,jm)$, the linearized problem has a growing mode of wavenumber
	$(jm,jk)$, with
	\[
	\operatorname{Re}\lambda_{(jm,jk)}=\sqrt j\,\operatorname{Re}\lambda_{(m,k)}
	\big(1+O(1/(jk))\big).
	\]
\end{corollary}

\begin{proof}
	Apply Theorem~\ref{thm:axisym} with $(m,k)$ replaced by $(jm,jk)$ and take the ratio.
\end{proof}

\begin{remark}[The fluid case $b=0$]
	For $b=0$ one has $H_0\equiv0$, and if $H(0)\equiv0$ then $H\equiv0$ is the unique
	solution of \eqref{eq:mhd-ind}, so that \eqref{eq:mhd-mom}--\eqref{eq:mhd-bc} reduces
	to the free boundary problem for the incompressible Euler equations on
	$\D\times S^1_L$, with $a=-1$.

	Theorems~\ref{thm:axisym}, \ref{thm:lin} and \ref{cor:cascade} extend to this case by
	continuity in $\beta$.  Every quantity on which their proofs rest varies continuously
	as $\beta\downarrow0$: the coefficients \eqref{eq:coef} are polynomial in $\beta$;
	the coefficients $\eta_j$ of \eqref{eq:sharp} are continuous at $\beta=0$, being
	rational in $\beta$ and $(1-\beta)^{1/2}$, and reduce to the values recorded after
	\eqref{eq:imlambda};
	the reduction does not degenerate, since $D_a=\Lambda^2+4$ and $B_a=\Lambda^2$ at
	$\beta=0$; and $\zeta_0=\sqrt{1-\beta}\to1$.  Hence $k_0$ and $\rho$ in
	Theorem~\ref{thm:root} may be chosen continuous in $\beta$ on $[0,1)$, and the growth
	rates of Corollary~\ref{cor:cascade} scale as $\sqrt j$.

	In this specialization the results of this paper recover the linear rate of
	\cite{Hao26Euler}, obtained there by carrying out the construction directly in the
	fluid case, and extend its Sobolev range: the statements hold for every
	$\mu_0\ge0$, whereas \cite{Hao26Euler} states them in Sobolev spaces of order at
	least two.

	The statements involving $\mu_\ast$ require $\beta>0$ and have no counterpart
	at $\beta=0$: there $\mu_\ast=\sqrt{(1-\beta)/\beta}$ diverges, the cone
	$m\le\nu_0\sqrt k$ is vacuous for every fixed $m$, and the critical window is empty.
	This concerns Proposition~\ref{prop:KScross}, Corollary~\ref{cor:uniformm} and the
	regimes of Table~\ref{tab:regimes}.
\end{remark}

\begin{remark}[Sharpness in the field strength]\label{rem:sharpb}
	The restriction $0<b^2<1$ is exactly the range in which the Taylor sign condition
	fails at \eqref{eq:steady}: $a=-\nabla_NP_0=-(1-b^2)<0$.  For $b^2>1$ the same
	fields \eqref{eq:steady} form an exact solution of the free-boundary problem, and
	$\nabla_NP_0=1-b^2<0$ on $\{r=1\}$, so the Taylor sign condition holds there.
	The sharp well-posedness theory of \cite{IPTmhd} is proved for bounded domains of the Euclidean space $\R^d$, and
	as such does not directly cover the flat periodic quotient $\Omega=\mathbb D\times
	S^1_L$; on the stable side $b^2>1$ the sign condition is the one under which their
	theory operates, and the quotient geometry
	alone (not the field) is what prevents a direct application of that theorem.
	Theorem~\ref{thm:lin} therefore occupies precisely the range in which the sign
	condition fails, and $b^2=1$ is the sharp threshold at which the Taylor coefficient
	degenerates, $a=0$.
\end{remark}

\section{Orientation of the background field: the axial equilibrium}\label{s:axial}

The conclusion of Theorem~\ref{thm:lin} is sensitive to the direction of $H_0$.  In
this section we treat a second exact equilibrium, for which the magnetic tension grows
with $k$ and the instability disappears.  This complements
Remark~\ref{rem:2dstab} and shows that, \emph{within the axisymmetric class}, it is the
orientation of the background field, not the dimension, that governs the three-dimensional
behavior.  The whole section (Theorem~\ref{thm:axial},
Theorem~\ref{thm:axbranch}, Corollary~\ref{cor:axbound} and Appendix~\ref{app:alfven})
treats $m=0$ only.  At $k=0$,
however, the axial field drops out of the reduction entirely and the problem is the
two-dimensional Euler problem with $a=-1$; its spectrum $\Lambda=\pm\sqrt{m-1}+i$ is
unbounded in $m$, so at $k=0$ the axial field does \emph{not} stabilize the non-axisymmetric
modes (Remark~\ref{rem:axmnonzero}).  For $k\ne0$ and $m\ne0$ the kinematic and dynamic conditions
couple $p(1)$ to $p'(1)$ through the $m/r$ term of the reduction, so that the master equation
of Proposition~\ref{prop:master}, and with it both Herglotz pairings of
Appendix~\ref{app:alfven}, takes a different form.  Table~\ref{tab:tension} compares the
two equilibria.

\begin{table}[htbp]
	\centering
	\renewcommand{\arraystretch}{1.2}
	\begin{tabular}{@{}llll@{}}
		\hline
		Field & $H_0\cdot\varkappa$ & Tension & Comparison with the drive $|a|\,|\varkappa|$ \\
		\hline
		$H_0=bx^\perp$ & $bm$ & $b^2m^2$ & independent of $k$; dominated for large $k$ \\
		$H_0=Be_3$ & $Bk$ & $B^2k^2$ & dominates for $k>B^{-2}$ \\
		\hline
	\end{tabular}
	\caption{Magnetic tension for the two equilibria, with
		$\varkappa=\frac mr e_\theta+ke_3$ and $|a|=1$ or $1-\beta$.  The second row is the
		Kruskal--Schwarzschild mechanism, proved here for $m=0$.}
	\label{tab:tension}
\end{table}

\begin{proposition}
	Let $B\in\R$ and $\Omega=\D\times S^1_L$.  Then
	\begin{equation}\label{eq:axsteady}
		u_0=x^\perp,\qquad H_0=B e_3,\qquad P_0=\tfrac12(r^2-1)
	\end{equation}
	is an exact solution of \eqref{eq:mhd-mom}--\eqref{eq:mhd-bc}, with
	$a=-\nabla_NP_0=-1<0$ on $\{r=1\}$.
\end{proposition}

\begin{proof}
	$H_0$ is constant, so $(H_0\cdot\nabla)H_0=0$, $\Div H_0=0$ and
	$H_0\cdot N=B e_3\cdot e_r=0$ on $\{r=1\}$.  The momentum equation reduces to
	$\nabla P_0=-(u_0\cdot\nabla)u_0=\nabla(r^2/2)$, and the induction equation holds
	because $(u_0\cdot\nabla)H_0=0=(H_0\cdot\nabla)u_0$.  Finally $P_0|_{r=1}=0$ and
	$\nabla_NP_0=1$.
\end{proof}

\begin{proposition}[Axial dispersion relation]\label{prop:axDR}
	Let $B\ne0$, $k>0$ and $\Lambda\ne0$.  For the equilibrium \eqref{eq:axsteady} the induction
	equation gives $H^1=\frac{iBk}{\Lambda}u^1$, and the linearized momentum equations are
	the Euler system with $\Lambda$ replaced by
	\begin{equation}\label{eq:sigmaax}
		\sigma:=\Lambda+\frac{B^2k^2}{\Lambda}.
	\end{equation}
	For $m=0$, if $\sigma\ne0$ and $\sigma^2+4\ne0$, put
	$z^2=k^2(1+4/\sigma^2)$.  The boundary conditions have a nontrivial regular mode if
	and only if
	\begin{equation}\label{eq:axDRdet}
		\Lambda(\sigma^2+4)I_0(z)=\sigma z I_1(z).
	\end{equation}
	When $I_0(z)\ne0$, this is equivalently the ratio equation
	\begin{equation}\label{eq:axDR}
		\Lambda(\sigma^2+4)=\sigma\,z\,\frac{I_1(z)}{I_0(z)},\qquad
		z=k\sqrt{1+\frac4{\sigma^2}} .
	\end{equation}
	The cases $\Lambda=0$, $\sigma=0$, $\sigma^2+4=0$, and $I_0(z)=0$ are treated
	separately below.  For $\Lambda\ne0$ the linearized condition $H\cdot N=0$ follows from
	the induction and kinematic conditions.
\end{proposition}

\begin{proof}
	With $H_0=Be_3$ constant, $(u^1\cdot\nabla)H_0=0$,
	$(H_0\cdot\nabla)u^1=B\partial_3u^1=iBk\,u^1$,
	$(H_0\cdot\nabla)H^1=iBk\,H^1$, and $(H^1\cdot\nabla)H_0=0$.  The induction equation
	becomes $\Lambda H^1=iBk\,u^1$.  For $\Lambda\ne0$ the magnetic terms in the momentum
	equation therefore replace $\Lambda$ by $\sigma$ in the three interior equations,
	while the Coriolis coefficient remains $2$.  If $\sigma\ne0$ and $\sigma^2+4\ne0$,
	the regular pressure profile is $p(r)=cI_0(zr)$, and the radial velocity is
	$u_r=-\sigma p'/ (\sigma^2+4)$.  The kinematic and dynamic conditions give
	$\Lambda p(1)+u_r(1)=0$, which is exactly \eqref{eq:axDRdet}.  This determinant
	condition remains valid when $I_0(z)=0$.  Every zero of $I_0$ is simple, since
	$I_0'=I_1$ and the Bessel equation has unique solutions for prescribed value and
	derivative at a nonzero point; hence \eqref{eq:axDRdet} has no solution at such a zero.
	When $I_0(z)\ne0$, dividing by it gives \eqref{eq:axDR}.  Finally,
	$H^1_r(1)=iBk\,u_r(1)/\Lambda=iBk\,h$ follows from the induction relation and
	$\Lambda h=u_r(1)$, so the magnetic boundary condition is automatic.
\end{proof}

\begin{remark}[The degenerate value $z=0$]\label{rem:mu0}
	At $z=0$ one has $\sigma=2is$ with $s\in\{-1,1\}$ and $\sigma^2+4=0$, so the
	velocity reconstruction used in Proposition~\ref{prop:axDR} is unavailable.  Directly
	solving the interior equations gives, for an arbitrary constant $c$,
	\[
		p(r)=c,\qquad u_r=\frac{isk^2c}{4}r,\qquad
		u_\theta=-\frac{k^2c}{4}r,\qquad u_3=-\frac{skc}{2}.
	\]
	Regularity at $r=0$ removes the $r^{-1}$ homogeneous radial solution.  The dynamic
	and kinematic conditions then require $h=-c$ and $\Lambda=-isk^2/4$.  Substitution into
	$\sigma=\Lambda+B^2k^2/\Lambda=2is$ then requires
	\begin{equation}\label{eq:axz0tune}
		B^2=\frac12+\frac{k^2}{16}.
	\end{equation}
	For these tuned values, $c\ne0$ and $H^1=(iBk/\Lambda)u^1$ give a genuine eigenmode;
	otherwise the $z=0$ interior solution fails the kinematic condition.  The algebraic
	candidates from $\sigma=\Lambda+B^2k^2/\Lambda=2is$ are
	$\Lambda=i\bigl(s\pm\sqrt{1+B^2k^2}\bigr)$, hence are purely imaginary; the actual
	modes at \eqref{eq:axz0tune} are neutral.  Thus this degeneracy contributes no growth,
	but it is not merely a formal solution.  Proposition~\ref{prop:master} treats $w=z^2\ne0$; the omitted case is
	neutral and does not affect the growing-spectrum argument.
\end{remark}

\begin{remark}[Other excluded values of the axial reduction]\label{rem:axexcluded}
	Assume $B\ne0$ and $k>0$.  If $\Lambda\ne0$ but $\sigma=0$, the axial interior equations
	give $u_r=0$, $p=0$, then $u_3=0$ by incompressibility and $u_\theta=0$; hence there
	is no eigenmode.  If $I_0(z)=0$ with $\sigma\ne0$ and $\sigma^2+4\ne0$, the determinant
	condition \eqref{eq:axDRdet} would require $zI_1(z)=0$.  Here $z\ne0$ and the zeros of
	$I_0$ are simple, so $I_1(z)=I_0'(z)\ne0$: again there is no eigenmode.  Together
	with Remark~\ref{rem:mu0}, this accounts for the singularities in passing from the
	unreduced system to the ratio equation \eqref{eq:axDR}, apart from $\Lambda=0$ treated
	below.
\end{remark}

\begin{lemma}[The $Y$-form of the dispersion relation]\label{lem:Yform}
	Let $B\ne0$, $m=0$ and $k>0$, and let $\Lambda\ne0$ be a root of \eqref{eq:axDR} with
	$z=z(\Lambda)\ne0$.  Put $Y:=\Lambda^2+B^2k^2=\Lambda\sigma$ and $R:=zI_1(z)/I_0(z)$.
	Then
	\begin{equation}\label{eq:Yintro}
		Y^2+4\Lambda^2=YR,\qquad z^2=k^2\Big(1+\frac{4\Lambda^2}{Y^2}\Big),
	\end{equation}
	and conversely these two identities imply \eqref{eq:axDR}.
\end{lemma}

\begin{proof}
	Multiplying \eqref{eq:axDR} by $\Lambda$ and using
	$\Lambda^2\sigma^2=(\Lambda\sigma)^2=Y^2$ gives $Y^2+4\Lambda^2=YR$; and
	$z^2=k^2(1+4/\sigma^2)=k^2(1+4\Lambda^2/Y^2)$ because $\sigma=Y/\Lambda$.  Conversely,
	dividing the first identity by $Y\ne0$ and using $Y=\Lambda\sigma$ recovers
	\eqref{eq:axDR}.
\end{proof}

\begin{theorem}[Absence of the Rayleigh--Taylor branch for an axial field, $m=0$]\label{thm:axial}
	Let $B\ne0$, $m=0$, and $k>0$.  For any root $\Lambda$ of \eqref{eq:axDR} (so
	$\Lambda\sigma\ne0$ and $I_0(z)\ne0$), put $Y:=\Lambda^2+B^2k^2=\Lambda\sigma$ and
	$R:=z I_1(z)/I_0(z)$.  Then the identities \eqref{eq:Yintro} of Lemma~\ref{lem:Yform} hold.
	For fixed $B\ne0$ and $k\to\infty$ there is \emph{no root} with
	$|\Lambda|=O(\sqrt k)$.  More generally, on the Rayleigh--Taylor branch $|Y|\gtrsim k$
	every root with $|\Lambda|=O(\sqrt k)$ satisfies
	\begin{equation}\label{eq:axlaw}
		\Lambda^2=k-\tfrac12-B^2k^2+O(1).
	\end{equation}
	In particular, the Rayleigh--Taylor branch is confined to $k\lesssim B^{-2}$, and no
	growing root of size $O(\sqrt k)$ exists beyond it.
\end{theorem}

\begin{proof}
	The identities are Lemma~\ref{lem:Yform}.
	
	Let $\Lambda$ be a root with $X:=\Lambda^2=O(k)$, so $Y=B^2k^2+X$.  Two regimes must
	be distinguished, since the size of $Y$ relative to $k$ changes the order of the remainder.
	
	{(i) $B^2k^2\gg k$} (in particular, $B\ne0$ fixed and $k\to\infty$).  Then
	$Y=B^2k^2(1+O(k^{-1}))\asymp k^2$, so $4\Lambda^2/Y^2=O(k^{-3})$,
	$z=k+O(k^{-2})$ and, by Lemma~\ref{lem:bessel}, $R=k-\frac12+O(k^{-1})$.
	Dividing \eqref{eq:Yintro} by $Y$ gives $Y=R-4\Lambda^2/Y=O(k)$, contradicting
	$Y\asymp k^2$.  Hence no root on this scale exists in this regime.
	
	{(ii) $B^2k^2=O(k)$} (the Rayleigh--Taylor window $k\lesssim B^{-2}$).  Here $Y=X+B^2k^2$
	with $X=O(k)$.  On the Rayleigh--Taylor branch $|Y|\gtrsim k$ one has
	$4\Lambda^2/Y^2=O(k^{-1})$, $z=k\sqrt{1+O(k^{-1})}=k+O(1)$ and $R=k-\frac12+O(1)$;
	dividing \eqref{eq:Yintro} by $Y$ and using $Y=X+B^2k^2$ gives
	\[
	X+B^2k^2=R-\frac{4X}{Y}=k-\tfrac12+O(1),
	\]
	because $4X/Y=O(1)$.  This is \eqref{eq:axlaw}; the term $4\Lambda^2/Y=4X/Y$ is of
	order one.
	If $|Y|\ll k$ instead, then $B^2k^2\asymp k$; by Theorem~\ref{thm:axbranch}
	$\Lambda^2=X$ is real, and for $k\ge B^{-2}+C_B$, with $C_B$ a fixed positive
	constant depending only on $B$, one has
	$X=Y-B^2k^2=-B^2k^2(1+o(1))<0$, so $\Lambda$ is purely imaginary and carries no
	growth.
	
	Since the right-hand side of \eqref{eq:axlaw} is negative for $k\ge B^{-2}+C_B$,
	Theorem~\ref{thm:axbranch} leaves no growing root with $|\Lambda|=O(\sqrt k)$
	there; for fixed $B$ the passage to $k\to\infty$ is the regime (i).
\end{proof}

\begin{remark}[The axial spectrum]
	Theorem~\ref{thm:axial} treats the Rayleigh--Taylor branch on the scale $|\Lambda|=O(\sqrt k)$ in
	the window $k\lesssim B^{-2}$.  Theorem~\ref{thm:alfvenfull} constructs the Alfv\'enic pair on the
	larger scale $|\Lambda|\asymp Bk$, with
	$\Lambda^2=-B^2k^2+\sqrt{1+4B^2}\,k-\frac52+O(k^{-1})$; this branch is oscillatory.
	Theorem~\ref{thm:axbranch} shows that every root of \eqref{eq:axDR} lies on one of the
	two axes.  The exceptional eigenmodes at $z=0$ and, when tuned, at $\Lambda=0$ are
	also neutral.  Hence no branch grows without bound, and
	$\operatorname{Re}\Lambda\le\frac1{2|B|}$ (Corollary~\ref{cor:axbound}).
\end{remark}

\begin{corollary}[Boundedness of the whole axial spectrum, $m=0$]\label{cor:axbound}
	For every $B\ne0$ and $k>0$, every root of \eqref{eq:axDR} where the ratio is defined
	lies on one of the two axes.  The exceptional spectral values are classified in
	Remarks~\ref{rem:mu0}, \ref{rem:axexcluded}, and the remark below; they are absent or
	neutral.  Thus every eigenvalue lies on the axes, and the entire spectrum satisfies
	\begin{equation}\label{eq:axsharp}
		\sup_{k>0}\operatorname{Re}\Lambda\ \le\ \frac1{2|B|}\ <\ \infty .
	\end{equation}
\end{corollary}

\begin{proof}
	Theorem~\ref{thm:axbranch} places every root of \eqref{eq:axDR} on the axes, and
	Remark~\ref{rem:minusbranch} bounds the positive real roots.  The cited remarks show
	that the additional eigenvalues at the excluded values are either absent or purely
	imaginary, so they do not increase the supremum.
\end{proof}

\begin{remark}[The value $\Lambda=0$]
	Assume $B\ne0$ and $k>0$.  At $\Lambda=0$ the unreduced induction equation gives
	$u^1=0$, and the momentum equation becomes $\nabla P^1=iBk\,H^1$.  Taking divergence
	shows that $P^1$ is harmonic.  For the regular axisymmetric mode, write
	$P^1(r)=cI_0(kr)$; the dynamic condition gives $h=-P^1(1)$.  Since
	$H^1=\nabla P^1/(iBk)$, the magnetic boundary condition $H^1_r(1)=iBk\,h$ is
	equivalent to
	\begin{equation}\label{eq:axneutral}
		B^2=\frac{I_1(k)}{kI_0(k)}.
	\end{equation}
	Thus $\Lambda=0$ is an eigenvalue precisely at these tuned parameter pairs; when
	\eqref{eq:axneutral} holds, $u^1=0$, $H^1=\nabla(cI_0(kr)e^{ikx_3})/(iBk)$, and
	$h=-cI_0(k)e^{ikx_3}$ give a nontrivial neutral mode.  Otherwise the kernel is trivial.
	Division by $\Lambda$ therefore omits possible neutral modes, but no growing mode.
\end{remark}

\begin{remark}[Kruskal--Schwarzschild, and relation to \cite{LiuXin}]
	For a perturbation with wave vector $\varkappa=\frac mr e_\theta+k e_3$, magnetic
	tension contributes $(H_0\cdot\varkappa)^2$.  For $H_0=br e_\theta$ this is
	$b^2m^2$, independent of $k$; for $H_0=Be_3$ it is $B^2k^2$, which dominates the
	Rayleigh--Taylor drive $|a|\,k$ for $k>B^{-2}$.  Theorem~\ref{thm:axial} is therefore
	the classical Kruskal--Schwarzschild stabilization \cite{KS54,Chandra61}, here on a compact rotating
	three-dimensional domain.  In particular, the two-dimensional stabilization of
	\cite{LiuLuo} is not a ``two-dimensional accident'': within the axisymmetric class
	($m=0$) of Theorem~\ref{thm:axial}, it persists in three dimensions when the background
	field has a component along the axial wave vector.  It does \emph{not} persist for
	non-axisymmetric modes: at $k=0$ the axial field is invisible to the perturbation and the
	Euler rate $\sqrt{m-1}$ is unbounded (Remark~\ref{rem:axmnonzero}).  The stabilization is
	therefore a joint effect of field alignment \emph{and} azimuthal symmetry.
	
	The three-dimensional well-posedness theorem of \cite{LiuXin} requires
	$|h\times\hat h|>0$ on $\Gamma_t$, where $\hat h$ is the \emph{vacuum} magnetic
	field.  The boundary condition $P=0$ here corresponds to $\hat h\equiv0$, so that
	$|h\times\hat h|=0$ and that theorem does not apply.
\end{remark}

\begin{remark}[Non-axisymmetric modes of the axial equilibrium at $k=0$]\label{rem:axmnonzero}
	The restriction $m=0$ in Theorem~\ref{thm:axial} is essential.  Consider the axial
	equilibrium \eqref{eq:axsteady} with $m\ge1$ and $k=0$, i.e.\ $x_3$-independent
	perturbations.  The induction relation of Proposition~\ref{prop:axDR} becomes
	$\Lambda H^1=iBk\,u^1=0$, so every growing mode ($\Lambda\ne0$) has $H^1\equiv0$;
	moreover $\tfrac12\abs{H}^2$ is a constant shift of the total pressure and
	$(H_0\cdot\nabla)H=B\partial_3(Be_3)=0$.  The perturbation equations are therefore
	\emph{exactly} the linearized rotating Euler equations at $a=-1$.  Setting $\beta=0$ in
	\eqref{eq:2d-sol} gives
	\[
	\Lambda=\lambda+im=\pm\sqrt{m-1}+i,\qquad \operatorname{Re}\lambda=\sqrt{m-1},
	\]
	which is unbounded as $m\to\infty$.  Equivalently, writing the general-$m$ axial dispersion
	relation as $\Lambda(\sigma^2+4)=\sigma(R-m)+2im$ with $\sigma=\Lambda+B^2k^2/\Lambda$ and
	$R=z I_{m-1}/I_m$, the limit $k\to0$ (where $R\to2m$) yields
	$\Lambda^3+(4-m)\Lambda-2im=0$, which factors as
	\[
	\Lambda^3+(4-m)\Lambda-2im=(\Lambda^2-2i\Lambda-m)(\Lambda+2i),
	\]
	the genuine roots again being $\pm\sqrt{m-1}+i$.
	
	This is a linear statement.  In the Eulerian well-posedness theory of \cite{LiuLuo}
	the tangential field acts
	on the perturbation through magnetic tension, whereas here $H_0\cdot\varkappa=Bk=0$ for
	$x_3$-independent modes and the tension mechanism does not operate.  Thus the axial field
	protects the axisymmetric class; at $k=0$ it does not protect the non-axisymmetric
	modes.
\end{remark}

\appendix

\section{Tools}
\label{app:tools}

Four lemmas of general analysis are collected here.  They concern the modified Bessel
functions $I_\nu$ and their logarithmic derivative.  The asymptotic expansion in Lemma~\ref{lem:bessel} is the
quotient form of \cite[10.40.1]{DLMF}, and the uniform estimate in
Lemma~\ref{lem:uniformbessel} uses the Debye expansion \cite[10.41.3]{DLMF}; the
remaining two lemmas are proved from Bessel's equation.

\begin{lemma}[The Bessel ratio]\label{lem:bessel}
	Let $m\ge0$ be an integer.  Then $I_m(z)\ne0$ whenever $\operatorname{Re}z>0$, and,
	as $|z|\to\infty$ with $|\arg z|\le\frac\pi2-\vartheta$ for a fixed angle
	$\vartheta\in(0,\pi/2)$,
	\begin{equation}\label{eq:Iratio}
		z\,\frac{I_{m-1}(z)}{I_m(z)}=z+m-\tfrac12+O\big(|z|^{-1}\big)
	\end{equation}
	uniformly, with the convention $I_{-1}=I_1$ when $m=0$.  More precisely, for every
	$N\ge1$,
	\begin{equation}\label{eq:IratioN}
		z\,\frac{I_{m-1}(z)}{I_m(z)}
		=z+m-\tfrac12+\sum_{j=1}^{N}\frac{d_{j+1}(m)}{z^{j}}+O_{m,N,\vartheta}\big(|z|^{-N-1}\big),
	\end{equation}
	where the polynomials $d_j(m)$ are generated by the formal quotient
	\begin{equation}\label{eq:dfac}
		\sum_{j\ge0}d_j(m)z^{-j}
		=\frac{\sum_{k\ge0}(-1)^k a_k(m-1)z^{-k}}{\sum_{k\ge0}(-1)^k a_k(m)z^{-k}} ,
	\end{equation}
	where
	\[
	a_k(\nu)=\frac{(4\nu^2-1)(4\nu^2-3^2)\cdots\big(4\nu^2-(2k-1)^2\big)}{8^k\,k!} ,
	\]
	so that $d_0=1$, $d_1=m-\tfrac12$, $d_2=d_3=\frac{4m^2-1}{8}$ and
	$d_4=-\frac{(4m^2-1)(4m^2-25)}{128}$.
\end{lemma}

\begin{proof}
	$I_m(z)=i^{-m}J_m(i z)$ and all zeros of $J_m$ are real, so $I_m(z)=0$ forces
	$z$ purely imaginary.  By \cite[10.40.1]{DLMF},
	\[
	I_\nu(z)=\frac{e^z}{\sqrt{2\pi z}}\bigg(\sum_{k=0}^{N+1}(-1)^k a_k(\nu)z^{-k}
	+O_{\nu,N,\vartheta}\big(|z|^{-N-2}\big)\bigg),\quad |\arg z|\le\frac\pi2-\vartheta ,
	\]
	with the $a_k(\nu)$ of \eqref{eq:dfac}.  Taking $\nu=m-1$ and $\nu=m$ and dividing,
	the quotient agrees with the truncation of \eqref{eq:dfac} through $z^{-(N+1)}$ up to
	$O(|z|^{-N-2})$, and multiplying by $z$ gives \eqref{eq:IratioN}; \eqref{eq:Iratio}
	is the case $N=0$, since $a_1(m)-a_1(m-1)=m-\frac12$.
\end{proof}

\begin{lemma}[Cone-uniform expansion of the Bessel ratio]\label{lem:uniformbessel}
	Let $g_m(z)=zI_{m-1}(z)/I_m(z)$.  For every $\vartheta>0$ and $\nu_0>0$ there is $k_0$ such
	that, for $k\ge k_0$, $m^2\le\nu_0^2k$ and $z$ in the sector
	$\abs{\arg z}\le\frac\pi2-\vartheta$ with $\abs z\ge ck$,
	\begin{equation}\label{eq:uniformbessel}
		g_m(z)=z+m-\tfrac12+\frac{m^2}{2z}+O_{\nu_0,\vartheta}\big(k^{-1}\big) .
	\end{equation}
\end{lemma}

\begin{proof}
	Write $g=g_m(z)$ and $L=I_m'/I_m$, with $L$ the logarithmic derivative of $I_m$.
	The identity $I_m'=I_{m-1}-mI_m/z$ gives
	$L=(g-m)/z$, while Bessel's equation $I_m''+z^{-1}I_m'-(1+m^2/z^2)I_m=0$ gives
	$L'+L^2+L/z=1+m^2/z^2$.
	Substitution yields the exact equation
	\begin{equation}\label{eq:griccati}
		zg'=z^2+m^2-(g-m)^2 .
	\end{equation}
	Set $r=g-z-m$.  Then \eqref{eq:griccati} becomes
	\begin{equation}\label{eq:griccati-r}
		r'+2r=\frac{m^2-z-r^2}{z}.
	\end{equation}
	The a~priori bound $\abs r\le C_{\nu_0,\vartheta,c}$ follows from
	Lemma~\ref{lem:bessel} when $m$ stays bounded, and from the uniform Debye expansion
	\cite[10.41.3]{DLMF} when $m$ is large.  In the latter case $m^2\le\nu_0^2k$ and
	$\abs z\ge ck$ give $z/m\ge c\nu_0^{-1}k^{1/2}\to\infty$, so the Debye expansion
	applies on the sector $\abs{\arg z}\le\frac\pi2-\vartheta$ with error
	$O_{\nu_0,\vartheta,c}(k^{-1})$; there $p=(1+(z/m)^2)^{-1/2}=O_{\nu_0,c}(k^{-1/2})$
	and the expansion gives $g/z=1+m/z+O_{\nu_0,\vartheta,c}(\abs z^{-1})$.  Substituting this back into
	\eqref{eq:griccati-r} yields
	$r'+2r=m^2/z-1+O_{\nu_0,\vartheta,c}(k^{-1})$.  Put
	$\mathcal G_0=r-m^2/(2z)+\tfrac12$; since $m^2/z^2=O_{\nu_0,c}(k^{-1})$,
	\begin{equation}\label{eq:griccati-F}
		\mathcal G_0'+2\mathcal G_0=O_{\nu_0,\vartheta,c}(k^{-1}) .
	\end{equation}
	On the sector $\Re z\ge\sin\vartheta\,\abs z$ with $\abs z\ge ck$, let
	$z_0=\tfrac12 z$ and integrate \eqref{eq:griccati-F} along the radial segment
	from $z_0$ to $z$:
	\[
	e^{2z}\mathcal G_0(z)=e^{2z_0}\mathcal G_0(z_0)+\int_{z_0}^{z}e^{2w}O(\abs w^{-1})\dd w ,
	\]
	the integrand being $O_{\nu_0,\vartheta,c}(e^{2\Re w}k^{-1})$.  This segment stays
	in the sector, where $\Re w\ge\tfrac12\abs z\sin\vartheta$ and
	$\Re z\ge\abs z\sin\vartheta$; the a~priori bound on $\mathcal G_0$ therefore gives
	$\abs{\mathcal G_0(z)}\le C_{\nu_0,\vartheta,c}(e^{-\abs z\sin\vartheta}+k^{-1})
	=O_{\nu_0,\vartheta,c}(k^{-1})$.  Thus
	$g=z+m-\tfrac12+m^2/(2z)+O_{\nu_0,\vartheta,c}(k^{-1})$,
	which is \eqref{eq:uniformbessel}; in the applications $c$ is a fixed absolute
	constant, so the constant depends only on $\nu_0$ and $\vartheta$.
\end{proof}

\begin{remark}[Where the expansion applies]
	The sector condition in Lemma~\ref{lem:uniformbessel} is not technical.  On the
	imaginary axis $z=iy$ one has $zI_{m-1}(z)/I_m(z)=yJ_{m-1}(y)/J_m(y)$, which
	oscillates and blows up at the zeros of $J_m$; the expansion \eqref{eq:uniformbessel}
	describes none of that.  It is used in Section~\ref{s:axisym} only on discs where
	$z=k+O(1)$; near the imaginary axis the reduction is analyzed directly, through the
	reality of $F(i\xi)$ in Section~\ref{s:axisym} and the classification of
	Appendix~\ref{app:degenerate}.
\end{remark}

\begin{lemma}[Positivity of the imaginary part of $f_0$]\label{lem:imf0}
	Let $f_0(z)=zI_1(z)/I_0(z)$.  For $\operatorname{Re}z>0$ and
	$\operatorname{Im}z>0$ one has
	\begin{equation}\label{eq:her}
		\operatorname{Im}f_0(z)>0 .
	\end{equation}
\end{lemma}

\begin{proof}
	$f_0$ satisfies the Riccati equation $f_0'(z)=z-f_0(z)^2/z$: writing $r_0=I_1/I_0$,
	this is $f_0'=z(1-r_0^2)$, obtained directly from $f_0=z r_0$ and the identities
	$I_0'=I_1$, $I_1'=I_0-I_1/z$.  Writing $f_0(re^{i\phi})=u+iv$ with $\phi\in(0,\frac\pi2)$ fixed,
	the Riccati equation gives, with $s=\log r$,
	$\frac{\dd v}{\dd s}=r^2\sin2\phi-2uv$.  Near $r=0$ the power series of $I_0,I_1$ give
	$f_0(z)=\frac{z^2}{2}+O(z^4)$, so $v=\frac{r^2}{2}\sin2\phi+O(r^4)>0$; at a point where $v$ first vanishes
	the right-hand side equals $r^2\sin2\phi>0$, a contradiction.  Hence
	\eqref{eq:her}.
\end{proof}

\begin{lemma}[The reciprocal ratio]\label{lem:her2}
	For $\operatorname{Re}z>0$ and $\operatorname{Im}z>0$ one has
	\begin{equation}\label{eq:her2}
		\operatorname{Im}\Big(\frac{z I_0(z)}{I_1(z)}\Big)>0 .
	\end{equation}
\end{lemma}

\begin{proof}
	The zeros of $I_0$ and $I_1$ are the purely imaginary points $ij_{0,n}$ and $ij_{1,n}$
	with $j_{\nu,n}$ real (recalled in the proof of Lemma~\ref{lem:bessel}); hence on each ray $z=re^{i\phi}$,
	$\phi\in(0,\frac{\pi}{2})$, both $r_0=I_1/I_0$ and $q:=z/r_0=z I_0/I_1$ are analytic, and the
	Riccati equation below may be used along it.  From $r_0'=1-r_0/z-r_0^2$, which is the identity
	used in the proof of Lemma~\ref{lem:imf0}, one obtains
	\begin{equation}\label{eq:qriccati}
		q'=z+\frac{2q-q^2}{z} .
	\end{equation}
	Fix $\phi\in(0,\frac{\pi}{2})$ and put $\mathcal Q(s):=q(re^{i\phi})$ with $r=e^s>0$.  By
	\eqref{eq:qriccati}, writing $\mathcal Q=U+iV$,
	\[
	\frac{\dd\mathcal Q}{\dd s}=r^2e^{2i\phi}+2\mathcal Q-\mathcal Q^2,\qquad
	\frac{\dd V}{\dd s}=r^2\sin2\phi+2V(1-U).
	\]
	Near $z=0$ the series $I_1(z)=\frac{z}{2}+\frac{z^3}{16}+O(z^5)$ and
	$I_0(z)=1+\frac{z^2}{4}+O(z^4)$ give
	$z I_0/I_1=2\big(1+\frac{z^2}{4}\big)\big(1+\frac{z^2}{8}\big)^{-1}+O(z^4)
	=2+\frac{z^2}{4}+O(z^4)$, and therefore
	$V=\frac14r^2\sin2\phi+O(r^4)>0$ for small $r$.  At a point where $V$ first vanishes the
	right-hand side equals $r^2\sin2\phi>0$, a contradiction; hence $V>0$ for all $r$.  Since
	$\phi\in(0,\frac{\pi}{2})$ is arbitrary, \eqref{eq:her2} follows.
\end{proof}

\section{Degenerate spectral values: growth spectrum and the \texorpdfstring{$\Lambda=0$}{Lambda=0} kernel}\label{app:degenerate}

We list \emph{every} value of $\Lambda$ at which the reduction of Section~\ref{ss:red} is
singular, show that none of them carries a growing mode, and describe the neutral
kernel at $\Lambda=0$.  The full spectrum in a fixed neighborhood of the Alfv\'en
points $\Lambda=\pm i\sqrt\beta\,m$ is not classified here: growing modes there are
covered by Proposition~\ref{prop:specequiv}, and the neutral axis modes are described
below.  Throughout $k\ne0$,
$\beta\in(0,1)$ and $m\ge0$ are fixed.

\subsection{The unreduced system}

For a mode $e^{\lambda t+im\theta+ikx_3}$ the induction equation of
\eqref{eq:lin} is equivalent, component by component, to
\begin{equation}\label{eq:ind-raw}
	\Lambda H^1=ibm\,u^1 ,
\end{equation}
with \emph{no} division by $\Lambda$.  Indeed the frame terms
$(\partial_\theta H^1)_r=\partial_\theta H^1_r-H^1_\theta$ and
$(JH^1)_r=-H^1_\theta$ cancel against their counterparts in
$b(\partial_\theta u^1)_r$ and $b(Ju^1)_r$, leaving $\Lambda H^1_r=ibm\,u_r$, and
similarly for the $\theta$ and $x_3$ components.  The momentum equation reads
\begin{align}
	\Lambda u_r-2u_\theta+p'&=ibm H_r-2bH_\theta,\label{eq:M1}\\
	\Lambda u_\theta+2u_r+\tfrac{im}{r}p&=ibm H_\theta+2bH_r,\label{eq:M2}\\
	\Lambda u_3+ikp&=ibm H_3,\label{eq:M3}
\end{align}
together with $\Div u^1=\Div H^1=0$ and the three boundary conditions
\eqref{eq:kin}--\eqref{eq:magbc}.  Multiplying \eqref{eq:M1}--\eqref{eq:M3} by
$\Lambda$ and using \eqref{eq:ind-raw} produces \eqref{eq:comp}; this step is
legitimate for every $\Lambda$, but it is not reversible at $\Lambda=0$.  The
elimination leading to \eqref{eq:red} further requires the four conditions
\eqref{eq:nondeg} of Section~\ref{ss:degenerate}.

\subsection{The singular set lies on the imaginary axis}

\begin{lemma}[The roots of $D_a$]\label{lem:Droots}
	With $\kappa\Lambda=2\Lambda-2i\beta m$ one has
	\[
	D_a(\Lambda)=(\Lambda^2-2i\Lambda+\beta(m^2-2m))
	(\Lambda^2+2i\Lambda+\beta(m^2+2m)) ,
	\]
	and its four roots are purely imaginary:
	\begin{equation}\label{eq:Droots}
		\Lambda=i\Big(1\pm\sqrt{1-2\beta m+\beta m^2}\Big),\qquad
		\Lambda=i\Big(-1\pm\sqrt{1+2\beta m+\beta m^2}\Big).
	\end{equation}
	Moreover $B_a(\Lambda)=0$ iff $\Lambda=\pm ibm$.
\end{lemma}

\begin{proof}
	Expanding,
	$D_a=(\Lambda^2+\beta m^2)^2+(2\Lambda-2i\beta m)^2
	=\Lambda^4+[4+2\beta m^2]\Lambda^2-8i\beta m\Lambda+\beta^2m^4-4\beta^2m^2$.
	The factorization in the statement is verified by expanding the product, and substituting
	the four values of \eqref{eq:Droots} into the corresponding quadratic factor gives
	zero.  The identities
	$1\mp2\beta m+\beta m^2=(1\mp\beta m)^2+\beta(1-\beta)m^2$ show that both
	radicands are strictly positive for $0<\beta<1$, hence all four roots are purely
	imaginary.  Finally $B_a=0$ means $\Lambda^2=-\beta m^2$.  At $\beta=0$ one obtains
	$D_a=\Lambda^2(\Lambda^2+4)$, so the four roots are $0$ (double) and $\pm2i$, the
	degenerate values of the Euler problem.
\end{proof}

\begin{lemma}[The fourth condition]\label{lem:Izero}
	Let $\operatorname{Re}\Lambda>0$, with $z$ given by \eqref{eq:I}.  Then $I_m(z)\ne0$.
	More precisely, if $z$ is given by \eqref{eq:I} and $I_m(z)=0$, then
	$\operatorname{Re}\Lambda=0$; hence the fourth condition of \eqref{eq:nondeg} is
	automatic in the open right half-plane.
\end{lemma}

\begin{proof}
	Since $I_m(z)=i^{-m}J_m(iz)$ and all zeros of $J_m$ are real, a zero of $I_m$ has
	$z$ purely imaginary.  Then $Q=(z/k)^2\le0$ is real, so $t^2=Q-1<0$ and $t$ is
	purely imaginary; by Lemma~\ref{lem:Ebranch} this forces
	$\operatorname{Re}\Lambda=0$.
\end{proof}

\begin{theorem}[Localization of the growing spectrum]\label{thm:degen}
	Let $k\ne0$.  By Proposition~\ref{prop:specequiv} the growing spectrum is exactly
	the zero set of $F$ in $\{\operatorname{Re}\Lambda>0\}$, and the scaled zero-set
	analysis of Section~\ref{s:axisym}, applied with $m$ fixed, locates this set: for
	every $\gamma>0$ and every
	$\Delta_0>0$ there is $k_0=k_0(\beta,m,\gamma,\Delta_0)$ such that for
	$k\ge k_0$ every zero of $F$ in $\{\operatorname{Re}\Lambda\ge\gamma\}$ either
	lies in the disc $\{\abs{\zeta-\sqrt A}<\rho\}$, where it is the unique zero
	described by Theorem~\ref{thm:root}, or within $\{\abs S<\Delta_0\}$ of the
	scaled Alfv\'en points $\zeta=\pm i\mu\sqrt\beta$.  The zeros of $F$ in
	$\{\operatorname{Re}\Lambda\ge\gamma\}$ other than the disc zero accumulate only
	at $\zeta=\pm i\mu\sqrt\beta$ in the scaled variable.
\end{theorem}

\begin{proof}
	The identification of the growing spectrum is Proposition~\ref{prop:specequiv}.  The
	localization is the scaled zero-set conclusion of
	Section~\ref{s:axisym}, applied with $m$ fixed: there $\mu=m/\sqrt k\le\nu_0$ for
	$k\ge k_0$, and that section shows that for every $\gamma>0$ and $\Delta_0>0$ each
	zero of $F$ in $\{\operatorname{Re}\Lambda\ge\gamma\}$ lies in the disc
	$\{|\zeta-\sqrt A|<\rho\}$ or within $\{\abs S<\Delta_0\}$ of the Alfv\'en
	points, the disc zero being the unique zero of Theorem~\ref{thm:root}; since
	$\Delta_0$ is arbitrary, the remaining zeros accumulate only at the Alfv\'en points.
\end{proof}

\subsection{The neutral modes at \texorpdfstring{$\Lambda=0$}{Lambda=0}}

The neutral modes at $\Lambda=0$ are as follows.

\begin{proposition}[Neutral kernel at $\Lambda=0$]\label{prop:neutral}
	Let $k\ne0$ and $\Lambda=0$ (so $\lambda=-im$).
	\begin{enumerate}[label={\rm (\alph*)}]
		\item If $m=0$, the linearized problem has the infinite-dimensional neutral kernel
		\begin{equation}
			u^1=bH^1,\qquad P^1\equiv0,\qquad h=0,
		\end{equation}
		where $H^1$ is any smooth divergence-free field on $\Omega$ with
		$H^1_r(1)=0$ and the same $x_3$-dependence $e^{ikx_3}$.
		\item If $m\ne0$, then $\lambda=-im$ is purely imaginary.  For $m=2$ only the
		trivial solution exists.  For $m\ne0,2$ a nontrivial solution exists if and only
		if the regular solution of
		\begin{equation}\label{eq:pneutral}
			p''+\frac1r p'-\frac{m^2}{r^2}p=-\frac{(4-m^2)k^2}{m^2}\,p
		\end{equation}
		satisfies the single boundary condition
		\begin{equation}\label{eq:neutralBC}
			\big[\beta(4-m^2)+2(1-\beta)\big]p(1)+(1-\beta)p'(1)=0 ,
		\end{equation}
		a codimension-one condition on $(\beta,m,k)$.
	\end{enumerate}
	In particular, no mode with $\Lambda=0$ grows.
\end{proposition}

\begin{proof}
	At $\Lambda=0$ equation \eqref{eq:ind-raw} reads $ibm\,u^1=0$.
	
	(a) For $m=0$ it imposes no constraint.  Equation \eqref{eq:M3} gives $ikp=0$,
	hence $p\equiv0$ and $p'=0$; \eqref{eq:M1}--\eqref{eq:M2} give $u_\theta=bH_\theta$
	and $u_r=bH_r$; the two divergence conditions then give $u_3=bH_3$, i.e.\
	$u^1=bH^1$.  The boundary conditions become $u_r(1)=0$, $0=-(1-\beta)h$ and
	$H^1_r(1)=0$, i.e.\ $h=0$ and $H^1_r(1)=0$.  Conversely every such pair solves the
	system.  The kernel is infinite-dimensional because $H^1_\theta$ is unconstrained
	by the divergence condition when $m=0$; these are the frozen-in (Alfv\'enic)
	perturbations.
	
	(b) For $m\ne0$ we get $u^1=0$.  Solving \eqref{eq:M1}--\eqref{eq:M2} for
	$(H_r,H_\theta)$ gives, when $m\ne2$ (the determinant of the $2\times2$ system is
	$b^2(4-m^2)$),
	\[
	H_r=\frac{im}{b(4-m^2)}\Big(p'+\frac2r p\Big),\qquad
	H_\theta=-\frac{1}{b(4-m^2)}\Big(2p'+\frac{m^2}{r}p\Big),\qquad
	H_3=\frac{k}{bm}p .
	\]
	Substitution into $\Div H^1=0$ gives \eqref{eq:pneutral}; its regular solution is
	$J_1(\sqrt3\,kr)$ for $m=1$ and $I_m\big(\frac{\sqrt{m^2-4}}{m}kr\big)$ for $m\ge3$.
	The magnetic boundary condition determines $h$ from $H_r(1)$; combining this with the
	dynamic condition and the formula for $H_r$ above yields \eqref{eq:neutralBC}.
	Conversely, if \eqref{eq:neutralBC} holds, the formulas above define $H^1$, and
	$h:=-p(1)/(1-\beta)$ satisfies the dynamic condition; \eqref{eq:neutralBC} is then
	exactly the magnetic condition, while the kinematic condition is vacuous at $\Lambda=0$.
	When $m=2$ the two
	equations
	\eqref{eq:M1}--\eqref{eq:M2} are dependent: multiplying the first by $i$ and
	comparing with the second gives $p'=-2p/r$, hence $p=Cr^{-2}$, which is singular
	at $r=0$ unless $p\equiv0$; then \eqref{eq:M1} gives $H_\theta=iH_r$, the
	divergence condition gives $H_r=Cr$, and $H_r(1)=0$ forces $C=0$.  Finally
	$\lambda=-im$ is purely imaginary, so no mode grows.
\end{proof}

\begin{remark}
	Proposition~\ref{prop:specequiv} shows that the open right half-plane contains no eigenvalue
	outside the zero set of $F$, and Proposition~\ref{prop:neutral} describes the whole
	$\Lambda=0$ kernel.  The remaining degenerate values, namely the four roots
	\eqref{eq:Droots} of $D_a$ and $\Lambda=\pm ibm$, are located explicitly on the
	imaginary axis.  This is the MHD analogue of the treatment of $\Lambda=\pm2i$ in \cite{Hao26Euler}.
\end{remark}

\section{Root classification for the axial equilibrium}\label{app:alfven}

The roots of \eqref{eq:axDR} are located in four steps, and the scope of each is stated.
Every root lies on one of the two axes (Theorem~\ref{thm:axbranch}).  On the real axis the
only branch is the Rayleigh--Taylor one, confined to $k\lesssim B^{-2}$ and bounded by
$(2|B|)^{-1}$ (Theorem~\ref{thm:axial}, Remark~\ref{rem:minusbranch}).  On the imaginary
axis the branch of scale $Bk$ is described asymptotically
(Theorem~\ref{thm:alfvenfull}); that statement concerns the branch under discussion and is
not a classification of every imaginary root.

The route is the following; the identities \eqref{eq:Yintro} are Lemma~\ref{lem:Yform},
proved before Theorem~\ref{thm:axial} and used in it, in Proposition~\ref{prop:master}
and in Theorem~\ref{thm:axbranch}.

\begin{enumerate}[label={\rm (\arabic*)}]
	\item \emph{Variables.}  Put $X=\Lambda^2$, $Y=\Lambda\sigma=X+B^2k^2$, $w=z^2$ and
	$\mathcal A=R/w$.  The dispersion relation becomes the quadratic
	\eqref{eq:master} in $\mathcal A$, whose two roots give the branches
	$R_\pm$ of \eqref{eq:branches} (Section~\ref{ass:axes}, Proposition~\ref{prop:master}).
	\item \emph{Confinement.}  Lemma~\ref{lem:nostrip} shows that
	$\abs Y\ge C_0((B+1)k+1)$ forces $\mathcal G\ne0$; hence every root satisfies
	$\abs\Lambda=Bk+O_B(1)$, which rules out growth of order $k$.
	\item \emph{No off-axis root.}  If $\operatorname{Im}w\ne0$, the two branches are
	excluded by two Herglotz signs in the upper half-plane,
	$\operatorname{Im}R>0$ and $\operatorname{Im}(1/\mathcal A)>0$
	(Lemmas~\ref{lem:imf0} and~\ref{lem:her2}); this is Theorem~\ref{thm:axbranch}.
	\item \emph{The two branches.}  The real branch is bounded as in
	Remark~\ref{rem:minusbranch}, and the imaginary branch of scale $Bk$ is expanded in
	Theorem~\ref{thm:alfvenfull}.
\end{enumerate}

The exceptional values are treated where they occur: $z=0$ in Remark~\ref{rem:mu0},
where an actual neutral mode occurs only under the tuning \eqref{eq:axz0tune}; $\Lambda=0$
in the remark following Corollary~\ref{cor:axbound}, where a neutral mode occurs only
when \eqref{eq:axneutral} holds; and $\sigma=0$ or $I_0(z)=0$ in
Remark~\ref{rem:axexcluded}, where no eigenmode exists.  In Proposition~\ref{prop:master},
$w=k^2$ would force $R=B^2k^2$ in \eqref{eq:master}, and then
$\Lambda^2=k^2(R/w-B^2)=0$, contrary to its hypothesis $\Lambda\ne0$.  The branch of
$z=\sqrt w$ is chosen with $\operatorname{Re}z>0$, which is legitimate because $R$ is
even in $z$.

\subsection{An equivalent polynomial form}

Put $X:=\Lambda^2$, $Y:=\Lambda\sigma=X+B^2k^2$ and
$R:=z I_1(z)/I_0(z)$.  Since $\sigma=Y/\Lambda$,
\begin{equation}\label{eq:muY}
	z^2=k^2\Big(1+\frac4{\sigma^2}\Big)
	=k^2\Big(1+\frac{4X}{Y^2}\Big).
\end{equation}
Multiplying \eqref{eq:axDR} by $\Lambda$ and using $\Lambda^2\sigma^2=Y^2$ gives
$Y^2+4X=YR$, i.e.
\begin{equation}\label{eq:Yquad}
	Y^2+(4-R)Y-4B^2k^2=0,\qquad X=Y-B^2k^2 .
\end{equation}
Equation \eqref{eq:Yquad} is the polynomial form of \eqref{eq:Yintro}: substituting $\Lambda^2=Y-B^2k^2$ into
$Y^2+4\Lambda^2=YR$ gives it.  It is exactly equivalent to \eqref{eq:axDR}
whenever $\Lambda\ne0$ (which holds for every root, since $\sigma$ would otherwise
be undefined), and is the convenient form for a branch analysis.  Write
\begin{equation}
	\mathcal G(\Lambda):=Y^2+4\Lambda^2-YR=Y^2+(4-R)Y-4B^2k^2 ,
\end{equation}
so that the zeros of $\mathcal G$ are precisely the roots of the dispersion relation;
here $Y=\Lambda^2+B^2k^2$ and $R=R(z(\Lambda))$.  This function belongs to the
axial equilibrium; it is not the dispersion function $F$ of the toroidal
equilibrium.

\subsection{The imaginary axis, and the localization of all roots}

Two statements complete the description of the axis, and neither rests on numerical evidence.
First, the dispersion function is \emph{real} on the imaginary axis, so that the roots there
are the zeros of an explicit real equation in one real variable; this is the sign count that
the oscillatory branches call for.  Second, \emph{every} root, on the axis or not,
satisfies the confinement \eqref{eq:striptest}: $\lvert\Lambda^2+B^2k^2\rvert\le C_0((B+1)k+1)$,
which gives $\lvert\Lambda\rvert=Bk+O_B(1)$ and rules out a growth rate growing with
$k$.  The sharper consequences (that all roots lie on the two axes, and that
$\operatorname{Re}\Lambda\le\frac1{2|B|}$) are proved in Section~\ref{ass:axes}.

Since \eqref{eq:axDR} depends on $B$ through $B^2$ only, we may assume $B>0$ throughout.

\begin{proposition}[Reality on the imaginary axis]\label{prop:reality}
	Let $m=0$, $B>0$ and $\Lambda=i\xi$ with $\xi\in\R$, $\xi\ne0$ and $Y:=B^2k^2-\xi^2\ne0$.
	Then
	\begin{equation}
		\sigma=i\Big(\xi-\frac{B^2k^2}{\xi}\Big),\qquad Y=\Lambda\sigma=B^2k^2-\xi^2,\qquad
		z^2=k^2\Big(1-\frac{4\xi^2}{Y^2}\Big)
	\end{equation}
	are real, and so is $R=z I_1(z)/I_0(z)$.  Consequently $\mathcal G(i\xi)\in\R$, and $i\xi$
	is a root if and only if the \emph{real} equation
	\begin{equation}\label{eq:realaxis}
		\big(B^2k^2-\xi^2\big)^2-4\xi^2=\big(B^2k^2-\xi^2\big)\,R(\xi)
	\end{equation}
	holds.  Moreover $\mathcal G(-\Lambda)=\mathcal G(\Lambda)$ and $\mathcal G(\bar\Lambda)=\overline{\mathcal G(\Lambda)}$, so the
	zero set is invariant under $\Lambda\mapsto-\Lambda$ and $\Lambda\mapsto\bar\Lambda$.
\end{proposition}

\begin{proof}
	$\sigma=\Lambda+B^2k^2/\Lambda=i\xi-iB^2k^2/\xi$, and multiplying by $\Lambda=i\xi$ gives
	$Y=-(\xi^2-B^2k^2)$.  Further $1+4\Lambda^2/Y^2=1-4\xi^2/Y^2\in\R$, so $z=k\sqrt Q$ is
	real or purely imaginary according to the sign of $Q$.  For $z=iy$ purely imaginary one
	has $I_0(iy)=J_0(y)$ and $I_1(iy)=iJ_1(y)$, hence $R=-y\,J_1(y)/J_0(y)$; for real $z$ the
	ratio is real as well.  Reading \eqref{eq:Yintro} with $Y$, $\Lambda^2=-\xi^2$ and $R$
	real yields \eqref{eq:realaxis}.  The symmetries are immediate, since $Y$ and $Q$ depend
	on $\Lambda^2$ only.  The zeros and poles of $R(\xi)$ are those of $J_1$ and $J_0$, so
	\eqref{eq:realaxis} is a single real equation in the single real unknown $\xi$, and a
	sign count applies with no complex branch left.
\end{proof}

\begin{lemma}[No roots outside the strip]\label{lem:nostrip}
	Let $B>0$ and $k>0$.  There is an absolute constant $C_0$ such that if
	\begin{equation}\label{eq:striptest}
		\lvert Y\rvert=\lvert\Lambda^2+B^2k^2\rvert\ \ge\ C_0\big((B+1)k+1\big),
	\end{equation}
	then $\mathcal G(\Lambda)\ne0$.
\end{lemma}

\begin{proof}
	Put $\varepsilon:=4\Lambda^2/Y^2$, $\kappa_0:=k-\frac12$ and
	$M:=Y^2+4\Lambda^2-\kappa_0 Y$, so that
	\begin{equation}\label{eq:GMdiff}
		\mathcal G-M=-Y\big(R(z)-\kappa_0\big).
	\end{equation}
	
	(i) \emph{The perturbation parameter.}  The hypothesis \eqref{eq:striptest} gives
	$\lvert Y\rvert\ge C_0(B+1)k\ge7Bk$, hence
	$B^2k^2\le\lvert Y\rvert^2/48$; and since
	$\lvert\Lambda\rvert^2=\lvert Y-B^2k^2\rvert\le\lvert Y\rvert+B^2k^2$,
	\begin{equation}
		\lvert\varepsilon\rvert=\frac{4\lvert\Lambda\rvert^2}{\lvert Y\rvert^2}
		\le\frac4{\lvert Y\rvert}+\frac1{12}\le\frac16 ,
	\end{equation}
	because $\lvert Y\rvert\ge C_0\ge48$.  Hence $Q=1+\varepsilon$ has
	$\operatorname{Re}Q\ge\frac56$ and $\lvert\operatorname{Im}Q\rvert\le\frac16$, so that
	$\lvert\arg Q\rvert\le\arctan\frac15$ and the principal branch of the square root gives
	\begin{equation}\label{eq:musector}
		\operatorname{Re}z\ge\tfrac56k,\qquad \lvert z\rvert\le\tfrac76k,\qquad
		\lvert\arg z\rvert\le\tfrac14,\qquad \lvert z-k\rvert\le k\lvert\varepsilon\rvert
		\le\tfrac k6 .
	\end{equation}
	
	(ii) \emph{The Bessel ratio.}  If $\lvert z\rvert\ge1$ we apply Lemma~\ref{lem:bessel} in
	the sector \eqref{eq:musector}: there is an absolute constant $C_1$ with
	$\lvert R(z)-(z-\frac12)\rvert\le C_1/\lvert z\rvert$.  If $\lvert z\rvert\le1$ we use
	instead $\lvert R(z)\rvert\le C_1\lvert z\rvert$, which holds because
	$I_1(z)=\frac z2+O(z^3)$ and $I_0(z)=1+O(z^2)$.  In the first case
	$\lvert R-\kappa_0\rvert\le\lvert z-k\rvert+C_1/\lvert z\rvert\le\frac k6+C_1$, in the second
	$\lvert R-\kappa_0\rvert\le C_1\lvert z\rvert+k+\frac12\le(C_1+1)(k+1)$; so in both cases
	\begin{equation}\label{eq:Rapprox}
		\lvert R(z)-\kappa_0\rvert\le C_*(k+1),\qquad C_*:=C_1+1 .
	\end{equation}
	
	(iii) \emph{The model.}  With $X=\Lambda^2$ one has
	$M=X^2+(2B^2k^2-\kappa_0+4)X+B^2k^2(B^2k^2-\kappa_0)$, hence
	$M=(\Lambda^2-X_+)(\Lambda^2-X_-)=(Y-e_+)(Y-e_-)$ with
	\begin{equation}\label{eq:modeleigs}
		e_\pm=\frac{\kappa_0-4\pm\sqrt{(\kappa_0-4)^2+16B^2k^2}}{2},\qquad
		\lvert e_\pm\rvert\le6(B+1)(k+1),
	\end{equation}
	the last bound because $\sqrt{(\kappa_0-4)^2+16B^2k^2}\le\lvert\kappa_0-4\rvert+4Bk$ and
	$\lvert\kappa_0-4\rvert=\lvert k-\tfrac92\rvert\le k+\tfrac92$, so that
	$\lvert e_\pm\rvert\le k+\tfrac92+2Bk\le6(B+1)(k+1)$ (using $\tfrac92\le4+4k$).
	
	(iv) \emph{Conclusion.}  By \eqref{eq:striptest} and \eqref{eq:modeleigs},
	\[
	\lvert Y\rvert\ge C_0\big((B+1)k+1\big)\ge4\big(k+\tfrac92+2Bk\big)\ge4\max\lvert e_\pm\rvert ,
	\]
	the middle inequality because $C_0\ge48$.  Hence
	$\lvert Y-e_\pm\rvert\ge\frac34\lvert Y\rvert$, so that
	\begin{equation}
		\lvert M\rvert\ \ge\ \tfrac9{16}\lvert Y\rvert^2 ,
	\end{equation}
	while by \eqref{eq:GMdiff} and \eqref{eq:Rapprox}
	\begin{equation}
		\lvert \mathcal G-M\rvert\ \le\ C_*(k+1)\lvert Y\rvert
		\ \le\ \tfrac9{16}\lvert Y\rvert^2\ \le\ \lvert M\rvert ,
	\end{equation}
	the second inequality because
	$\lvert Y\rvert\ge C_0((B+1)k+1)\ge(16/9)C_*(k+1)$ when $C_0\ge(16/9)C_*$.  The
	constant $C_*$ is absolute.  The map
	$\varphi(z):=z\big(R(z)-(z-\frac12)\big)$ is continuous on the compactified sector
	$\{1\le\abs z\le\infty,\ \abs{\arg z}\le\tfrac14\}$ and tends to $-\frac18$ as
	$\abs z\to\infty$ by \eqref{eq:IratioN} with $m=0$, $N=1$, since
	$d_2(0)=-\frac18$; hence it is bounded there by an absolute constant
	$C_\varphi$.  Enlarging the constant $C_1$ of \eqref{eq:Rapprox} if necessary so
	that $C_1\ge C_\varphi$, and setting $C_*:=C_1+1$,
	$C_0:=\max\{48,(16/9)C_*\}$, all the estimates above hold, and $\mathcal G\ne0$ wherever
	\eqref{eq:striptest} holds.
\end{proof}

\subsection{The two Herglotz pairings: every root lies on one of the axes}\label{ass:axes}

The reduced equation turns out to be a quadratic in $A=R/w$ with two branches,
and the two branches are killed by \emph{two different} Herglotz pairings, that is,
by the fixed signs of two imaginary parts in the upper half-plane: the imaginary part of
$R=z I_1(z)/I_0(z)$ settles the branch with the sign $+$, and the imaginary part of its
reciprocal $z I_0(z)/I_1(z)$ settles the branch with the sign $-$.

\begin{proposition}[The master equation]\label{prop:master}
	Let $B\ne0$ and let $\Lambda\ne0$ be a root of \eqref{eq:axDR} with $z=z(\Lambda)\ne0$;
	put $R=R(z)$ and $w:=z^2$.  Then
	\begin{equation}\label{eq:master}
		(w-k^2)R^2-4wR+4B^2w^2=0 ,
	\end{equation}
	and $\Lambda^2=k^2\big(R/w-B^2\big)$.  Consequently, unless $w=k^2$, one has
	$R=R_\pm(w)$ with
	\begin{equation}\label{eq:branches}
		R_\pm(w)=\frac{2w\big(1\pm s(w)\big)}{w-k^2},\qquad s(w):=\sqrt{1-B^2(w-k^2)} .
	\end{equation}
\end{proposition}

\begin{proof}
	The dispersion relation \eqref{eq:Yintro} reads $Y^2+4\Lambda^2=YR$, and
	$z^2=k^2\big(1+4\Lambda^2/Y^2\big)=k^2\big(Y^2+4\Lambda^2\big)/Y^2$, so that at a root
	$z^2Y=k^2R$ (note $Y\ne0$, since $Y=0$ would force $4\Lambda^2=0$).  With $w=z^2$ this gives
	$Y=k^2R/w$ and $\Lambda^2=Y-B^2k^2=k^2(R/w-B^2)$.  Inserting both into
	$z^2=k^2\big(1+4\Lambda^2/Y^2\big)$ gives
	\[
	w=k^2+\frac{4w(R-B^2w)}{R^2},
	\]
	i.e.\ $(w-k^2)R^2=4wR-4B^2w^2$, which is \eqref{eq:master}; solving the quadratic in $R$ gives
	\eqref{eq:branches}.
\end{proof}

\begin{lemma}[The $+$ branch carries no off-axis root]\label{lem:plus}
	Let $B\ne0$, $\operatorname{Im}w>0$ and $w\ne k^2$.  Then $\operatorname{Im}R_+(w)<0$, whereas
	$\operatorname{Im}R(\sqrt w)>0$.
\end{lemma}

\begin{proof}
	The second assertion is Lemma~\ref{lem:imf0}, since the principal square root of $w$ satisfies
	$\operatorname{Re}\sqrt w>0$ and $\operatorname{Im}\sqrt w>0$.
	
	For the first put $\chi:=w-k^2$, so that $\operatorname{Im}\chi=\operatorname{Im}w>0$ and
	therefore $\operatorname{Im}(1-B^2\chi)=-B^2\operatorname{Im}\chi<0$; the principal square root
	then has $\operatorname{Re}s>0>\operatorname{Im}s$.  Since $\chi=(1-s^2)/B^2$,
	\[
	R_+(w)=\frac{2(\chi+k^2)(1+s)}{\chi}
	=2(1+s)+\frac{2B^2k^2}{1-s},
	\]
	the second equality because $\chi=(1-s)(1+s)/B^2$.  Hence
	\[
	\operatorname{Im}R_+(w)
	=\operatorname{Im}s\Big(2+\frac{2B^2k^2}{\lvert 1-s\rvert^2}\Big)<0 ,
	\]
	as claimed.
\end{proof}

\begin{figure}[htbp]
	\centering
	\begin{tikzpicture}[>=Stealth,font=\small,scale=0.5]
		\draw[->] (-0.8,0) -- (20.0,0) node[right] {$k$};
		\draw[->] (0,-4) -- (0,4.5) node[above] {$\Lambda^2$};
		\draw[thick,blue] plot[domain=0:19.2,samples=200] (\x,{\x-0.5-0.0625*\x*\x});
		\draw[dashed] (8,0) -- (8,3.5);
		\node[above] at (8,3.55) {$\dfrac1{4B^2}-\dfrac12$};
		\fill (0.517,0) circle (2pt) node[below right] {$k_1$};
		\fill (15.48,0) circle (2pt) node[above left] {$k_2\approx B^{-2}$};
		\node at (18.2,-0.45) {\scriptsize no RT root};
	\end{tikzpicture}
	\caption{The leading-order form \eqref{eq:axlaw} of the Rayleigh--Taylor branch
		for the axial field $H_0=Be_3$, drawn at $B=1/4$.  The branch is positive only in
		a bounded window, with maximum of order $1/(4B^2)$; hence no root with
		$|\Lambda|=O(\sqrt k)$ survives for large $k$ (Theorem~\ref{thm:axial}); the right endpoint $k_2\approx B^{-2}$
		is the zero of \eqref{eq:axlaw}, at which $\Lambda^2=-\tfrac12+O(1)$.}
	\label{fig:window}
\end{figure}
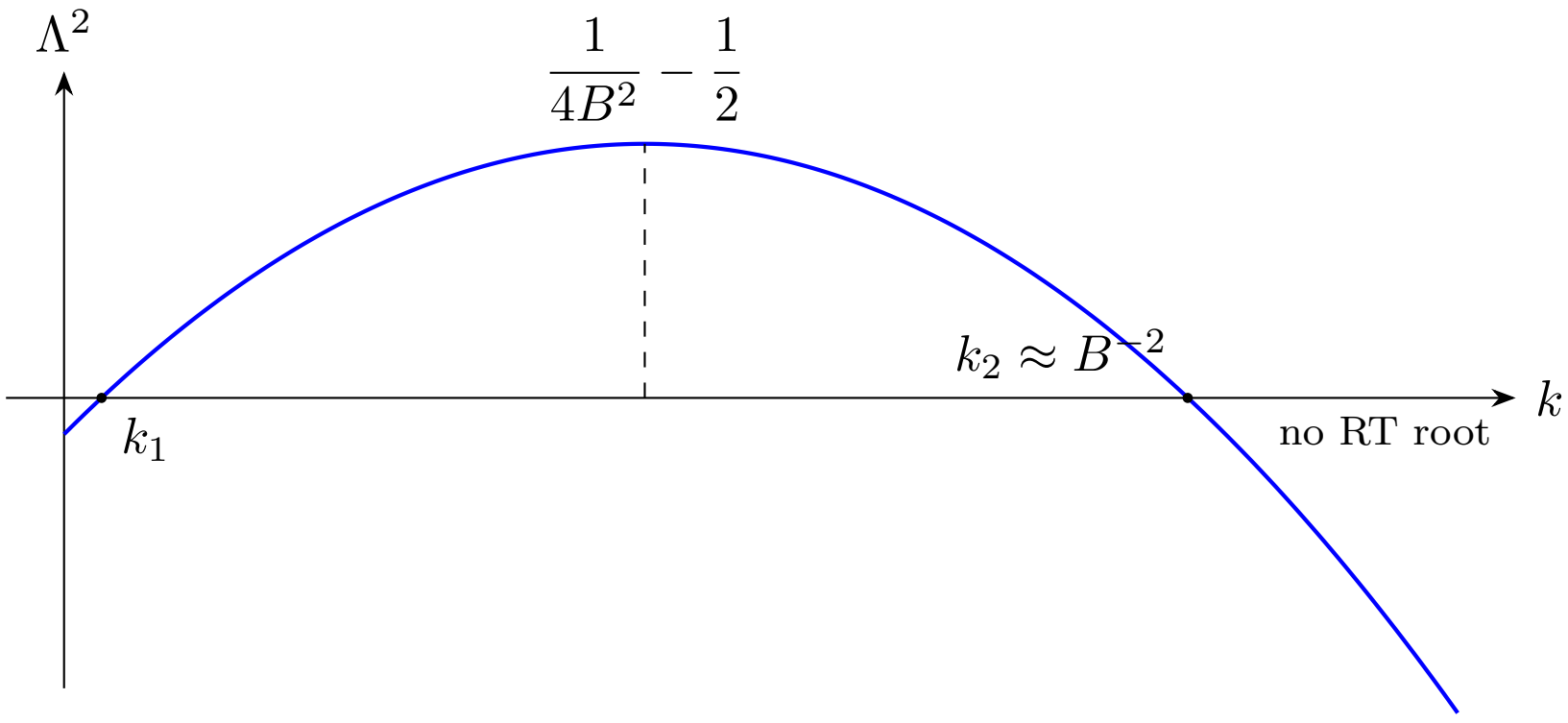

Figure~\ref{fig:window} plots the leading-order branch: the window of positivity is
bounded, so the growth is cut off at $k\approx B^{-2}$.

\begin{theorem}[Every root lies on one of the two axes, $m=0$]\label{thm:axbranch}
	Let $B\ne0$, $m=0$ and $k>0$.  Then every root $\Lambda$ of \eqref{eq:axDR} satisfies
	$\Lambda^2\in\R$; equivalently, $\Lambda\in\R\cup i\R$.
\end{theorem}

\begin{proof}
	Let $\Lambda$ be a root, $w=z^2$ and $R=R(z)$, and suppose that $\operatorname{Im}w\ne0$.
	Then $w\ne k^2$.  Since $R(z)=z I_1(z)/I_0(z)$ is \emph{even} in $z$ (because
	$I_1$ is odd and $I_0$ even) and \eqref{eq:Yintro}, \eqref{eq:master} involve $z$ only
	through $w=z^2$ and $R$, the branch of $z=\sqrt w$ may be chosen at will; we take the one
	with $\operatorname{Re}z>0$, and then $\operatorname{Im}z$ has the sign of
	$\operatorname{Im}w$.  Replacing $\Lambda$ by $\bar\Lambda$ if necessary, which preserves
	the root property since $\mathcal G(\bar\Lambda)=\overline{\mathcal G(\Lambda)}$, we may assume
	$\operatorname{Im}w>0$, so that $\operatorname{Im}z>0$ and, by \eqref{eq:her} and
	Lemma~\ref{lem:her2},
	\begin{equation}\label{eq:bothher}
		\operatorname{Im}R>0,\qquad \operatorname{Im}\frac1{\mathcal A}>0,\qquad \mathcal A:=\frac{R}{w} ;
	\end{equation}
	in the second inequality we used $1/\mathcal A=z I_0(z)/I_1(z)$.
	
	By Proposition~\ref{prop:master}, $(w-k^2)\mathcal A^2-4\mathcal A+4B^2=0$, so
	$\mathcal A=2(1\pm s)/(w-k^2)$ with $s=\sqrt{1-B^2(w-k^2)}$, and as in the proof of
	Lemma~\ref{lem:plus} one has $\operatorname{Re}s>0>\operatorname{Im}s$.
	
	If the sign is $+$, then $R=w\mathcal A=R_+(w)$ and Lemma~\ref{lem:plus} gives $\operatorname{Im}R<0$,
	contradicting \eqref{eq:bothher}.  If the sign is $-$, then, because $w-k^2=(1-s^2)/B^2$,
	\[
	\frac1{\mathcal A}=\frac{w-k^2}{2(1-s)}=\frac{1+s}{2B^2},\qquad
	\operatorname{Im}\frac1{\mathcal A}=\frac{\operatorname{Im}s}{2B^2}<0,
	\]
	again contradicting \eqref{eq:bothher}.  Hence $\operatorname{Im}w=0$.
	
	If $w=0$, that is $z=0$, then $\Lambda$ is purely imaginary and $\Lambda^2\in\R$ by
	Remark~\ref{rem:mu0}, so we may assume $w\ne0$.  Then $z=\sqrt w$ is real or purely
	imaginary, $R=R(z)$ is real by
	Proposition~\ref{prop:reality}, and $\Lambda^2=k^2(R/w-B^2)\in\R$ by
	Proposition~\ref{prop:master}.
\end{proof}

\begin{remark}[The sharp rate]\label{rem:minusbranch}
	By Theorem~\ref{thm:axbranch} every root is real or purely imaginary.  A real root $\Lambda>0$ is the Rayleigh--Taylor branch: it has
	$\Lambda^2=k^2(\mathcal A-B^2)>0$, hence $\mathcal A>B^2$, and since $\mathcal A=R/z^2<1/z$ ($I_1<I_0$ on $(0,\infty)$)
	while $z^2=k^2\big(1+4\Lambda^2/Y^2\big)>k^2$, one gets $k<z<1/B^2$ and
	\begin{equation}
		\Lambda^2=k^2(\mathcal A-B^2)<k^2\Big(\frac1k-B^2\Big)=k\big(1-B^2k\big)\le\frac1{4B^2},
	\end{equation}
	so that $\Lambda<\frac1{2|B|}$ strictly, the value $\frac1{2|B|}$ being approached only as
	$B\to0$ with $B^2k\to\frac12$.  The purely imaginary roots do not grow, so
	$\sup_{k>0}\operatorname{Re}\Lambda\le\frac1{2|B|}$, which uses the pairings of this subsection.
\end{remark}


\subsection{The branch asymptotics}

\begin{theorem}[The branches of the axial dispersion relation]\label{thm:alfvenfull}
	Let $B>0$ and $m=0$ (only $B^2$ enters).  For large $k$ the following two statements hold, the
	first on the scale $|\Lambda|=O(\sqrt k)$ and the second on the scale $|\Lambda|\asymp Bk$.
	\begin{enumerate}[label={\rm (\roman*)}]
		\item \emph{Rayleigh--Taylor branch.}  For fixed $B\ne0$ a root with
		$|\Lambda|=O(\sqrt k)$ can occur only in the window $k\lesssim B^{-2}$; in
		particular there is none as $k\to\infty$ (Theorem~\ref{thm:axial}).  On the
		real branch it satisfies \eqref{eq:axlaw} with an $O(1)$ remainder.  Its growth rate is at
		most $\frac1{2|B|}$ for every $B\ne0$ (Remark~\ref{rem:minusbranch}).  When
		$B^2<\frac12$ it obeys the sharper bound
		\[
		\frac{1}{2|B|}\sqrt{1-2B^2}+O(B)
		=\frac{1}{2|B|}\bigl(1+O(B^2)\bigr),
		\]
		and for $B^2\ge\frac12$ no real root with $\Lambda\ne0$ exists.
		\item \emph{Alfv\'en branch.}  There is a local branch of roots, constructed near
		$Y/k=\sqrt{1+4B^2}$, on the scale $|\Lambda|\asymp Bk$.  This branch satisfies
		\begin{align}\label{eq:alfvenlaw}
			\Lambda^2&=-B^2k^2+\sqrt{1+4B^2}\,k-\frac52+O(k^{-1}),
			\nonumber\\
			\Lambda&=\pm iBk\Big(1-\frac{\sqrt{1+4B^2}}{2B^2k}\Big)+O(k^{-1}),
		\end{align}
		hence is purely imaginary.  The assertion concerns this constructed branch and does
		not classify every root with $|\Lambda|\asymp Bk$.
	\end{enumerate}
\end{theorem}

\begin{proof}
	For (i), Theorem~\ref{thm:axial} shows that for fixed $B$ and $k\to\infty$ no
	root with $|\Lambda|=O(\sqrt k)$ exists, and gives \eqref{eq:axlaw} with an
	$O(1)$ remainder in the window $k\lesssim B^{-2}$.  Maximizing
	$k-\frac12-B^2k^2$ over $k>0$ gives $\frac{1}{4B^2}-\frac12$, attained at
	$k=(2B^2)^{-1}$; adding the $O(1)$ remainder changes $\Lambda$ by $O(B)$, which gives
	the bound in (i).  For $B^2\ge\frac12$ no real root with $\Lambda\ne0$ exists: on the
	real branch $z>0$, and Proposition~\ref{prop:master} gives
	$\Lambda^2=k^2\big(f_0(z)/z^2-B^2\big)$, where $f_0(z)=zI_1(z)/I_0(z)$ satisfies
	$f_0(z)/z^2\le\frac12$ for $z>0$
	(termwise from the series for $I_0$ and $I_1$); hence
	$\Lambda^2\le k^2\big(\frac12-B^2\big)\le0$, impossible for real $\Lambda\ne0$.
	
	For (ii), seek a branch with $Y=sk$, $s=O(1)$, $s\ne0$.  From \eqref{eq:muY},
	\[
	z^2=k^2\Big(1-\frac{4B^2}{s^2}+\frac{4}{sk}\Big),
	\qquad z=k\,u+O(1),\quad
	u:=\sqrt{1-\frac{4B^2}{s^2}} ,
	\]
	Since $z=ku+O(1)$, Lemma~\ref{lem:bessel} gives
	$R=z-\frac12+O(k^{-1})=ku+O(1)$, so $R/k\to u$ as $k\to\infty$ whenever $u$
	lies in the right half-plane.  (The $O(1)$ additive term in $z$ is irrelevant
	here because only $R/k$ enters.)  Dividing \eqref{eq:Yquad} by $k^2$ and letting
	$k\to\infty$ yields
	\begin{equation}\label{eq:seq}
		s^2-su-4B^2=0,\qquad s^2u^2=s^2-4B^2 .
	\end{equation}
	The first equation gives $su=s^2-4B^2=:v$; the second gives $(su)^2=v$, so
	$v^2=v$, i.e.\ $v=0$ or $v=1$.  The case $v=0$ leads to $s^2=4B^2$ and
	$z^2=4k/s+O(1)$, hence $z=O(\sqrt k)$; this scale is outside the sector
	$\operatorname{Re}z\ge ck$ used in the present Bessel expansion and is not classified
	here.  The following construction concerns only the $v=1$ case, which gives
	$s^2=1+4B^2$, i.e.\ $s=\sqrt{1+4B^2}$ (the positive sign is selected by
	$\operatorname{Re}z>0$), and then $u=1/s>0$, consistent with the assumption.
	To obtain the $O(1)$ term with a controlled remainder, put
	$\mathbf s:=Y/k$, $s_*:=\sqrt{1+4B^2}$, and
	$v_0(\mathbf s):=\sqrt{1-4B^2/\mathbf s^2}$, with the principal branch on a fixed
	small disc $|\mathbf s-s_*|<\rho$.  Then \eqref{eq:Yquad} is
	\begin{equation}\label{eq:Gsk}
		\mathcal G(\mathbf s,k):=\mathbf s^2-4B^2+\frac{\mathbf s}{k}\big(4-R(\mathbf s,k)\big)=0,
		\qquad
		z=k\,v_0(\mathbf s)\sqrt{1+\frac{4}{k\mathbf s\,v_0(\mathbf s)^2}} .
	\end{equation}
	Choose $\rho>0$ so small that $\Re v_0(\mathbf s)\ge c>0$ on the disc.  Expanding the
	square root and using $|z|\asymp k$ in a fixed sector, Lemma~\ref{lem:bessel} gives,
	uniformly on the disc,
	\begin{equation}\label{eq:zkexp}
		z=k\,v_0(\mathbf s)+\frac{2}{\mathbf s\,v_0(\mathbf s)}+O(k^{-1}),
		\qquad
		R(\mathbf s,k)=z-\tfrac12+O(z^{-1}).
	\end{equation}
	Consequently
	\begin{equation}\label{eq:Gexp}
		\mathcal G(\mathbf s,k)=\mathcal G_0(\mathbf s)
		+\frac{\mathbf s}{k}\Bigl(4-\frac{2}{\mathbf s\,v_0(\mathbf s)}+\frac12\Bigr)
		+O(k^{-2}),
		\qquad
		\mathcal G_0(\mathbf s):=\mathbf s^2-4B^2-\mathbf s\,v_0(\mathbf s).
	\end{equation}
	At $\mathbf s=s_*$ one has $v_0(s_*)=1/s_*$, hence
	$\mathcal G_0(s_*)=s_*^2-4B^2-1=0$, and a direct differentiation using
	$v_0'(\mathbf s)=4B^2/(\mathbf s^3v_0(\mathbf s))$ gives
	\[
	\mathcal G_0'(s_*)=2s_*-\frac1{s_*}-\frac{4B^2}{s_*}=s_*\ne0 .
	\]
	On the circle $|\mathbf s-s_*|=\rho$, choose $\rho$ so small that $\mathcal G_0$ has no
	other zero and $|\mathcal G_0|\ge c_\rho>0$.  Since the remaining terms in
	\eqref{eq:Gexp} are $O(1/k)$, Rouch\'e's theorem gives, for $k\ge k_0$, exactly one zero
	$\mathbf s(k)$ in that disc; moreover
	$\mathbf s(k)=s_*+O(k^{-1})$.  On the real axis near $s_*$, $z$ is real and positive,
	hence $\mathcal G(\mathbf s,k)$ is real; by uniqueness in the conjugation-invariant
	disc, $\mathbf s(k)$ is real.  On this smaller neighborhood the coefficient in
	\eqref{eq:Gexp} is $\frac52+O(k^{-1})$, so Taylor expansion at $s_*$ yields
	\[
	0=\mathcal G_0'(s_*)\bigl(\mathbf s(k)-s_*\bigr)+\frac{5s_*}{2k}+O(k^{-2}),
	\]
	and therefore
	\[
	\mathbf s(k)=s_*-\frac{5}{2k}+O(k^{-2}).
	\]
	Hence
	\[
	X=Y-B^2k^2=\mathbf s(k)k-B^2k^2
	=-B^2k^2+\sqrt{1+4B^2}\,k-\tfrac52+O(k^{-1}),
	\]
	which is \eqref{eq:alfvenlaw}; since $B^2k^2\gg\sqrt{1+4B^2}\,k$ for large $k$,
	$X<0$ and $\Lambda=\pm i\sqrt{-X}$ is purely imaginary.
\end{proof}

\bigskip

\noindent\textbf{Acknowledgment.}  Hao's research was partially supported by the
National Natural Science Foundation of China (NSFC) under Grant No.~12171460, the CAS
Project for Young Scientists in Basic Research under Grant No.~YSBR-031 and the
National Key R\&D Program of China under Grant No.~2021YFA1000800.

\bigskip
\noindent\textbf{Declarations}

\medskip
\noindent\textbf{Data availability.}  Data sharing is not applicable to this article, as no datasets were generated or analyzed.

\medskip
\noindent\textbf{Conflict of interest.}  The author declares that there is no conflict of interest.

\medskip
\noindent\textbf{AI declaration.}
The author employed AI tools to assist with language polishing and manuscript organization. These tools were also utilized for​ generating and refining the TikZ code for schematic figures, auditing mathematical arguments, and aiding in revising portions of the proofs. The author retains full responsibility for the accuracy and integrity of all mathematical content and figures.

\end{document}